\documentclass[a4paper,10pt,leqno]{amsart}
\title[Perspectives concerning the conjectures of Bost, Baum--Connes, \ldots]
{Perspectives concerning the conjectures of Bost, Baum--Connes, Farrell--Jones,
  and Novikov, and the Stable Gromov--Lawson--Rosenberg Conjecture}
\author{Wolfgang L\"uck}
\address{Mathematisches Institut\\Universit\"at Bonn\\
                Endenicher Allee 60\\
                53115 Bonn, Germany}
         \email{lueck@math.uni-bonn.de}
         \urladdr{http://www.him.uni-bonn.de/lueck}
         \author{Thomas Schick}
         \address{Mathematisches Institut\\
           Georg-August-Universit\"at G\"ottingen\\
           Bunsenstra\ss e 3--5\\
           37073 G\"ottingen\\
           Germany}
         \urladdr{http://www.uni-math.gwdg.de/schick/}
         \email{schick@uni-math.gwdg.de}
        \date{December 2026}
        \keywords{$K$- and $L$-theory of group rings and group $C^*$-algebras;
          Baum--Connes Conjecture, Bost Conjecture, Farrell--Jones Conjecture;
          Novikov Conjecture; Stable Gromov--Lawson--Rosenberg Conjecture}
         \makeatletter
     \@namedef{subjclassname@2020}{%
  \textup{2020} Mathematics Subject Classification}
\makeatother
\subjclass[2020]{primary: 19-02; secondary: 19Dxx, 19Kxx}
  
\usepackage[utf8]{inputenc}
  \usepackage{hyperref}
  \usepackage{comment}
  \usepackage{calc}
  \usepackage{enumerate,amssymb,bm,amscd}
  \usepackage[arrow,curve,matrix,tips,2cell]{xy}
    \SelectTips{eu}{10} \UseTips
    \UseAllTwocells
  \usepackage{tikz}
  \usetikzlibrary{decorations.pathreplacing}
  \usepackage{color}
  \usepackage{scalerel}
  \usepackage{braket}
  \usepackage{mathtools}
  \usepackage{bbm}
  \usepackage{enumitem}
  \usepackage{float}
  \DeclareMathAlphabet{\matheurm}{U}{eur}{m}{n}
\usepackage{datetime2}

\DeclareMathAlphabet{\matheurm}{U}{eur}{m}{n}
\DeclareMathAlphabet\EuR{U}{eur}{m}{n}
\SetMathAlphabet\EuR{bold}{U}{eur}{b}{n}

\newcommand{\curs}{\EuR}

\newcommand{\GROUPOIDS}{\curs{GROUPOIDS}}

\newcommand{\Or}{\curs{Or}}

\newcommand{\SPECTRA}{\curs{SPECTRA}}
\newcommand{\Sub}{\curs{Sub}}

\newcommand{\TOPcat}{\curs{TOP}}

\DeclareMathOperator{\asmb}{asmb}

\DeclareMathOperator{\class}{class}

\DeclareMathOperator{\colim}{colim}

\DeclareMathOperator{\con}{con}

\DeclareMathOperator{\cone}{cone}

\DeclareMathOperator{\HS}{HS}
\DeclareMathOperator{\id}{id}

\DeclareMathOperator{\inj}{inj}

\DeclareMathOperator{\ind}{ind}

\DeclareMathOperator{\mor}{mor}

\DeclareMathOperator{\NK}{NK}

\DeclareMathOperator{\pt}{pt}
\DeclareMathOperator{\pr}{pr}
\DeclareMathOperator{\res}{res}

\DeclareMathOperator{\sign}{sign}

\DeclareMathOperator{\spin}{spin}

\DeclareMathOperator{\sur}{sur}

\DeclareMathOperator{\tr}{tr}

\DeclareMathOperator{\Wh}{Wh}

\newcommand{\FCYC}{{\calf\hspace{-1pt}\mathrm{cy}}}

  \newcommand{\IC}{\mathbb{C}}

  \newcommand{\IF}{\mathbb{F}}

  \newcommand{\IN}{\mathbb{N}}

  \newcommand{\IQ}{\mathbb{Q}}
  \newcommand{\IR}{\mathbb{R}}

  \newcommand{\IZ}{\mathbb{Z}}

  \newcommand{\cala}{\mathcal{A}}
  \newcommand{\calall}{{\mathcal A} {\mathcal L}{\mathcal L}}

  \newcommand{\calf}{\mathcal{F}}
  \newcommand{\calfin}{{\mathcal F}{\mathcal I}{\mathcal N}}
   
  \newcommand{\calg}{\mathcal{G}}
  \newcommand{\calh}{\mathcal{H}}

    \newcommand{\call}{\mathcal{L}}
  \newcommand{\calm}{\mathcal{M}}
  \newcommand{\caln}{\mathcal{N}}

  \newcommand{\calp}{\mathcal{P}}
  
  \newcommand{\calr}{\mathcal{R}}
  \newcommand{\cals}{\mathcal{S}}

  \newcommand{\caltr}{{\mathcal T}{\mathcal R}}

    \newcommand{\calvcyc}{{\mathcal V}{\mathcal C}{\mathcal Y}}

  \newcommand{\bfE}{\mathbf{E}}

  \newcommand{\bfK}{\mathbf{K}}

  \newcommand{\bfL}{\mathbf{L}}

  \newcommand{\bfT}{\mathbf{T}}

\newcommand{\EGF}[2]{E_{#2}(#1)}

\newcounter{commentcounter}

\newcommand{\eub}[1]{\underline{E}#1}              

\newcommand{\edub}[1]{\underline{\underline{E}}#1} 

\theoremstyle{plain}
\newtheorem{theorem}{Theorem}[section]

\newtheorem{lemma}[theorem]{Lemma}
\newtheorem{corollary}[theorem]{Corollary}
\newtheorem{proposition}[theorem]{Proposition}
\newtheorem{conjecture}[theorem]{Conjecture}

\newtheorem*{theorem*}{Theorem}
\newtheorem*{theoremA*}{Theorem A}
\newtheorem*{theoremB*}{Theorem B}

\theoremstyle{definition}

\newtheorem{question}[theorem]{Question}
\newtheorem{problem}[theorem]{Problem}

\newtheorem{remark}[theorem]{Remark}

\newtheorem*{definition*}{Definition}

\theoremstyle{remark}

\makeatletter\let\c@equation=\c@theorem\makeatother

\theoremstyle{definition}

\newcounter{othercommentcounter}

\newcommand{\SubGF}[2]{\Sub_{#2}(#1)}

\newcommand{\CAT}{\operatorname{CAT}}

 \newcommand{\version}[1] 
     {\begin{center} last edited on #1\\
         last compiled on \today \ at \DTMcurrenttime.\\
         name of tex-file: \jobname
       \end{center}}

\begin{document}

      \begin{abstract}
       In September 2026, OpenAI announced counterexamples to the reduced Baum--Connes
       Conjecture without coefficients. In this survey we review this conjecture together
       with related ones, namely the Bost Conjecture, the Full Farrell--Jones Conjecture,
       the Novikov Conjecture, and the Stable Gromov--Lawson--Rosenberg Conjecture, which
       remain open at the time of writing. We discuss connections between them,
       perspectives, and how one might find counterexamples. We prove new inheritance
       properties for the injectivity of the assembly map for the maximal group
       $C^*$-algebra with coefficients. We show that the groups constructed by OpenAI
       and Yu as counterexamples to the surjectivity of the reduced Baum--Connes
       assembly map satisfy the Full Farrell--Jones Conjecture and, by these
       inheritance properties, the injectivity of the maximal assembly map with
       coefficients. Consequently, they satisfy the Novikov Conjecture and the Stable
       Gromov--Lawson--Rosenberg Conjecture. We also sketch a proof of the Bost
       Conjecture for them. The groups constructed by OpenAI as counterexamples to the
       injectivity of the reduced Baum--Connes assembly map satisfy all the open
       conjectures listed above, except possibly the Bost Conjecture.
     \end{abstract}

\maketitle


\section{Introduction}%
\label{sec:Introduction}

\typeout{------------------------------- Introduction  ----------------------------------------}

This survey is motivated by the announcement of OpenAI from September 2026 that there are
counterexamples to the reduced Baum--Connes Conjecture without coefficients, where the
assembly map fails to be rationally injective for some torsion-free discrete group,
see~\cite{OpenAI(2026A-Torsion-Free-Counterexample-to-Reduced-Baum-Connes-Injectivity-September-23-2026)},
or to be surjective for some finitely generated discrete group,
see~\cite{OpenAI(2026An-Irrational-Trace-Counterexample-to-Reduced-Baum-Connes-September-23-2026)}.
Building on this, Yu~\cite{Yu(2026traces)}  showed that for every number $r$ in $(0,1)$
there is a finitely generated group $G$ such that $r$ can be realized as the trace of an
element of the topological $K$-theory of the reduced group $C^*$-algebra of $G$.  On the
other hand, the first author showed that on the image of the Baum--Connes assembly map the
trace takes only rational values~\cite{Lueck(2002d)}.

This raises the question of whether related conjectures due to Bost, Farrell--Jones, and
Novikov, or the Stable Gromov--Lawson--Rosenberg Conjecture are true or false. The authors
are not able to answer this question. Instead, we want to describe the difficulty of
deciding these conjectures and give some perspectives. We hope that this can lead to interesting future
research which provides a better understanding of this circle of ideas. This research may
be carried out by younger mathematicians or with {AI}.

The common framework is a Meta-Isomorphism Conjecture which can be formulated
for a very general setup developed in~\cite{Lueck(2019handbook)}. In
Section~\ref{sec:The_Meta-Isomorphism_Conjecture} we introduce the necessary basic
notions of  
equivariant homology theories and universal spaces for a family of subgroups needed to
formulate this Meta-Isomorphism Conjecture.

The conjectures due to Baum--Connes, Bost, and Farrell--Jones (each without coefficients) are
special cases of the Meta-Isomorphism Conjecture. This is explained in
Section~\ref{sec:Conjectures_due_to_Baum--Connes_Bost_Farrell--Jones_and_Novikov}.
There, we also propose a new variant of the conjectures due to Baum--Connes, Bost, and Farrell--Jones
concerning a super-exponential decay Fr\'echet group algebra in
Subsection~\ref{sec:Frechet_group_algebras}.

The status of the Full Farrell--Jones Conjecture,  the Bost Conjecture, the Novikov Conjecture,
and the Stable Gromov--Lawson--Rosenberg Conjecture,
which are all open at the time of writing, and of the Baum--Connes Conjecture
is discussed in Section~\ref{sec:status_of_these_conjectures}.

In Section~\ref{sec:Relating_these_Conjectures} we relate these conjectures to
each other and explain how the failure of the Baum--Connes Conjecture is
related to maps induced by the canonical algebra inclusions
\[
j_3 \colon L^p_n(\IR G)[1/2] \to L^p_n(C_r^*(G;\IR))[1/2]
\]
and
\[
q \colon K_n(L^1(G;F)) \to K_n(C_r^*(G;F)).
\]

Sections~\ref{sec:Some_arguments_in_favour_of_the_Full_Farrell--Jones_Conjecture_the_Bost_Conjecture_or_the_Novikov_Conjecture}
and~\ref{sec:Are_there_and_how_to_find_counterexamples_to_the_Full_Farrell--Jones_Conjecture}
are devoted to the question whether the Full Farrell--Jones Conjecture, the Bost
Conjecture with coefficients, the Novikov Conjecture, and the Stable
Gromov--Lawson--Rosenberg Conjecture are true for all groups. The authors tend to believe
that this is not the case. But it is clear that the class of groups for which these
conjectures hold is substantially larger than the class of groups for which the
Baum--Connes Conjecture is true. Consequently, finding counterexamples to these
conjectures is much harder than it was for the Baum--Connes Conjecture. The following
observations shed further light on the difficulty of constructing such counterexamples.

\begin{itemize}

 \item There are truly exotic groups known to satisfy the Full Farrell--Jones Conjecture, the Bost
   Conjecture with coefficients, and the Novikov Conjecture. See Subsection~\ref{subsec:Exotic_Groups};

 \item There are some highly non-trivial results which are proven for all groups or for groups
   satisfying  very mild conditions and are logical consequences of the
Full Farrell--Jones Conjecture. For instance, the Bass Conjecture for fields of characteristic
zero~\ref{con:Bass_Conjecture_for_fields_of_characteristic_zero} and the Idempotent
Conjecture~\ref{con:Idempotent_Conjecture} in characteristic zero follow from the Full
Farrell--Jones Conjecture and are known to be true in full generality.
See Remarks~\ref{rem_FJC_implies_classical_Bass} and~\ref{rem:Full_FJC_implies_Idempotent_in_char_zero};

\item The groups appearing in the counterexamples to surjectivity established by
  OpenAI~\cite{OpenAI(2026An-Irrational-Trace-Counterexample-to-Reduced-Baum-Connes-September-23-2026)}
  and Yu~\cite{Yu(2026traces)} do satisfy the Full Farrell--Jones Conjecture,
 Conjecture~\ref{con:Injectivity_of_the_assembly_map_for_the_maximal_group_C_upper_ast-algebra_with_coefficients},
 Conjecture~\ref{con:Injectivity_of_the_assembly_map_for_the_maximal_group_C_upper_ast-algebra},
 the Novikov Conjecture~\ref{con:Novikov_Conjecture}, and
 the Stable Gromov--Lawson--Rosenberg Conjecture~\ref{conj:GLR}.
 See Theorem~\ref{the:FC_and_Novikov_are_true_for_BC_surjectivity_counterexamples};

  \item The groups $G_{\inj}$ appearing in the counterexamples to injectivity
in~\cite{OpenAI(2026A-Torsion-Free-Counterexample-to-Reduced-Baum-Connes-Injectivity-September-23-2026)}
satisfy the Full Farrell--Jones Conjecture,
 Conjecture~\ref{con:Injectivity_of_the_assembly_map_for_the_maximal_group_C_upper_ast-algebra_with_coefficients},
 Conjecture~\ref{con:Injectivity_of_the_assembly_map_for_the_maximal_group_C_upper_ast-algebra},
 the Novikov Conjecture~\ref{con:Novikov_Conjecture}, and the
 Stable Gromov--Lawson--Rosenberg Conjecture~\ref{conj:GLR}. See Theorem~\ref{the:G_inj}.

\end{itemize}

One fundamental difference between the Full Farrell--Jones Conjecture
and the Baum--Connes Conjecture with coefficients is that the
Full Farrell--Jones Conjecture is preserved under directed colimits
(with arbitrary structure maps) and in particular holds for  directed colimits of hyperbolic groups.
This is  known  to fail  for the Baum--Connes Conjecture with coefficients, 
see Higson--Lafforgue--Skandalis~\cite{Higson-Lafforgue-Skandalis(2002)} and
Osajda~\cite{Osajda(2020)}.

The upshot of these considerations is that
the authors do not know a promising strategy to disprove the Full Farrell--Jones Conjecture.

New material is contained in Subsection~\ref{sec:Frechet_group_algebras}, in
Subsections~\ref{subsec:The_counterexamples_to_the_surjectivity__of_BC_satisfy_the_other_conjectures}
and~\ref{subsec:The_counterexamples_to_the_Injectivity__of_BC_satisfy_the_other_conjectures},
and in Section~\ref{sec:Inheritance}, which deals with the following conjecture.
\\[3mm]
{\bf
  Conjecture~\ref{con:Injectivity_of_the_assembly_map_for_the_maximal_group_C_upper_ast-algebra_with_coefficients}}
(Injectivity of the assembly map for the maximal group $C^*$-algebra with coefficients).
\emph{Let $G$ be a group. Then for
  any (real or complex) $G$-$C^*$-algebra $A$ the assembly map for the maximal group $C^*$-algebra
   \[\underline{\mu}^m_A \colon H_n^G(\eub{G};\bfK^{\TOPcat}_{C_m^*(?;A)}) \to K_n(C_m^*(G;A))
   \]
   is injective for every  $n \in \IZ$.}

 Its version without coefficients is obtained as the special case where $A$ is $\IR$
 or $\IC$ with the trivial $G$-action:\\[3mm]
 {\bf Conjecture~\ref{con:Injectivity_of_the_assembly_map_for_the_maximal_group_C_upper_ast-algebra}}
(Injectivity of the assembly map for the maximal group $C^*$-algebra).
   \emph{The assembly map for the maximal group $C^*$-algebra for $F = \IR, \IC$ 
   \[\underline{\mu}^m_F \colon H_n^G(\eub{G};\bfK^{\TOPcat}_{C_m^*(?;F)}) \to K_n(C_m^*(G;F))
   \]
   is injective for every group $G$ and $n \in \IZ$.}

In general these maps are not surjective. For example, the assembly map for the maximal group
$C^*$-algebra is not surjective for infinite hyperbolic groups with property (T),
see Julg~\cite{Julg(1997)}.

 Conjecture~\ref{con:Injectivity_of_the_assembly_map_for_the_maximal_group_C_upper_ast-algebra}
is relevant to the problem of whether a given  smooth closed manifold admits a
 Riemannian metric with positive scalar  curvature. The Stable
 Gromov--Lawson--Rosenberg Conjecture makes a precise prediction about which closed
 spin manifolds admit such a metric stably (i.e., after Cartesian product with
 sufficiently many copies of a Bott manifold, i.e., an $8$-dimensional  simply connected closed spin manifold with
 $\hat A$-genus $1$). The conjecture predicts in particular that this is
 decided by purely topological information, encoded in equivariant
 $KO$-characteristic classes. It is a consequence of work of Stephan Stolz~\cite{Stolz(2002)} that the real version of
 Conjecture~\ref{con:Injectivity_of_the_assembly_map_for_the_maximal_group_C_upper_ast-algebra}
 implies the Stable Gromov--Lawson--Rosenberg Conjecture for manifolds with
 fundamental group $G$. No counterexample to the Stable
 Gromov--Lawson--Rosenberg Conjecture is known to date.\footnote{But see the Addendum for the reduced version.}
 We give a more detailed
 discussion in Subsection~\ref{sec:stable-gromov-lawson}.

 Note that
 the reduced  Baum--Connes assembly map
 \[
 H_n^G(\eub{G};\bfK^{\TOPcat}_{C_r^*(?;F)}) \to K_n(C_r^*(G;F))
 \]
 fits into  a commutative diagram
 \[
   \xymatrix{H_n^G(\eub{G};\bfK^{\TOPcat}_{C_m^*(?;F)}) \ar[d]^{\cong} \ar[r]
     &
     K_n(C_m^*(G;F)) \ar[d]
\\
H_n^G(\eub{G};\bfK^{\TOPcat}_{C_r^*(?;F)})
\ar[r]
&
K_n(C_r^*(G;F))
}
\]
where the vertical maps are induced by the canonical maps from the maximal to the reduced group $C^*$-algebras,
the left vertical  arrow is bijective, and the horizontal maps are the assembly maps.

For $F = \IR, \IC$, Conjecture~\ref{con:Injectivity_of_the_assembly_map_for_the_maximal_group_C_upper_ast-algebra}
implies the \emph{Maximal Strong Novikov Conjecture~\ref{con:Maximal_Strong_Novikov_Conjecture}},
which predicts that the maximal assembly map
\begin{equation}
  \mu_F^m\colon H_n^G(EG;\bfK^{\TOPcat}_{C_m^*(?;F)}) \to K_n(C_m^*(G;F))
  \label{mu_M_upper_F}
\end{equation}
is rationally injective for every $n \in \IZ$. This implication 
follows from the fact that the relative assembly map
$H_n^G(EG;\bfK^{\TOPcat}_{C_m^*(?;F)}) \to H_n^G(\eub{G};\bfK^{\TOPcat}_{C_m^*(?;F)})$
is rationally injective (a more general version of this well-known result is
proven in~\cite[Theorem~5.4]{Antonini-Azzali-Skandalis(2020)} and in~\cite[Theorem~1.2]{Luo-Tian(2026)}).

The Strong Novikov Conjecture~\ref{con:Strong_Novikov_Conjecture} predicts  that the reduced assembly map
 \[
\mu_F^r\colon H_n^G(EG;\bfK^{\TOPcat}_{C_r^*(?;F)}) \to K_n(C_r^*(G;F)),
\]
which is the composite
$H_n^G(EG;\bfK^{\TOPcat}_{C_m^*(?;F)}) \to K_n(C_m^*(G;F)) \to K_n(C_r^*(G;F))$,
is rationally injective. Note that we have identifications
\begin{eqnarray*}
  KO_n(BG) & = & H_n^G(EG;\bfK^{\TOPcat}_{C_r^*(?;\IR)});
  \\
  K_n(BG) & = & H_n^G(EG;\bfK^{\TOPcat}_{C_r^*(?;\IC)}),
\end{eqnarray*}
where $KO_*(BG)$ is the real $K$-homology and $K_*(BG)$ is the complex $K$-homology of $BG$.
 There are torsion-free groups for which the
 Strong Novikov Conjecture~\ref{con:Strong_Novikov_Conjecture} fails,
 see~\cite{OpenAI(2026A-Torsion-Free-Counterexample-to-Reduced-Baum-Connes-Injectivity-September-23-2026)}.
 However,  the elements in the kernel of the reduced assembly map constructed
 in~\cite{OpenAI(2026A-Torsion-Free-Counterexample-to-Reduced-Baum-Connes-Injectivity-September-23-2026)}
 are not in the kernel of the maximal assembly map. This was already observed
 in~\cite{OpenAI(2026A-Torsion-Free-Counterexample-to-Reduced-Baum-Connes-Injectivity-September-23-2026)}
 and follows from Hanke--Schick~\cite[Theorem~1.2]{Hanke-Schick(2008)}. Consequently, these
 counterexamples are not known to give counterexamples to the Maximal Strong Novikov
 Conjecture~\ref{con:Maximal_Strong_Novikov_Conjecture}. 
 In fact, the authors do not know of any group for which
 Conjecture~\ref{con:Injectivity_of_the_assembly_map_for_the_maximal_group_C_upper_ast-algebra_with_coefficients}
 is not true. We will show in Section~\ref{sec:Inheritance} that the class of groups
 $\calm$ for which
 Conjecture~\ref{con:Injectivity_of_the_assembly_map_for_the_maximal_group_C_upper_ast-algebra_with_coefficients}
 is true is rather large. The class $\calm$ contains all groups for which the
 assembly map appearing in  the (reduced)  Baum--Connes
 Conjecture with coefficients is injective, e.g., a-T-menable groups, hyperbolic groups,
 and countable exact groups. It is
 closed under colimits of directed systems of groups (with arbitrary structure maps).  If
 we have an exact sequence $ 1 \to K \to G \to Q \to 1$ such that $K$ is a-T-menable and
 $Q$ lies in $\calm$, then $G$ lies in $\calm$.
 Moreover, $\calm$ is closed under amalgamated products $G_1 \ast_{G_0} G_2$
provided that $G_0$ satisfies the Baum--Connes Conjecture with coefficients for the
maximal group $C^*$-algebra, e.g., $G_0$ is a-T-menable. This implies that $\calm$ contains all the
 groups which occur as counterexamples to the surjectivity of the reduced Baum--Connes
 assembly map
 in~\cite{OpenAI(2026An-Irrational-Trace-Counterexample-to-Reduced-Baum-Connes-September-23-2026)}
 or~\cite{Yu(2026traces)}.

 The groups $G_{\inj}$ appearing
 in~\cite{OpenAI(2026A-Torsion-Free-Counterexample-to-Reduced-Baum-Connes-Injectivity-September-23-2026)}
 are finitely generated torsion-free subgroups of a countably generated graphical small
 cancellation group. They contain the integral Heisenberg group and are not exact, since
 otherwise the reduced assembly map would be injective by
 Higson~\cite[Theorem~1.1]{Higson(2000)}.  We show in Theorem~\ref{the:G_inj} that
 $G_{\inj}$ is a directed colimit of subgroups of groups which are hyperbolic relative to
 finitely many subgroups isomorphic to the integral Heisenberg group.  This implies that
 $G_{\inj}$ satisfies the Full Farrell--Jones Conjecture,
 Conjecture~\ref{con:Injectivity_of_the_assembly_map_for_the_maximal_group_C_upper_ast-algebra_with_coefficients},
 Conjecture~\ref{con:Injectivity_of_the_assembly_map_for_the_maximal_group_C_upper_ast-algebra},
 the Novikov Conjecture~\ref{con:Novikov_Conjecture}, and the Stable
 Gromov--Lawson--Rosenberg Conjecture~\ref{conj:GLR}.

In this survey we will assume that the reader already has some familiarity with the
conjectures mentioned above.  For a non-expert it may be useful first to go through
more elementary survey articles such
as~\cite{Bartels(2016),Bartels-Lueck-Reich(2008appl),Baum-Connes-Higson(1994),Farrell-Jones(1993a),
  Gomez-Aparicio-Julg-Valette(2019), Higson(1998a), Kreck-Lueck(2005), Lueck(2010ICM),
  Lueck-Reich(2005),Mislin-Valette(2003), Reich-Varisco(2018),Valette(2002)} or the
introduction in L\"uck~\cite{Lueck(2025book)}. Details and background information about
definitions, constructions, and theorems, which are only briefly explained in this survey,
can be found for instance in~\cite{Lueck(2025book)}. Many, but not
all, results, ideas, strategies, and problems appearing in this survey article
were already treated there.

The first version of this article was finished and posted on arXiv December 6,
2026. Initially, the authors had the intention to create a second version with some
improved statements and completed proofs, which should also reflect potential further
developments. We realized that such developments (aided by AI) occur with lightning speed
and we would hardly ever arrive at a ``final'' version. We therefore opted to write
Addendum~\ref{subsec:Addendum}, listing some of the more important developments we are
aware of
.
The paper is organized as follows:

\tableofcontents

\subsection*{Acknowledgments}\label{subsec:Acknowledgements}
The first author is  supported by the Deutsche Forschungsgemeinschaft (DFG, German Research
Foundation) under Germany's Excellence Strategy --- GZ 2047/1, Project-ID 390685813,
Hausdorff Center for Mathematics at Bonn. The second author is supported by
DFG project ``Perspectives of higher signatures'' --- SCHI 525/21-1, Project-ID
556897787 as well as DFG GRK 2491 ``Fourier Analysis and Spectral Theory'',
Project-ID 398436923.

\subsection*{AI disclosure}

ChatGPT (OpenAI) and Claude (Anthropic) were used for language editing, grammar
refinement, and proof checking. The proof of Theorem~\ref{the:G_inj}
in Subsection~\ref{subsec:The_counterexamples_to_the_Injectivity__of_BC_satisfy_the_other_conjectures}   was
proposed by Claude, and the flowcharts in Appendix~\ref{sec:flowchart} were drafted by
Claude. The argument and the flowcharts were checked by the
authors. All other results and proofs were developed by the authors.


\section{The Meta-Isomorphism Conjecture}%
\label{sec:The_Meta-Isomorphism_Conjecture}

\typeout{----------------The Meta-Isomorphism Conjecture ------------------------}


\subsection{Equivariant homology theories}\label{subsec:Equivariant_homology_theories}

Fix a group $G$ and an associative commutative ring $\Lambda$ with unit.  A
\emph{$G$-homology theory $\calh_*^G$ with values in $\Lambda$-modules} is a 
covariant functor $\calh^G_*$ from the category of $G$-$CW$-pairs to the category of
$\IZ$-graded $\Lambda$-modules  together with natural transformations
\[
  \partial_n^G(X,A)\colon \calh_n^G(X,A) \to \calh_{n-1}^G(A):= \calh_{n-1}^G(A,\emptyset)
\]
for $n \in \IZ$ such that certain axioms are satisfied, namely, \emph{$G$-homotopy
  invariance}, \emph{long exact sequence of a pair}, \emph{excision}, and the
\emph{disjoint union axiom}, as detailed in~\cite[Definition~12.1]{Lueck(2025book)}.

An \emph{equivariant homology theory with values in $\Lambda$-modules} $\calh^?_*$
assigns to each group $G$ a $G$-homology theory $\calh^G_*$ with values in
$\Lambda$-modules coming with a so-called \emph{induction structure}.
We mention only that the induction structure assigns to  any group homomorphism
$\alpha\colon H \to G$ and any $H$-$CW$-pair $(X,A)$ a natural homomorphism
\[
  \ind_{\alpha} \colon \calh_*^H(X,A) \to \calh_*^G(\ind_{\alpha}(X,A)).
\]
It is bijective provided that $\ker(\alpha)$ acts freely on $X \setminus A$.

Let $\GROUPOIDS$ be the category of small connected groupoids with covariant functors as
morphisms. Recall that a groupoid is connected if there exists an arrow
between any two objects.  Let $\GROUPOIDS^{\inj}$ be the subcategory of $\GROUPOIDS$ with the same
objects and injective   functors $F \colon \calg_0 \to \calg_1$ as morphisms, where
injective  means that for any two objects $x,y$ in $\calg_0$ the induced map
\begin{equation*}
  \mor_{\calg_0}(x,y) \to \mor_{\calg_1}(F(x),F(y))
\end{equation*}
 is injective.  Let $\SPECTRA$ be the
 category of spectra. Here, we follow the strict point-set topological setup
 of~\cite[Section~12.4]{Lueck(2025book)}, where a spectrum is a sequence of pointed spaces $(E_n)$ with
specified structure maps $\sigma_n\colon \Sigma E_n\to E_{n+1}$ and where
morphisms are level-wise continuous maps which strictly commute with the
structure maps. Note, however, that other suitable categories of spectra could be used,
e.g., in an $\infty$-categorical setup. The latter setup is crucial for a  full
understanding of the comparison of $K$-theory and $L$-theory of $C^*$-algebras at
the level of spectra by
Land--Nikolaus~\cite{Land-Nikolaus(2018)}.

Let $\bfE$ be a covariant $\GROUPOIDS$-spectrum, i.e., a covariant functor from
$\GROUPOIDS$ to $\SPECTRA$.  Suppose that $\bfE$ respects equivalences. This
means that it sends an
equivalence of groupoids to a weak equivalence of spectra.  Then $\bfE$ defines an
equivariant homology theory $H_*^?(-;\bfE)$ with values in $\IZ$-modules satisfying for
every group $G$, subgroup $H \subseteq G$, and $n \in \IZ$
\[
  H_n^G(G/H;\bfE) \cong H^H_n(H/H;\bfE) = \pi_n(\bfE(H)),
\]
where we consider $H$ as a groupoid with precisely one object and $H$ as the automorphism
group of this object.  If $\bfE$ is only a $\GROUPOIDS^{\inj}$-spectrum, then the
induction structure is only defined for injective group homomorphisms
$\alpha \colon H \to G$.

More information and details about equivariant homology theories can be found
in~\cite[Section~1]{Lueck(2002b)} and~\cite[Chapter~12]{Lueck(2025book)}.


\subsection{Universal spaces for families}\label{subsec:Universal_spaces_for_families}

Let $G$ be a group.
A \emph{family of subgroups} $\calf$ is a set of subgroups of $G$ which is closed under
conjugation and passing to subgroups.  A model $\EGF{G}{\calf}$ for the \emph{classifying
  $G$-$CW$-complex for the family $\calf$ of subgroups of $G$}  is a $G$-$CW$-complex
$\EGF{G}{\calf}$ such that every isotropy group of $\EGF{G}{\calf}$ belongs to $\calf$
and, for any $G$-$CW$-complex $Y$ whose isotropy groups belong to $\calf$, there is up to
$G$-homotopy precisely one $G$-map $Y \to \EGF{G}{\calf}$.

There exists a model for $\EGF{G}{\calf}$ for any family $\calf$, and any two models are
$G$-homotopy equivalent. Recall that a $G$-homotopy equivalence is a $G$-map
such that there exists a $G$-equivariant homotopy inverse, meaning that the
two composites are $G$-equivariantly homotopic to the identity maps.

A $G$-$CW$-complex $X$ is a model for $\EGF{G}{\calf}$ if and only if the
$H$-fixed point set $X^H$ satisfies
\begin{equation*}
  X^H\quad
  \begin{cases}
    = \emptyset & \; \text{if} \; H \notin \calf;\\
    \text{is contractible} & \; \text{if} \; H \in \calf.
  \end{cases}
\end{equation*}

The following families are the most important ones:

\begin{enumerate}
\item the family $\calfin$ of finite subgroups; we often
  write $\eub{G} = \EGF{G}{\calfin}$ and call it the \emph{universal $G$-$CW$-complex for proper $G$-actions};
\item  the family $\calvcyc$ of virtually cyclic subgroups; we write
$\edub{G} =\EGF{G}{\calvcyc}$;
\item 
  the family $\caltr$ consisting only of the trivial subgroup; note that
  $\EGF{G}{\caltr}=EG$, the universal covering of the classifying space $BG$ for the group $G$;
\item the family
$\calall$ consisting of all subgroups;  $G/G$ is a model for $\EGF{G}{\calall}$.
\end{enumerate}

If $G$ is torsion-free, $\calfin=\caltr$ and hence in this case $EG$ and $\eub{G}$ coincide.

More information about the universal space for a family $\calf$ of subgroups can be found
for instance in~\cite{Lueck(2005s)} and~\cite[Chapter~11]{Lueck(2025book)}.


\subsection{Assembly maps and the Meta-Isomorphism Conjecture}%
\label{subsec:Assembly_maps_and_the_Meta-Isomorphism_Conjecture}

Consider a $\GROUPOIDS^{\inj}$-spectrum $\bfE$ respecting equivalences. We say that a group $G$ together with a
family of subgroups $\calf$ of $G$ satisfies \emph{the Meta-Isomorphism Conjecture for
  $\bfE$ and the family $\calf$} if the projection $\pr \colon \EGF{G}{\calf} \to G/G$ induces for every
$n \in \IZ$ an isomorphism
\[
  H_n^G(\pr;\bfE) \colon H_n^G(\EGF{G}{\calf};\bfE) \xrightarrow{\cong} H_n^G(G/G;\bfE) =
  \pi_n(\bfE(G)).
\]
This map is often called an \emph{assembly map}. One should think of it as a tool
to compute $\pi_n(\bfE(G))$ in terms of the values $\pi_n(\bfE(H))$ for $H \in \calf$. If
$\calf = \calall$, the Meta-Isomorphism Conjecture is trivially true.  The
smaller the family $\calf$ is,  the more valuable is the Meta-Isomorphism Conjecture.

The conjectures due to Baum--Connes, Bost, and Farrell--Jones, and many other variants, are
special cases of the Meta-Isomorphism Conjecture; one has to specify $\bfE$, and in most
cases $\calf$ is $\calfin$ or $\calvcyc$.

A transformation $\bfT \colon \bfE \to \bfE'$ of
$\GROUPOIDS^{\inj}$-spectra or of $\GROUPOIDS$-spectra
induces a transformation of equivariant homology theories
\[
  H^?_*(-;\bfT) \colon H^?_*(-;\bfE) \to H^?_*(-;\bfE').
\]
This will be the main tool to compare different Isomorphism Conjectures.

More information about assembly maps and the Meta-Isomorphism Conjecture can be found
in~\cite{Lueck(2019handbook)} and~\cite[Chapters~15 and~18]{Lueck(2025book)}. 


\section{Conjectures due to Baum--Connes, Bost, Farrell--Jones, and Novikov,
and the Stable Gromov--Lawson--Rosenberg Conjecture}%
\label{sec:Conjectures_due_to_Baum--Connes_Bost_Farrell--Jones_and_Novikov}

\typeout{------------ Conjectures due to Baum--Connes, Bost, Farrell--Jones, and Novikov -----------------}


\subsection{Covariant $\GROUPOIDS$-spectra associated to $K$- and $L$-theory}%
\label{subsec:Certain_covariant_GROUPOIDS-spectra_associated_to_K-_and_L-theory}%

In the literature, we find constructions of $\GROUPOIDS$-spectra in particular
for the following group-valued functors, where $R$ is a ring (for $L$-theory:
with involution) and $F\in\{\IR,\IC\}$:
\begin{enumerate}
\item  $K_n(RH)$, the $n$-th algebraic $K$-group of the group ring
  $RH$;
\item  $L_n^{\langle - \infty \rangle}(RH)$, the $n$-th quadratic $L$-group
  with decoration $\langle - \infty \rangle$ of the group ring $RH$;
\item 
  $L^p_n(RH)$, the $n$-th quadratic $L$-group with decoration $p$ of the
  group ring $RH$;
\item  $L^p_n(C_r^*(H;F))$, the $n$-th quadratic $L$-group with
  decoration $p$ of the reduced group $C^*$-algebra $C_r^*(H;F)$ over $F$
  viewed as a ring with involution;
\item  $K_n(C_r^*(H;F ))$, the topological
  $K$-theory of the reduced group $C^*$-algebra $C_r^*(H;F)$ over $F$;
\item 
  $K_n(C_m^*(H;F ))$, the topological $K$-theory of the maximal group
  $C^*$-algebra $C_m^*(H;F)$ over $F$;
\item  $K_n(L^1(H;F ))$, the topological
  $K$-theory of the Banach group algebra $L^1(H;F )$ over $F$.
\end{enumerate}
For a Banach
  or Fr\'echet algebra $B$ we write $K_n(B)$ for its topological $K$-theory.

There are then the covariant $\GROUPOIDS$-spectra for a ring $R$ (with involution)
and $F = \IR, \IC$ 
\[
  \bfK _R, \bfL^{\langle - \infty \rangle} _R, \bfL^p_R, \bfK^{\TOPcat}_{C_m^*(?;F)},
  \bfK^{\TOPcat}_{L^1(?;F)},
\]
and $\GROUPOIDS^{\inj}$-spectra
\[
  \bfL^p_{C_r^*(?;F)}, \bfK^{\TOPcat}_{C_r^*(?;F)}.
\]

In the sequel, we denote for a spectrum $\bfE$ its localization away from $2$ by $\bfE[1/2]$.
The abelian group $\pi_n(\bfE[1/2])$ is the localization $\pi_n(\bfE)[1/2]$ away from $2$
of $\pi_n(\bfE)$.  Note that after inverting $2$ the quadratic $L$-theory becomes
independent of the decorations and there is no difference between the symmetric and
quadratic versions.

The evaluation at $G/H$ for a group $G$ with subgroup $H$ is given for $n \in \IZ$ by
\begin{eqnarray*}
  H_n^G(G/H;\bfK _R)
  & = &
        K_n(RH);
  \\
  H_n^G(G/H;\bfL^{\langle - \infty \rangle} _R)
  & = &
        L_n^{\langle - \infty \rangle}(RH);
  \\
  H_n^G(G/H;\bfL^{\langle - \infty \rangle} _R[1/2])
  & = &
        L_n^{\langle - \infty \rangle}(RH)[1/2];
  \\
  H_n^G(G/H;\bfL^p_R)
  & = &
        L^p_n(RH);
  \\
  H_n^G(G/H;\bfL^p_{C_r^*(?;F)})
  & = &
        L^p_n(C_r^*(H;F));
  \\
  H_n^G(G/H;\bfK^{\TOPcat}_{C_r^*(?;F)})
  & = &
        K_n(C_r^*(H;F ));
  \\
  H_n^G(G/H;\bfK^{\TOPcat}_{C_m^*(?;F)})
  & = &
        K_n(C_m^*(H;F ));
  \\
  H_n^G(G/H;\bfK^{\TOPcat}_{L^1(?;F )})
  & = &
        K_n(L^1(H;F )).
\end{eqnarray*}


\subsection{Some versions of the conjectures due to Bost,  Baum--Connes, and Farrell--Jones without coefficients}%
\label{subsec:Some_versions_of_the_conjectures_due_to_Bost_Baum--Connes_and_Farrell--Jones_without_coefficients}

Now the various Isomorphism Conjectures are particular cases of the Meta-Isomorphism
Conjecture applied to one of the covariant $\GROUPOIDS$-spectra or
$\GROUPOIDS^{\inj}$-spectra above using for $\calf$ the family $\calfin$ or
$\calvcyc$. Here is a list of these conjectures; a group $G$ satisfies such a conjecture
if the corresponding assembly map is bijective for all $n \in \IZ$:

\begin{itemize}

\item \emph{Farrell--Jones Conjecture for algebraic $K$-theory with coefficients in the ring $R$}
  \[
    H_n^G(\edub{G};\bfK _R) \to K_n(RG);
  \]
\item \emph{Farrell--Jones Conjecture for algebraic $L$-theory with coefficients in the ring with
  involution $R$}
  \[
    H_n^G(\edub{G};\bfL^{\langle - \infty \rangle} _R) \to L_n^{\langle - \infty
      \rangle}(RG);
  \]
\item \emph{Farrell--Jones Conjecture for algebraic $L$-theory with coefficients in the ring with
  involution $R$ after inverting $2$}
  \[
    H_n^G(\eub{G};\bfL^{\langle - \infty \rangle} _R[1/2]) \to L_n^{\langle - \infty
      \rangle}(RG)[1/2];
  \]
\item \emph{Baum--Connes Conjecture for the reduced group $C^*$-algebra over
    $F$}, where we use the established notation $\underline{\mu}_F$ for the assembly map:
  \[
   \underline{\mu}_F\colon H_n^G(\eub{G};\bfK^{\TOPcat}_{C_r^*(?;F)}) \to K_n(C_r^*(G;F )).
  \]
 Here, the left-hand side can also be expressed in terms of Kasparov's
 equivariant $KK$-theory and the assembly map as ``taking a higher index of a
 generalized elliptic operator''. This relation is explained in~\cite[Section~10.6]{Lueck(2025book)};
\item \emph{Baum--Connes Conjecture for the maximal group $C^*$-algebra over $F$},
  which is known to be false in general, see Subsection~\ref{subsec:Status_of_the_Baum-Connes_Conjecture_maximal},
  \[
  \underline{\mu}_F^m\colon  H_n^G(\eub{G};\bfK^{\TOPcat}_{C_m^*(?;F)}) \to K_n(C_m^*(G;F ));
  \]
\item \emph{Bost Conjecture for the Banach group algebra over $F$}
  \[
    H_n^G(\eub{G};\bfK^{\TOPcat}_{L^1(?;F )}) \to K_n(L^1(G;F )).
  \]
  For more information about the Bost Conjecture, we refer for
  instance to~\cite{Bartels-Echterhoff-Lueck(2008colim),
    Lafforgue(2001),Lafforgue(2002ICM), Lafforgue(2002),Paravicini(2009Bost),Paravicini(2013),Skandalis(2002)}.

\end{itemize}

The conjectures formulated here are the versions without coefficients/with
trivial coefficients. There are versions ``with coefficients'' which are
stronger and contain the versions without coefficients as special cases.

We recall that by general principles the groups on the left-hand side of the
different conjectures in many cases coincide, although we use different
notation.
\begin{proposition}\label{prop:comparison_principle_for_LHS}
  Let $\calf$ be a family of subgroups (of a group $G$) and $\bfT \colon \bfE
  \to \bfE'$ be  a transformation of $\GROUPOIDS^{\inj}$-spectra or of
  $\GROUPOIDS$-spectra.

  Assume that the map induced by $\bfT$ on $G/H$ is an isomorphism
  $H^G_*(G/H;\bfE)\to H^G_*(G/H;\bfE')$ for each
  $H\in\calf$. Then also the induced map
  \begin{equation*}
    \bfT_*\colon H^G_*(\EGF{G}{\calf};\bfE)\to H^G_*(\EGF{G}{\calf}; \bfE')
  \end{equation*}
  is an isomorphism.
\end{proposition}
\begin{proof}
  This follows from the 5-lemma and compatibility with colimits in a standard way.
\end{proof}

\begin{corollary}\label{corol:LHS_BC_equality}
  The canonical maps $L^1(G;F)\to C^*_m(G;F)\to C^*_r(G;F)$ induce  canonical
  isomorphisms
  \begin{equation*}
    H_*^G(\eub{G};\bfK^{\TOPcat}_{L^1(?;F)})\to
    H_*^G(\eub{G};\bfK^{\TOPcat}_{C^*_m(?;F)})\to     H_*^G(\eub{G};\bfK^{\TOPcat}_{C^*_r(?;F)}).
  \end{equation*}
\end{corollary}
\begin{proof}
  For $H$ a finite group, we have canonical identifications
  \begin{equation*}
    FH =L^1(H;F)=C^*_m(H;F)=C^*_r(H;F).
  \end{equation*}
  Consequently, for finite subgroups $H \subseteq G$  the inclusion induced maps
  \begin{equation*}
      H_*^G(G/H;\bfK^{\TOPcat}_{L^1(?;F)}) \to 
        H_*^G(G/H;\bfK^{\TOPcat}_{C^*_m(?;F)})\to
        H_*^G(G/H;\bfK^{\TOPcat}_{C^*_r(?;F)})
  \end{equation*}
  are all canonical identifications with $K_*(FH)$. Now the claim follows from
  Proposition~\ref{prop:comparison_principle_for_LHS}.
\end{proof}


\subsection{The Full Farrell--Jones Conjecture}%
\label{subsec:The_Full_Farrell--Jones_Conjecture}

The most advanced version of the Farrell--Jones Conjecture is the so-called \emph{Full
  Farrell--Jones Conjecture}.  We will not give its precise formulation
here. But let us
mention that it requires both the algebraic $K$-theory and  $L$-theory
versions, allows coefficients in equivariant additive categories or more generally in
equivariant higher categories, and requires that it holds for all wreath products with finite
groups. Details can be
found in~\cite[Section~13.6]{Lueck(2025book)}.  For this paper its precise formulation is
not needed; we will use it as a black box.

However, it is important to know that the Full
Farrell--Jones Conjecture implies all the Farrell--Jones variants listed above, including the Farrell--Jones Conjecture
for algebraic $K$-theory with coefficients in the ring $R$, the Farrell--Jones Conjecture
for algebraic $L$-theory with coefficients in the ring with involution $R$, and the
Farrell--Jones Conjecture for algebraic $L$-theory with coefficients in the ring with
involution $R$ after inverting $2$, see~\cite[Section~13.11]{Lueck(2025book)}.  The main
point of the Full Farrell--Jones Conjecture is that very useful inheritance
properties have been established for it,  in contrast to many other variants.

We will not systematically  survey the numerous deep
applications of the Full Farrell--Jones Conjecture or the Baum--Connes Conjecture to
problems in algebra, geometry, topology, and other fields here. We refer instead
to~\cite[Sections~13.12 and~14.8]{Lueck(2025book)}. We do mention,
however, the Novikov Conjecture and the Stable
Gromov--Lawson--Rosenberg Conjecture as two of the most impressive geometric applications.


\subsection{The Novikov Conjecture}%
\label{subsec:The_Novikov_Conjecture}

Let $G$ be a group.  Let $u \colon M \to BG$ be a map from a $d$-dimensional
oriented connected closed smooth manifold $M$ to $BG$. Let
 \[
 \call(M) \in  \bigoplus_{k \in \IZ_{\ge 0}}  H^{4k}(M;\IQ)
\]
be the Hirzebruch \emph{$L$-class of $M$}. For $x \in  \prod_{k \in \IZ_{\ge 0}} H^k(BG;\IQ)$ define the
\emph{higher signature of $M$ associated to $x$ and $u$}
to be
\[
  \sign_x(M,u) := \langle \call(M) \cup u^*x,[M]_{\IQ}\rangle \quad  \in \IQ,
\]
where $[M]_{\IQ}$ denotes the image of the fundamental class $[M]$
under the change of coefficients map $H_d(M;\IZ)  \to H_d(M;\IQ)$.
We say that $\sign_x$ for $x \in  \prod_{k \in \IZ_{\ge 0}} H^k(BG;\IQ)$  is \emph{homotopy invariant}
if for two oriented connected closed smooth manifolds $M$ and $N$ with reference map
 $v \colon N \to BG$ we have
\[
\sign_x(M,v\circ f) = \sign_x(N,v),
\]
whenever there is an orientation preserving homotopy equivalence $f \colon M \to N$.

\begin{conjecture}[Novikov Conjecture]%
\label{con:Novikov_Conjecture}
The group $G$ satisfies the \emph{Novikov Conjecture} if
$\sign_x$ is homotopy invariant for all elements $x$ of $\prod_{k \in \IZ_{\ge 0}} H^k(BG;\IQ)$.
\end{conjecture}

There are the following assembly type variants.

\begin{conjecture}[$L$-theoretic Novikov Conjecture]\label{con:L-theoretic_Novikov_Conjecture}
A group $G$ satisfies the 
\emph{$L$-theoretic Novikov Conjecture} if the assembly map
\[
H_{n} (BG ;\bfL^{\langle -\infty \rangle}_{\IZ}) = H_n^G(EG;\bfL^{\langle -\infty \rangle}_{\IZ})
\to
H_n^G(G/G;\bfL^{\langle -\infty \rangle}_{\IZ}) =L_{n}^{\langle -\infty \rangle} ( \IZ G )
\]
is rationally injective for all $n \in \IZ$.
\end{conjecture}

\begin{conjecture}[Strong Novikov Conjecture]\label{con:Strong_Novikov_Conjecture}
A group $G$ satisfies the \emph{Strong Novikov Conjecture} if the assembly maps
\begin{eqnarray*}
\mu_{\IC}^r \colon K_n(BG) & \to & K_n(C^*_r(G;\IC));
\\
\mu_{\IR}^r \colon KO_n(BG) & \to & K_n(C^*_r(G;\IR)),
\end{eqnarray*}
are  rationally injective for all $n \in \IZ$.
\end{conjecture}

\begin{conjecture}[Maximal Strong Novikov Conjecture]\label{con:Maximal_Strong_Novikov_Conjecture}
A group $G$ satisfies the \emph{Maximal Strong Novikov Conjecture} if the assembly maps 
\begin{eqnarray*}
\mu_{\IC}^m \colon K_n(BG) & \to & K_n(C^*_m(G;\IC));
\\
\mu_{\IR}^m \colon KO_n(BG) & \to & K_n(C^*_m(G;\IR)),
\end{eqnarray*}
are  rationally injective for all $n \in \IZ$.
\end{conjecture}

Each of the
conjectures~\ref{con:L-theoretic_Novikov_Conjecture},~\ref{con:Strong_Novikov_Conjecture},
and~\ref{con:Maximal_Strong_Novikov_Conjecture} implies the Novikov
Conjecture~\ref{con:Novikov_Conjecture}.  This is proven by many authors. For instance,
Kaminker--Miller~\cite{Kaminker-Miller(1985)} treat the case of
Conjecture~\ref{con:Strong_Novikov_Conjecture}. Their argument also covers
Conjecture~\ref{con:Maximal_Strong_Novikov_Conjecture}, although this is not stated
explicitly there. Namely, they prove more generally that the index of the signature
operator twisted with any flat Hilbert $A$-module bundle for any $C^*$-algebra $A$ is an
oriented homotopy invariant. This is then explicitly applied to the Mishchenko bundle for
the reduced $C^*$-algebra of the fundamental group. If, instead, one uses the Mishchenko
bundle for the maximal $C^*$-algebra of the fundamental group, the desired conclusion
follows exactly as in~\cite[Corollary~5.3]{Kaminker-Miller(1985)} for the reduced case:
the Maximal Strong Novikov Conjecture implies the Novikov
Conjecture~\ref{con:Novikov_Conjecture}.
Conjecture~\ref{con:L-theoretic_Novikov_Conjecture} is treated for instance in
Kreck--L\"uck~\cite[Proposition~15.4 on page~112]{Kreck-Lueck(2005)}.

More information about the Novikov Conjecture~\ref{con:Novikov_Conjecture} can be found
for instance in Ferry--Ranicki--Rosenberg~\cite{Ferry-Ranicki-Rosenberg(1995)},
Kreck--L\"uck~\cite{Kreck-Lueck(2005)}, or~\cite[Section~9.14]{Lueck(2025book)}.


\subsection{The Stable Gromov--Lawson--Rosenberg Conjecture}\label{sec:stable-gromov-lawson}

The question \linebreak whether a closed spin manifold $M$ admits a Riemannian metric with positive
scalar curvature is closely related to the Maximal Strong Novikov
Conjecture~\ref{con:Maximal_Strong_Novikov_Conjecture}.  Indeed, it
is classical that on a closed spin manifold with positive scalar curvature the index of
the Dirac operator vanishes as a consequence of the Schr\"odinger--Lichnerowicz
formula. And this remains true in the more sophisticated case that one twists with a flat
bundle of Hilbert $A$-modules~\cite[Theorem~1.1]{Rosenberg(1983)}. The image $\alpha(M)$
of the spin fundamental class under the Atiyah--Bott--Shapiro orientation and the assembly map in
$K_n(C^*_m(G;\IR))$ is precisely such an index~\cite[Theorem~3.1]{Rosenberg(1983)}, called
the \emph{Rosenberg index}. Consequently, this index is an obstruction to the existence of
a metric of positive scalar curvature~\cite[Theorem~3.3]{Rosenberg(1983)}.  The
construction is encoded in the following diagram of natural transformations of generalized
homology theories and assembly maps, compare also the exposition
in~\cite[Section~1.1]{Hanke-Schick(2006)}:
 \begin{equation*}
   \Omega_n^{\spin}(BG) \xrightarrow{\operatorname{ABS}}
   \underbrace{H_n^G(EG;\bfK^{\TOPcat}_{C_m^*(?;\IR)})}_{=KO_n(BG)} \to
   \underbrace{H_n^G(\eub{G};\bfK^{\TOPcat}_{C_m^*(?;\IR)})}_{=KO_n^G(\eub{G})} \xrightarrow{\underline{\mu}^m_\IR}
   K_n(C_m^*(G;\IR)).
   \end{equation*}
   We call the image
   \begin{equation*}
     \alpha_{\operatorname{top}}(M)\in
     H_n^G(\eub{G};\bfK^{\TOPcat}_{C_m^*(?;\IR)}) \quad\text{of}\quad [M\xrightarrow{u}BG]
   \end{equation*}
   under the first two arrows the
   \emph{topological Rosenberg index}. Here $u\colon M\to BG$ is the classifying map
   for a universal covering. Note that $\alpha_{\operatorname{top}}(M)$ is a purely
   topological invariant. It can be considered as a certain $K$-theoretic characteristic
   class of $M$.

   It is shown by the second author in~\cite{Schick(1998e)} that in general $M$ does not
   admit a Riemannian metric with positive scalar curvature, even if
   $\alpha(M)=0\in K_n(C^*_m(G;\IR))$. To repair this, one carries out a stabilization
   construction: Let $B$ be a Bott manifold, i.e., an $8$-dimensional simply connected
   closed spin manifold with $\hat A(B)=1$. Then (as a shadow of real Bott periodicity)
   the $K$-theoretic indices of $M$ and $M\times B$ coincide. Therefore, the index
   obstructions to positive scalar curvature are not more refined for $M$ than for
   $M\times B$. This leads to the Stable Gromov--Lawson--Rosenberg
   Conjecture~\cite{Rosenberg-Stolz(1995)}:

 \begin{conjecture}[Stable Gromov--Lawson--Rosenberg Conjecture]\label{conj:GLR}
   Let $M$ be an $n$-dimensional connected closed smooth spin manifold with fundamental
   group $G$. Then $M$ stably admits a Riemannian metric of positive scalar curvature
   ---i.e., $M\times B^k$ admits such a metric for sufficiently large $k$--- if and only
   if its Rosenberg index $\alpha(M)\in K_n(C^*_m(G;\IR))$ vanishes.
 \end{conjecture}

 We complement this by a topological version:\footnote{Compare the
   Addendum~\ref{subsec:Addendum} for the status.}
 \begin{conjecture}[Topological Stable Gromov--Lawson--Rosenberg
   Conjecture]\label{conj:top_GLR}
   Let $M$ be an $n$-dimensional connected closed smooth spin manifold with fundamental
   group $G$. Then $M$ stably admits a Riemannian metric of positive scalar curvature if
   and only if its topological Rosenberg index
   $\alpha_{\operatorname{top}}(M)\in H_n^G(\eub{G};\bfK^{\TOPcat}_{C_m^*(?;\IR)})$
   vanishes.
 \end{conjecture}

The work of Stolz on the Stable Gromov--Lawson--Rosenberg Conjecture is
of purely topological nature. He shows in~\cite{Stolz(2002)} the constructive
direction of Conjecture~\ref{conj:top_GLR}, i.e., that every spin manifold $M$ with
$\alpha_{\operatorname{top}}(M)=0$ indeed stably admits a metric of positive scalar
curvature. We note here that~\cite{Stolz(2002)} only gives a rough sketch of the proof. The
detailed version which is announced there was never finished. It would be
desirable if the details were worked out and published.

For the converse direction, as explained above, Rosenberg shows that
$\alpha(M)=0\in K_n(C^*_m(G;\IR))$ whenever $M$ admits a metric of positive
scalar curvature, which is one half of Conjecture~\ref{conj:GLR}.

Consequently, the injectivity of $\underline{\mu}^m_\IR$, i.e.,
Conjecture~\ref{con:Injectivity_of_the_assembly_map_for_the_maximal_group_C_upper_ast-algebra} for
$F=\IR$, implies the remaining direction of Conjecture~\ref{conj:top_GLR} (using
Rosenberg's result) and the remaining direction of Conjecture~\ref{conj:GLR}
(using Stolz' result).


\subsection{Super-exponential decay Fr\'echet group algebras}\label{sec:Frechet_group_algebras}

In the context of topological $K$-theory of $C^*$-algebras it has been
profitable and interesting to use a variety of completions of the group
algebra $FG$ for $F\in \{\IR,\IC\}$ like $L^1(G;F)$ and $C^*_r(G;F)$ and further
intermediate algebras.

We propose the following (completely open) project concerning a canonical super-exponential
decay Fr\'echet group algebra
$\calr(G;F)$ of a finitely generated group $G$ for $F = \IR, \IC$.

  Fix a word length function $l \colon G \to \IN$ on the finitely generated
  group $G$.  Define the \emph{super-exponential decay Fr\'echet group algebra $\calr(G;F)$ with coefficients
    in $F$} to be the $\ast$-algebra of formal sums $\sum_{g \in G} \lambda_g \cdot g$
  with coefficients in $F$ such that
  \[
    \rho_{l,n}\biggl(\sum_{g \in G} \lambda_g \cdot g \biggr) := \sum_{g \in G}
    |\lambda_g|\cdot e^{n \cdot l(g)} < \infty
  \]
  holds for all $n \ge 0$. The algebra structure comes from the usual convolution
  product. This algebra also has an involution, defined as usual by
  \begin{equation*}
\biggl( \sum_{g\in G} \lambda_g \cdot g\biggr)^* = \sum_{g\in G} \overline{\lambda_g} \cdot g^{-1}.
\end{equation*}
Since any two word length functions $l,l'$ satisfy $l' \le C\cdot l$ and $l\le C \cdot l'$
for some $C>0$, we get $\rho_{l',n}\le\rho_{l,Cn}$ and $\rho_{l,n}\le\rho_{l',Cn}$. Hence
$\calr(G;F)$ and its Fr\'echet topology do not depend on the choice of $l$. The project
should also investigate the potential to use more general length functions.
One can check that $\calr(G;F)$ is an inverse limit of Banach algebras,
obtained by requiring $\rho_{l,n}<\infty$ for fixed $n$. Moreover, one has the canonical
inclusions
  \[
  FG \subseteq \calr(G;F) \subseteq L^1(G;F) \subseteq C^*_r(G;F).
  \]

  To investigate the situation further and to put everything in the
  established context, one next has to construct a covariant $\GROUPOIDS$-spectrum
  $\bfK^{\TOPcat}_{\calr(?;F)}$ such that $\pi_n(\bfK^{\TOPcat}_{\calr(?;F)}(G))$ is the
  topological $K$-theory of $\calr(G;F)$ for every finitely generated group
  $G$. Then we obtain the assembly map 
  \[
    H_n^G(\eub{G};\bfK^{\TOPcat}_{\calr(?;F)}) \to K_n(\calr(G;F ))
  \]
  and ask whether it is bijective for all finitely generated groups $G$.

  \begin{problem}[Isomorphism Conjectures for super-exponential decay Fr\'echet group algebras]%
\label{pro:Frechet_group_algebra}
    Make sense of the definitions above and show for the same class of
    groups for which the Full Farrell--Jones Conjecture is known that the assembly map
    \begin{equation*}
      H_n^G(\eub{G};\bfK^{\TOPcat}_{\calr(?;F)}) \to K_n(\calr(G;F ))
    \end{equation*}
    is
    bijective for every $n \in \IZ$.
  \end{problem}

  We expect that the setting of super-exponential decay Fr\'echet group algebras is
  closer to the Farrell--Jones 
  setting than the Baum--Connes setting, since we believe that the transfer methods appearing
  in the Farrell--Jones setting, which do not work in the setting of Baum--Connes, do extend
  to super-exponential decay Fr\'echet group algebras.

  The first author has some private and unpublished notes from 2014 which at least address the
  construction of the topological $K$-theory of super-exponential decay Fr\'echet group algebras and give some
  evidence for the transfer. These notes have not been checked carefully, and the first author
at the moment does not take responsibility for their correctness. The problem has been discussed with
  Bartels and Higson, who found it interesting, but so far no further research
  activity has been carried out. As a project of the first  author, this
 is on hold and everybody is invited to work on it.

  The super-exponential decay Fr\'echet group algebra $\calr(G;F)$ is extremely
  small and very close to $FG$. It should not be confused with other Fr\'echet
  completions $\cala(G;F)$  of $FG$ inside $C^*_r(G;F)$ which are used extensively in
  non-commutative geometry and higher index theory, like rapid decay
  algebras~\cite{Jolissaint(1989),Jolissaint(1990)} which work in particular for groups
  of polynomial growth, or the Puschnigg algebra~\cite{Puschnigg(2010)} for
  Gromov hyperbolic groups. Here, the design principle is that $\cala(G;F)$ is
  dense and holomorphically closed in $C^*_r(G;F)$. This implies by standard
  constructions that the inclusion induces an isomorphism $K_*(\cala(G;F))\to
  K_*(C^*_r(G;F))$. The virtue of $\cala(G;F)$ is that one can use cyclic
  homology methods to analyze its $K$-theory, as worked out, e.g., in detail 
  in~\cite{Piazza-Schick-Zenobi(2025)}, but it will of course not have better
  behaved $K$-theory than $C^*_r(G;F)$.
  In contrast to this, we expect that the super-exponential decay Fr\'echet group
  algebra does have $K$-theory with interesting different features compared to
  $C^*_r(G;F)$.

  \smallskip
  In a similar vein, it would be interesting to understand the induced maps in
  $L$-theory or $L$-theory localized away from $2$ for the inclusions
  \begin{equation*}
    FG \hookrightarrow \calr(G;F) \hookrightarrow C^*_r(G;F).
  \end{equation*}
  To do this in the spirit of Isomorphism Conjectures, one should again
  construct a covariant $\GROUPOIDS$-spectrum
  $\bfL_{\calr(?;F)}[1/2]$ such that $\pi_n(\bfL_{\calr(?;F)}[1/2](G))$ is the
  $L$-theory of $\calr(G;F)$ for a finitely generated group $G$ localized away
  from $2$.


\section{Status of these conjectures}\label{sec:status_of_these_conjectures}

\typeout{---------------- Status of these conjectures  --------------------}

For a detailed survey on the status of these conjectures and the relevant literature, we
refer to~\cite[Chapter~16]{Lueck(2025book)}.  To draw an informative sketch of
the current knowledge, we mention at least the following
facts. Recall that the versions with coefficients do imply the ones without coefficients.


\subsection{The Full Farrell--Jones Conjecture}%
\label{subsec:Status_of_the_Full_Farrell-Jones_Conjecture}
The Full Farrell--Jones Conjecture is known to be true in particular for

\begin{itemize}
\item Gromov's word hyperbolic groups,\\
  see Bartels--L\"uck--Reich~\cite[Main Theorem]{Bartels-Lueck-Reich(2008hyper)},
  and Bunke--Kasprowski--Win\-ges~\cite[Theorem~1.7~(3)]{Bunke-Kasprowski-Winges(2021)};

\item  Finite-dimensional $\CAT(0)$-groups, \\
  see Bartels--L\"uck~\cite[Theorem~B]{Bartels-Lueck(2012annals)},
  Wegner~\cite{Wegner(2012)},
  and Bunke--Kasprowski--Winges~\cite[Theorem~1.7~(2)]{Bunke-Kasprowski-Winges(2021)};

\item Virtually solvable groups, \\
  see Wegner~\cite[Theorem~1.1]{Wegner(2015)};

\item Lattices in path connected second countable locally compact Hausdorff
  groups, where the lattices are not required to be cocompact,\\
  see Kammeyer--L\"uck--R\"uping~\cite[Theorem~8]{Kammeyer-Lueck-Rueping(2016)};

\item Fundamental groups of connected manifolds (possibly with
    boundary) of dimension $\le 3$, where the manifolds are not required to be compact,\\
    see Bartels--Farrell--L\"uck~\cite[Corollary~1.3 and  Remark~1.4]{Bartels-Farrell-Lueck(2014)};
  \item Mapping class groups, \\
    see Bartels--Bestvina~\cite[Theorem~A and Remark~9.4]{Bartels-Bestvina(2019)}.
  \end{itemize}
  
  The Full Farrell--Jones Conjecture passes to subgroups, overgroups of finite index, 
  finite direct products, and finite free products. It passes to extensions in the sense
  that for an extension of groups $1 \to K \to G \xrightarrow{p} Q \to 1$ it holds for $G$, if $K$, $Q$,
  and for any infinite cyclic  subgroup $V \subseteq Q$ the group $p^{-1}(V)$ satisfy it.

  The Full Farrell--Jones Conjecture is inherited under directed colimits in the following
  sense.  Let $\{G_i \mid i \in I\}$ be a directed system of groups indexed by the directed
  set $I$ (with arbitrary structure maps). Suppose that for each $i \in I$ the group $G_i$
  satisfies the Full Farrell--Jones Conjecture. Then the colimit $\colim_{i \in I} G_i$
  satisfies the Full Farrell--Jones Conjecture.

  In particular the Full Farrell--Jones Conjecture holds for directed colimits of
  hyperbolic groups.  

  More information about the status of the Full Farrell--Jones Conjecture
  can be found in~\cite[Theorem~16.1 on page~481]{Lueck(2025book)}.

  Recall that the Full Farrell--Jones Conjecture implies all other variants of the
  Farrell--Jones Conjecture and the Novikov Conjecture.

  Despite its strength, there are no counterexamples to the Full Farrell--Jones Conjecture known to the authors at
  the time of writing.


  \subsection{Farrell--Jones Conjecture for algebraic $L$-theory with coefficients in the ring with
    involution $R$ after inverting $2$}%
 \label{subsec:Status_of_the_L-theoretic_Farrell-Jones_Conjecture}
    The main reason why in the formulation of the Full Farrell--Jones Conjecture the family
    $\calvcyc$ occurs is  the appearance of Nil-terms in the $K$-theoretic setting and
    UNIL-terms in the $L$-theory setting. However, the UNIL-terms are known to vanish
    after inverting $2$.  Hence in the Farrell--Jones Conjecture for algebraic $L$-theory
    with coefficients in the ring with involution $R$ after inverting $2$ it does suffice
    to use the family $\calfin$. This makes the left-hand side of the
    conjecture much more convenient. For a torsion-free group $G$ it reduces
    to the non-equivariant homology of $BG$ with coefficients in the
    appropriate $L$-theory spectrum.  Moreover, besides the groups for which the Full
    Farrell--Jones Conjecture is known to be true, the
    Farrell--Jones Conjecture for algebraic $L$-theory with coefficients in the ring with
    involution $R$ after inverting $2$ is proved for
    elementary amenable groups, and also has  better inheritance properties,
    see Hebestreit--Land--L\"uck--Randal-Williams~\cite[Proposition~5.21]{Hebestreit-Land-Lueck-Randal-Williams(2021)}.


\subsection{Baum--Connes Conjecture with coefficients for the reduced group $C^*$-algebra}%
\label{subsec:Status_of_the_Baum-Connes_Conjecture}

The Baum--Connes Conjecture with coefficients holds in particular for a-T-menable groups,
see Higson--Kasparov~\cite[Theorem~1.1]{Higson-Kasparov(2001)},
  hyperbolic  groups, see Lafforgue~\cite[Th\'eor\`eme~0.4]{Lafforgue(2012)},
  and fundamental groups of orientable manifolds of 
  dimension $\le 3$, see~\cite[Theorem~16.7~(if) on page~486]{Lueck(2025book)},
  \cite[Theorem~1.1 and Remark~1.10]{Matthey-Oyono-Oyono-Pitsch(2008)}.
      It passes to subgroups, finite direct and finite free products, and
  to directed unions of subgroups. It passes to extensions in the sense that for
  an extension of groups  $1 \to K \to G \xrightarrow{p} Q \to 1$  it holds for $G$, if $Q$ and for
  any finite subgroup $H \subseteq Q$ the group $p^{-1}(H)$ satisfy it.  In
  general, it does not
 pass to directed colimits (with arbitrary structure maps), as proven by the
 counterexamples from~\cite{OpenAI(2026An-Irrational-Trace-Counterexample-to-Reduced-Baum-Connes-September-23-2026)}
 and Yu~\cite{Yu(2026traces)}.

  More information about the status of the Baum--Connes Conjecture with
  coefficients, including more known cases,
  can be found in~\cite[Theorem~16.7 on page~486]{Lueck(2025book)}.

 The Baum--Connes Conjecture \emph{with coefficients} is a quite bold conjecture. It has been
 known to fail in general since the turn of the century,
 compare Higson--Lafforgue--Skandalis~\cite{Higson-Lafforgue-Skandalis(2002)} and the more refined construction of
Osajda~\cite{Osajda(2020)}. Osajda constructs groups whose Cayley graph
contains expander graphs. The spectral properties of expander graphs can then
be used to construct a (commutative) coefficient $C^*$-algebra for which the
assembly map fails to be an isomorphism. When the first of these
counterexamples was  found around 2000, it had been expected that one
would soon  also construct counterexamples to the
Baum--Connes Conjecture \emph{without coefficients}. However, this did not
happen for more than two decades.

Since 2026 we know counterexamples to the Baum--Connes Conjecture without coefficients
  for both injectivity,
  see~\cite{OpenAI(2026A-Torsion-Free-Counterexample-to-Reduced-Baum-Connes-Injectivity-September-23-2026)},
  and surjectivity,
  see~\cite{OpenAI(2026An-Irrational-Trace-Counterexample-to-Reduced-Baum-Connes-September-23-2026)}, 
  where the latter construction has been improved and explained by Yu~\cite{Yu(2026traces)}.

  \subsection{Baum--Connes Conjecture with coefficients for the maximal  group $C^*$-algebra}%
\label{subsec:Status_of_the_Baum-Connes_Conjecture_maximal}
 This conjecture holds for instance for a-T-menable groups, see
 Higson--Kasparov~\cite[Theorem~1.1]{Higson-Kasparov(2001)}, but  surjectivity fails for
 infinite groups which have Kazhdan's property (T) and for which the assembly map for
 the reduced Baum--Connes Conjecture is injective, see Julg~\cite{Julg(1997)}.
 In particular, there are hyperbolic groups for which surjectivity fails.

  There are no counterexamples to the following
  conjecture known to the authors at the time of writing. We propose this
  conjecture as a particularly relevant open research question.

  \begin{conjecture}[Injectivity of the assembly map for the maximal group $C^*$-algebra]%
\label{con:Injectivity_of_the_assembly_map_for_the_maximal_group_C_upper_ast-algebra}
   The assembly map for the maximal group $C^*$-algebra for $F = \IR, \IC$ 
   \[ \underline{\mu}^m_F\colon H_n^G(\eub{G};\bfK^{\TOPcat}_{C_m^*(?;F)}) \to K_n(C_m^*(G;F))
   \]
   is injective for every group $G$ and $n \in \IZ$.
 \end{conjecture}

 A stronger version of this conjecture asks for \emph{split injectivity} of
   $\underline{\mu}^m_F$.

 Note that the Baum--Connes Conjecture for the group $G$ (for the reduced
 $C^*$-algebra) implies the split injectivity of the assembly map for the
 maximal group $C^*$-algebra, with splitting given by $\underline{\mu}_F^{-1}\circ q$,
 where $q\colon K_n(C_m^*(G;F))\to K_n(C_r^*(G;F))$ is the canonical map.

 
 \subsection{The Bost Conjecture with coefficients in $C^*$-algebras}%
 \label{subsec:Status_of_the_Bost_Conjecture}
The Bost Conjecture for the Banach algebra $L^1(G;F)$ has a variant/extension
where coefficients are introduced. The coefficients we consider here are
$G$-$C^*$-algebras. This conjecture is known for word hyperbolic groups. In
contrast to the Baum--Connes Conjecture with coefficients, the Bost Conjecture passes to
directed colimits (with arbitrary structure maps). It follows that it is true for
directed colimits of hyperbolic groups. This is proven in
Bartels--Echterhoff--L\"uck~\cite[Theorem~1.9]{Bartels-Echterhoff-Lueck(2008colim)}, where
the papers of Mineyev and Yu~\cite{Mineyev-Yu(2002)} and Lafforgue~\cite{Lafforgue(2002)}
are used.

  There are no counterexamples to the Bost Conjecture with coefficients known to the
  authors at the time of writing, let alone to the conjecture without coefficients.


\subsection{The Novikov Conjecture}\label{subsec:Status_of_the_Novikov_Conjecture}
  Note that the Novikov Conjecture~\ref{con:Novikov_Conjecture} follows both from 
  the Baum--Connes Conjecture (even from
  Conjecture~\ref{con:Injectivity_of_the_assembly_map_for_the_maximal_group_C_upper_ast-algebra})
  and from the Farrell--Jones Conjecture for algebraic
  $L$-theory with coefficients in $\IZ$ after inverting $2$,
  see Kreck--L\"uck~\cite[Lemma~23.2 on page~192]{Kreck-Lueck(2005)}, 
  Ranicki~\cite[Proposition~6 on page~300]{Ranicki(1995b)},
  or~\cite[Section~14.8.2]{Lueck(2025book)}. Consequently,
  the class of groups for which the Novikov Conjecture~\ref{con:Novikov_Conjecture}  is known is larger than
  the class of groups for which the Baum--Connes Conjecture or the Full
  Farrell--Jones Conjecture  is known.

  Actually, the Novikov Conjecture~\ref{con:Novikov_Conjecture} is known for a much wider class of groups than the
  union of the two classes because it also follows just from the (Maximal)
  Strong Novikov Conjecture.  For instance, it includes all groups that
  coarsely embed into Hilbert space because they even satisfy
  Conjecture~\ref{con:Injectivity_of_the_assembly_map_for_the_maximal_group_C_upper_ast-algebra},
  see Skandalis--Tu--Yu~\cite{Skandalis-Tu-Yu(2002)} and
  Yu~\cite{Yu(2000)}. Guentner, Higson, and
  Weinberger~\cite{Guentner-Higson-Weinberger(2005)} proved that countable subgroups of almost connected 
  Lie groups, discrete or not, are coarsely embeddable and therefore satisfy the Novikov
  Conjecture.  More information about the status of the Novikov Conjecture~\ref{con:Novikov_Conjecture} can be found
  in~\cite[Section~16.7]{Lueck(2025book)}.

  There are no counterexamples to the Novikov Conjecture~\ref{con:Novikov_Conjecture}  known to the
  authors at the time of writing.

\subsection{The Stable Gromov--Lawson--Rosenberg Conjecture}%
\label{subsec:status_of_stable-gromov-lawson}

The Stable Gro\-mov--Lawson--Rosenberg Conjecture follows from
Conjecture~\ref{con:Injectivity_of_the_assembly_map_for_the_maximal_group_C_upper_ast-algebra},
the injectivity of the maximal Baum--Connes assembly map,  and hence is known to hold
e.g., for groups which coarsely embed into Hilbert space.  In fact, we do not know
of any other way in which the Stable Gromov--Lawson--Rosenberg Conjecture would have been
proven.

Counterexamples are known to the (unstable) original Gromov--Lawson--Rosenberg
Conjecture (\cite{Schick(1998e)},~\cite{Dwyer-Schick-Stolz(2003)}), but at the
time of writing no counterexample has been constructed to the Stable
Gromov--Lawson--Rosenberg Conjecture, nor is there a candidate for a counterexample.


  \subsection{Real versus complex numbers}\label{subsec:Real_versus_complex_numbers}

Let $G$ be a group and $B$ be a real $G$-$C^*$-algebra with complexification $B_{\IC}$.
The assembly map appearing in the Baum--Connes Conjecture with coefficients in $B$ is
bijective if and only if the one with coefficients in $B_{\IC}$ is bijective. After
inverting $2$, the analogous statements hold for injectivity and for surjectivity
separately, where one considers all degrees simultaneously. All this is also true for the
maximal versions and for the versions with $EG$ instead of $\eub{G}$.  These claims are
proved in~\cite[Corollary~2.13 and Theorem~2.14]{Schick(2004real_versus_complex)}.

In particular, the counterexamples
of~\cite{OpenAI(2026A-Torsion-Free-Counterexample-to-Reduced-Baum-Connes-Injectivity-September-23-2026)}
and~\cite{OpenAI(2026An-Irrational-Trace-Counterexample-to-Reduced-Baum-Connes-September-23-2026)},
which are formulated for complex group $C^*$-algebras, also yield counterexamples to the
real versions. In the sequel we show more precisely that the real reduced assembly map is
not surjective in degree $0$ for the group $G_{\sur}$
of~\cite{OpenAI(2026An-Irrational-Trace-Counterexample-to-Reduced-Baum-Connes-September-23-2026)}
and $G_r$ of  Yu~\cite{Yu(2026traces)}
and not rationally injective in degree $2$ for the group $G_{\inj}$
of~\cite{OpenAI(2026A-Torsion-Free-Counterexample-to-Reduced-Baum-Connes-Injectivity-September-23-2026)}.

For $F = \IR, \IC$ recall that we denote by
\begin{eqnarray*}
  \underline{\mu}_F \colon H_n^G(\eub{G};\bfK^{\TOPcat}_{C_r^*(?;F)})  & \to & K_n(C_r^*(G;F));
  \\
  \underline{\mu}^m_F \colon H_n^G(\eub{G};\bfK^{\TOPcat}_{C_m^*(?;F)})  & \to & K_n(C_m^*(G;F));
  \\
  \mu_F^r \colon H_n^G(EG;\bfK^{\TOPcat}_{C_r^*(?;F)})  & \to & K_n(C_r^*(G;F));
  \\
  \mu^m_F \colon H_n^G(EG;\bfK^{\TOPcat}_{C_m^*(?;F)}) & \to & K_n(C_m^*(G;F)),
\end{eqnarray*}
the assembly maps appearing in the reduced and the maximal Baum--Connes Conjecture and in
the reduced and the maximal Strong Novikov Conjecture. Recall that the source of
$\mu^r_{\IR}$ is $KO_n(BG)$ and the source of $\mu^r_{\IC}$ is $K_n(BG)$. Denote by
\begin{eqnarray*}
  c \colon K_n(C_r^*(G;\IR)) & \to & K_n(C_r^*(G;\IC));
  \\
  \res \colon K_n(C_r^*(G;\IC)) & \to & K_n(C_r^*(G;\IR)),
\end{eqnarray*}
the map given by complexification and the map given by restriction of scalars, and
analogously for the sources of the assembly maps, both for $\eub{G}$ and for $EG$, and
for the maximal group $C^*$-algebras. Then $\res \circ c$ is multiplication by
$2$ and $c\circ \res =1+\tau$, where $\tau$ is induced by complex conjugation. Moreover, $c$
and $\res$ are compatible with the assembly maps. In particular, $c$ is rationally
injective.

We now discuss the counterexamples to the Baum--Connes Conjecture (for complex
$C^*$-algebras) 
of~\cite{OpenAI(2026An-Irrational-Trace-Counterexample-to-Reduced-Baum-Connes-September-23-2026),Yu(2026traces),OpenAI(2026A-Torsion-Free-Counterexample-to-Reduced-Baum-Connes-Injectivity-September-23-2026)}
and their consequences for the real versions.

\emph{Surjectivity.}
Let $\tr_F \colon K_0(C_r^*(G;F)) \to \IR$ be the homomorphism induced by the canonical
trace for $F = \IR,\IC$. We have $\tr_{\IR} = \tr_{\IC} \circ c$. Since the image of
$\tr_{\IC} \circ \underline{\mu}_{\IC}$ consists of rational numbers by
L\"uck~\cite[Theorem~0.3]{Lueck(2002d)}, the same is true for
$\tr_{\IR} \circ \underline{\mu}_{\IR} = \tr_{\IC} \circ \underline{\mu}_{\IC}
\circ c$.

For arbitrary $r\in (0,1)$, Yu constructs a group $G_r$ and a projection
$b_r \in C_r^*(G_{r};\IC)$ with trace $\tr_{\IC}([b_r])=r$. It is not a priori clear that
the projection $b_r$ can be arranged to lie in $C_r^*(G_r;\IR)$ (although it seems likely
that this can be achieved). In any event, the class $\res([b_r]) \in K_0(C_r^*(G_{r};\IR))$
satisfies $\tr_{\IR}(\res([b_r])) = 2 \cdot \tr_{\IC}([b_r])$. Hence, if $r$ is
irrational, $\res([b_r])$ has irrational trace and does not lie in the image of
$\underline{\mu}_{\IR}$, so the real Baum--Connes assembly map for $G_r$ is not
surjective in degree $0$.

Analogously one can  argue for $G_{\sur}$.

\emph{Injectivity.}
Let $i \colon \IZ^2 \to G_{\inj}$ be the inclusion
from~\cite{OpenAI(2026A-Torsion-Free-Counterexample-to-Reduced-Baum-Connes-Injectivity-September-23-2026)}
and identify $T^2 = B\IZ^2$. The kernel class
of~\cite{OpenAI(2026A-Torsion-Free-Counterexample-to-Reduced-Baum-Connes-Injectivity-September-23-2026)}
is $h = (Bi)_*[D_{T^2}] \in K_0(BG_{\inj})$, where $[D_{T^2}]$ is the class of the spin
Dirac operator. It has infinite order and satisfies $\mu^r_{\IC}(h) = 0$. The torus $T^2$
is spin, so its real Dirac operator defines a class $[D_{T^2}^{\IR}] \in KO_2(T^2)$. Its
complexification is $[D_{T^2}]$ under the Bott periodicity identification
$K_2(T^2) \cong K_0(T^2)$. Put $h_{\IR} := (Bi)_*[D_{T^2}^{\IR}] \in KO_2(BG_{\inj})$.
Then $c(h_{\IR}) = h$ has infinite order, hence so does $h_{\IR}$.

Recall e.g.~from~\cite[Corollary~2.4]{Schick(2004real_versus_complex)} that
after inverting $2$, there is a natural isomorphism, compatible with the
assembly map
\begin{equation}
  \label{eq:K_real_complex_split}
  KO_*(\cdot)\left[1/2\right]\oplus KO_{*+2}(\cdot)\left[1/2\right]
  \xrightarrow{c\oplus \beta^{-1}\circ c} K_*(\cdot)\left[1/2\right],
  \end{equation}
  where $\beta$ is the Bott-periodicity isomorphism.

This gives rise to the following commutative diagram
\[
  \xymatrix@C=3em{KO_0(T^2)[1/2] \oplus KO_2(T^2)[1/2] \ar[r]^-{\cong} \ar[d]^{(Bi)_*}
    &
    K_0(T^2)[1/2] \ar[d]^{(Bi)_*}
    \\
    KO_0(BG_{\inj})[1/2] \oplus KO_2(BG_{\inj})[1/2] \ar[r]^-{\cong} \ar[d]^{\mu^r_{\IR}}
    &
    K_0(BG_{\inj})[1/2] \ar[d]^{\mu^r_{\IC}}
    \\
    K_0(C^*_r(G_{\inj};\IR))[1/2] \oplus K_2(C^*_r(G_{\inj};\IR))[1/2] \ar[r]^-{\cong}
    &
    K_0(C^*_r(G_{\inj};\IC))[1/2].
  }
\]
Here, the class $[D^{\IR}_{T^2}]\in KO_2(T^2)$ is mapped to $h_\IR = (Bi)_*([D^{\IR}_{T^2}])\in KO_2(BG_{\inj})$
and then to the non-zero class $h\in
K_0(BG_{\inj})\left[1/2\right]$, but its image under $\mu^r_\IC$  is  zero  in
$K_0(C^*_r(G_{\inj};\IC))\left[1/2\right]$.

By commutativity, a non-zero multiple of $[D^{\IR}_{T^2}]\in KO_2(T^2)$ has non-zero
image in $KO_2(BG_{\inj})\otimes\IQ$ but is mapped to zero in
$K_2(C^*_r(G_{\inj};\IR))$ under $\mu^r_\IR$.
 So $G_{\inj}$ is also a
torsion-free counterexample to the real version of the Strong Novikov Conjecture.
Since $G_{\inj}$ is torsion-free, we can take $\eub{G_{\inj}} = EG_{\inj}$, so this is also
a counterexample to the injectivity part of the real Baum--Connes Conjecture.

Note that the example uses $KO_2$ and not $KO_0$. Indeed, we have an
isomorphism $\IZ\cong KO_0(*)\to KO_0(T^2)$, but the images of the classes
from $KO_0(*)$ in $K_0(C^*_r(G;\IR))$ are detected by the canonical trace and
therefore never lie in the kernel of $\mu^r_{\IR}$.

On the other hand, consider the torsion-free group $G_{\inj}\times\IZ^k$ and identify
$T^k = B\IZ^k$. Taking the exterior product of $h_{\IR}$ with the class
$[D^{\IR}_{T^k}]\in KO_k(T^k)$ of the real Dirac operator on $T^k$ and using
the K\"unneth formula and the compatibility of the assembly map with exterior products,
we obtain an element of infinite order in $KO_{2+k}(B(G_{\inj}\times\IZ^k))$ which is
mapped to an element of finite order under $\mu^r_{\IR}$. Hence $G_{\inj}\times\IZ^k$
is a counterexample to the rational injectivity of the real reduced assembly map
in degree $2+k$.

As in the complex case, this is not a counterexample to the real version of the Maximal
Strong Novikov Conjecture. The maximal assembly maps are also compatible with $c$, so
$c(\mu^m_{\IR}(h_{\IR})) = \mu^m_{\IC}(h)$. This element has infinite order by
Hanke--Schick~\cite[Theorem~1.2]{Hanke-Schick(2008)}. Hence
$\mu^m_{\IR}(h_{\IR})$ has infinite order as well.


\section{Relating these conjectures}%
\label{sec:Relating_these_Conjectures}

\typeout{---------------------------------- Relating these conjectures --------------------------}


\subsection{The conjectures due to Baum--Connes and Farrell--Jones}%
\label{subsec:Baum--Connes_and_Farrell--Jones}

In the sequel $[1/2]$ stands for inverting $2$ at the level of spectra or abelian groups.
Note that for every spectrum $\bfE$ we have a natural isomorphism
$\pi_n(\bfE)[1/2] \xrightarrow{\cong} \pi_n(\bfE[1/2])$.

The canonical transformations give rise to the following commutative diagram, where all arrows marked with $\cong$
are known to be isomorphisms. 

\begin{equation}
  \xymatrix{%
    H_n^G(\eub{G};\bfL^{\langle - \infty \rangle} _{\IZ}) [1/2] \ar[r]  \ar[d]_l^{\cong}
    &
    L^{\langle -\infty \rangle}_n(\IZ G)[1/2] \ar[d]^{\id}_{\cong}
    \\
    H_n^G(\eub{G};\bfL^{\langle - \infty \rangle} _{\IZ} [1/2]) \ar[r]
    &
    L^{\langle -\infty \rangle}_n(\IZ G)[1/2]
    \\
    H_n^G(\eub{G};\bfL^p_{\IZ} [1/2]) \ar[d]_{i_1}^{\cong}  \ar[u]^{i_0}_{\cong} \ar[r]
    &
    L^p_n(\IZ G)[1/2] \ar[d]^{j_1}_{\cong} \ar[u]_{j_0}^{\cong}
    \\
    H_n^G(\eub{G};\bfL^p_{\IQ} [1/2])\ar[d]_{i_2}^{\cong}   \ar[r]
    &
    L^p_n(\IQ G)[1/2] \ar[d]^{j_2}
    \\
    H_n^G(\eub{G};\bfL^p_{\IR} [1/2]) \ar[d]_{i_3}^{\cong}  \ar[r]
    &
    L^p_n(\IR G)[1/2] \ar[d]^{j_3}
    \\
    H_n^G(\eub{G};\bfL^p_{C_r^*(?;\IR )} [1/2])  \ar[r]
    &
    L^p_n(C_r^*(G;\IR))[1/2]
    \\
    H_n^G(\eub{G};\bfK^{\TOPcat}_{C_r^*(?;\IR)} [1/2])  \ar[r]^{\strut \quad\underline{\mu}_{\IR}[1/2]} \ar[u]^{i_4}_{\cong}
    &
    K_n (C_r^*(G;\IR))[1/2] \ar[u]_{j_4}^{\cong}
    \\
    H_n^G(\eub{G};\bfK^{\TOPcat}_{C_r^*(?;\IR)} )[1/2] \ar@{>->}[d]_{c}  \ar[u]^l_{\cong} \ar[r]^{\strut\quad\underline{\mu}_{\IR}[1/2]}
    &
    K_n (C_r^*(G;\IR))[1/2] \ar@{>->}[d]^{c}  \ar[u]^{\cong}_{\id}
    \\
    H_n^G(\eub{G};\bfK^{\TOPcat}_{C_r^*(?;\IC)})[1/2] \ar[r]^{\strut\quad\underline{\mu}_{\IC}[1/2]}
    &
    K_n (C_r^*(G;\IC))[1/2].
  }
  \label{really_big_diagram}
\end{equation}
Here all horizontal maps are assembly maps and the vertical arrows are induced by
transformations of functors $\GROUPOIDS^{\inj} \to \SPECTRA$ except for the maps denoted by  $l$.
These transformations are induced
in an obvious way  except the one from $\bfK^{\TOPcat}_{C_r^*(?;\IR)} [1/2]$ to
$\bfL^p_{C_r^*(?;\IR )} [1/2]$, which is very intricate and carried out
in Land--Nikolaus~\cite{Land-Nikolaus(2018)} and
Land--Nikolaus--Schlichting~\cite{Land-Nikolaus-Schlichting(2023)}.  Indeed,
on the spectrum level it does not
exist without inverting $2$. Since it is a weak equivalence, the
maps $i_4$ and $j_4$ are bijections.

On the level of homotopy groups the comparison between the algebraic $L$-theory and the
topological $K$-theory of a real and of a complex $C^*$-algebra is explained for instance
in~\cite[Theorem~10.78 on page~307]{Lueck(2025book)}. Specifically, we obtain isomorphisms
\begin{eqnarray}
  & & K_n (A)[1/2]\xrightarrow{\cong}  L^p_n(A)[1/2] , \quad \text{if} \; A \; \text{is a real}\; C^*\text{-algebra;}
      \label{Lp_to_KO_on_group_level_after_inverting_2}
  \\
  & & K_n (A)\xrightarrow{\cong}   L^p_n(A) , \quad  \text{if} \; A \; \text{is a complex}\; C^*\text{-algebra.}
      \label{Lp_to_K_on_group_level}
\end{eqnarray}
We recall from Land--Nikolaus--Schlichting~\cite[Theorem~B]{Land-Nikolaus-Schlichting(2023)}
that there also is a precise, but a bit more complicated, description
of $L_*^p(A)$ for real $C^*$-algebras in terms of  $KO_*(A)$.

The maps denoted by $l$ are isomorphisms by general results about localizations. The
bijectivity of the maps $i_0$ and $j_0$ follows from the Rothenberg
sequences, see for instance~\cite[Section~13.5 and Subsection~15.9.3]{Lueck-Macko(2024)}. Note that for every finite
group $H$ we have $\IR H = C_r^*(H;\IR)$. Since by  Ranicki~\cite[Proposition~22.34 on page~252]{Ranicki(1992)}
each of the following maps is a bijection
\[
  L^p_n(\IZ H)[1/2] \xrightarrow{\cong} L^p_n(\IQ H)[1/2] \xrightarrow{\cong} L^p_n(\IR H)[1/2]
  \xrightarrow{\cong} L^p_n(C_r^*(H;\IR))[1/2],
\]
we conclude from the equivariant Atiyah--Hirzebruch spectral sequence,
see~\cite[Theorem~12.48 on page~355]{Lueck(2025book)}, that the vertical arrows $i_1$, $i_2$, and
$i_3$ are isomorphisms.  The arrow $j_1$ is bijective by Ranicki~\cite[page~376]{Ranicki(1981)}.

The lowermost vertical arrows $c$ are split injective, a splitting being given by
$\frac{1}{2}\res$, see Subsection~\ref{subsec:Real_versus_complex_numbers}. If we add the
summand $KO_{n+2}(\cdot)\left[1/2\right]$ to the source, with the map $\beta^{-1}\circ c$,
we get an isomorphism by~\eqref{eq:K_real_complex_split}.

The following conjecture is already raised as a question in
Kreck--L\"uck~\cite[Remark~23.14 on page~197]{Kreck-Lueck(2005)}, see also
Land--Nikolaus~\cite[Conjecture~1 in Subsection~5.2]{Land-Nikolaus(2018)}.

\begin{conjecture}[Passage for $L$-theory from $\IQ G$ to $\IR G$ to $C^*_r(G;\IR)$]%
\label{con:Passage_for_L-theory_from_QG_to_RG_to_Cast_r(G;IR)}
  The maps $j_2$ and $j_3$  appearing in diagram~\eqref{really_big_diagram} are bijective for every group $G$ and $n \in \IZ$.
\end{conjecture}

Evidently, these are two conjectures put together. In particular, we ask whether the following weaker part of
Conjecture~\ref{con:Passage_for_L-theory_from_QG_to_RG_to_Cast_r(G;IR)} is true:

\begin{conjecture}[Passage for $L$-theory from $\IQ G$ to $\IR G$]%
\label{con:Passage_for_L-theory_from_QG_to_RG}
  The map
  \[
  j_2 \colon L^p_n(\IQ G)[1/2] \to L^p_n(\IR G)[1/2]
\]
appearing in diagram~\eqref{really_big_diagram} is bijective for every group $G$ and $n \in \IZ$.
\end{conjecture}

Note that by the structure of~\eqref{really_big_diagram} this
conjecture is strongly related to the validity of the relevant isomorphism conjectures:

\begin{lemma}\label{lem:FJC_and_BC} Let $G$ be a group.

  \begin{enumerate}

  \item\label{lem:FJC_and_BC:FJC_and_BC_imply_Passage} If $G$ satisfies the
    $L$-theoretic Farrell--Jones Conjecture with coefficients in the ring $R$ for $R = \IQ$
    and $R = \IR$ after  inverting $2$, see~\cite[Conjecture~13.6  on page~379]{Lueck(2025book)},
    then it also
    satisfies Conjecture~\ref{con:Passage_for_L-theory_from_QG_to_RG}. If $G$
    in addition satisfies the real  version of
    the Baum--Connes Conjecture, see~\cite[Conjecture~14.9 on page~418]{Lueck(2025book)}, then $G$
    also satisfies Conjecture~\ref{con:Passage_for_L-theory_from_QG_to_RG_to_Cast_r(G;IR)};

  \item\label{lem:FJC_and_BC_FJ:equivalent}  Suppose  that $G$ satisfies
    Conjecture~\ref{con:Passage_for_L-theory_from_QG_to_RG_to_Cast_r(G;IR)}. Then the  group  $G$
    satisfies the $L$-theoretic Farrell--Jones Conjecture for the ring $\IZ$ after
    inverting $2$, see~\cite[Conjecture~13.6  on page~379]{Lueck(2025book)}, if and only if $G$
    satisfies the real version of the Baum--Connes Conjecture,
    see~\cite[Conjecture~14.9  on page~418]{Lueck(2025book)}, after inverting $2$;

  \item\label{lem:FJC_and_BC_FJ:injectivity} Suppose that the assembly map appearing in
    the complex version of the Baum--Connes Conjecture,
    see~\cite[Conjecture~14.9 on page~418]{Lueck(2025book)}, is (split) injective after inverting
    $2$. Then the assembly map appearing in the $L$-theoretic Farrell--Jones Conjecture with
    coefficients in the ring $\IZ$, see~\cite[Conjecture~13.6  on page~379]{Lueck(2025book)}, is
    (split) injective after inverting $2$.

  \end{enumerate}
\end{lemma}
\begin{proof} See~\cite[Lemma~15.90 on page~473]{Lueck(2025book)}.
\end{proof}

\begin{theorem}[Explanation of the failure of the Baum--Connes Conjecture  in terms of the Farrell--Jones Conjecture]%
  \label{the:Explanation_of_the_failure_the_Baum--Connes_Conjecture_in_terms_of_the_Farrell--Jones_Conjecture}
 \ \\ 
Let $G$ be a group. Suppose one of the following conditions holds:
\begin{itemize}

\item $G$ satisfies the Full Farrell--Jones Conjecture;

\item the assembly map
  \[
    H_n^G(\eub{G};\bfL^{\langle - \infty \rangle} _{\IZ}[1/2]) \to L_n^{\langle - \infty
      \rangle}(\IZ G)[1/2]
  \]
  is bijective and $G$ satisfies Conjecture~\ref{con:Passage_for_L-theory_from_QG_to_RG}.

\end{itemize}

Then the  assembly map 
\[
H_n^G(\eub{G};\bfK^{\TOPcat}_{C_r^*(?;\IR)})[1/2]  \to K_n(C_r^*(G;\IR ))[1/2] 
\]
is injective or surjective, respectively, if and only if the map
\[
j_3 \colon L^p_n(\IR G)[1/2] \to L^p_n(C_r^*(G;\IR))[1/2]
\]
is injective or surjective, respectively.
\end{theorem}
\begin{proof}
  In both cases the horizontal arrow for $\IR$ in~\eqref{really_big_diagram} is bijective:
  the horizontal arrow for $\IZ$ is bijective, the map $j_2$ is bijective (in the first case
  by Lemma~\ref{lem:FJC_and_BC}~\ref{lem:FJC_and_BC:FJC_and_BC_imply_Passage}), and all
  other vertical arrows above $j_3$ and $i_3$ are bijective. Since also $i_3$, $i_4$, $j_4$,
  and the maps $l$ are bijective, the claim follows from a diagram chase.
\end{proof}

In light of this, the counterexamples to the Baum--Connes Conjecture actually
give counterexamples to Conjecture~\ref{con:Passage_for_L-theory_from_QG_to_RG_to_Cast_r(G;IR)}:

\begin{proposition}\label{prop:counterex_to_passage_L_alg_Cstar}
  For the groups $G_{\sur}$
  in~\cite{OpenAI(2026An-Irrational-Trace-Counterexample-to-Reduced-Baum-Connes-September-23-2026)}
  or $G_r$ for irrational $r$ in~\cite{Yu(2026traces)} which give counterexamples to the
  surjectivity of the assembly map of the Baum--Connes Conjecture without coefficients,
  the map $j_3$ appearing in diagram~\eqref{really_big_diagram} is not surjective for
  $n=0$.  Hence Conjecture~\ref{con:Passage_for_L-theory_from_QG_to_RG_to_Cast_r(G;IR)} is
  not true in general.
\end{proposition}
\begin{proof}
  By Theorem~\ref{the:FC_and_Novikov_are_true_for_BC_surjectivity_counterexamples} these
  groups satisfy the Full Farrell--Jones Conjecture. As explained in
 Subsection~\ref{subsec:Real_versus_complex_numbers}, the real assembly map
  $\underline{\mu}_{\IR}$ is not surjective for $n=0$, and this remains true after
  inverting $2$, since the trace of $2^k \cdot \res([b_r])$ is irrational for every
  $k \ge 0$, and analogously for $G_{\sur}$. Now apply
  Theorem~\ref{the:Explanation_of_the_failure_the_Baum--Connes_Conjecture_in_terms_of_the_Farrell--Jones_Conjecture}.
\end{proof}

As a consequence, the question which remains open is whether the algebraic
comparison predicted in Conjecture~\ref{con:Passage_for_L-theory_from_QG_to_RG} holds.

We will discuss in
Section~\ref{sec:Some_arguments_in_favour_of_the_Full_Farrell--Jones_Conjecture_the_Bost_Conjecture_or_the_Novikov_Conjecture}
that the groups mentioned in Proposition~\ref{prop:counterex_to_passage_L_alg_Cstar} which
give rise to counterexamples to
Conjecture~\ref{con:Passage_for_L-theory_from_QG_to_RG_to_Cast_r(G;IR)} all do satisfy the
Full Farrell--Jones Conjecture and hence by Lemma~\ref{lem:FJC_and_BC} also
Conjecture~\ref{con:Passage_for_L-theory_from_QG_to_RG}.

The counterexamples to surjectivity are detected by elements of
$K_0(C^*_r(G;\IC))$ with irrational trace, whereas the trace is rational on the
image of the assembly map by~\cite[Theorem~0.3]{Lueck(2002d)}. In light of
diagram~\eqref{really_big_diagram} this raises the question whether the trace
takes only rational values on $L^p_0(\IR G)[1/2]$:

\begin{conjecture}[$L$-theoretic Trace Conjecture]\label{conj:L_theory_trace}
  The canonical trace map
  \begin{equation*}
    \tr^{\IR}_G\colon L^p_0(\IR G)[1/2]\to \IR
  \end{equation*}
  defined as the composite
  \begin{equation*}
    \tr^{\IR}_G = \tr_{\IR}\circ j_4^{-1}\circ j_3 \colon L_0^p(\IR G)[1/2] \to L_0^p(C^*_r(G;\IR))[1/2] \to K_0(C^*_r(G;\IR))[1/2]\to\IR
  \end{equation*}
  takes values in $\IQ$ for every group $G$.
\end{conjecture}

Note that there is an obvious analog of
Theorem~\ref{the:Explanation_of_the_failure_the_Baum--Connes_Conjecture_in_terms_of_the_Farrell--Jones_Conjecture}
for the maximal group $C^*$-algebra.

This implies for a group $G$ satisfying the Full Farrell--Jones Conjecture that our target
Conjecture~\ref{con:Injectivity_of_the_assembly_map_for_the_maximal_group_C_upper_ast-algebra}
holds after inverting $2$ for $F = \IR$ if and only if the map
 \begin{equation*}
   L^p_n(\IR  G)[1/2] \to L^p_n(C_m^*(G;\IR))[1/2]
 \end{equation*}
 is injective.

 Since one also has the following commutative diagram, there are perfect analogs of the
 discussion above for $F = \IC$:

\begin{equation}
  \xymatrix{%
     H_n^G(\eub{G};\bfL^p_{\IC} [1/2]) \ar[d]_{i_3^{\IC}}^{\cong}  \ar[r]
    &
    L^p_n(\IC G)[1/2] \ar[d]^{j_3^{\IC}}
    \\
    H_n^G(\eub{G};\bfL^p_{C_r^*(?;\IC )} [1/2])  \ar[r]
    &
    L^p_n(C_r^*(G;\IC))[1/2]
    \\
    H_n^G(\eub{G};\bfK^{\TOPcat}_{C_r^*(?;\IC)} [1/2])  \ar[r] \ar[u]^{i_4^{\IC}}_{\cong}
    &
    K_n (C_r^*(G;\IC))[1/2] \ar[u]_{j_4^{\IC}}^{\cong}
    \\
    H_n^G(\eub{G};\bfK^{\TOPcat}_{C_r^*(?;\IC)} )[1/2]  \ar[u]^{l^{\IC}}_{\cong} \ar[r]
    &
    K_n (C_r^*(G;\IC))[1/2].   \ar[u]^{\cong}_{\id}
  }
  \label{really_big_diagram_over_C}
\end{equation}


\subsection{The  Bost Conjecture  and the Baum--Connes Conjecture}\label{subsec:Bost_and_Baum--Connes}

We have the following commutative diagram for $F = \IR,\IC$:
\begin{equation}
  \xymatrix{H_n^G(\eub{G};\bfK^{\TOPcat}_{L^1(?;F)}) \ar[r] \ar[d]^i_{\cong}
    &
    K_n(L^1(G;F)) \ar[d]^q
    \\
    H_n^G(\eub{G};\bfK^{\TOPcat}_{C_r^*(?;F)})  \ar[r] 
    &
    K_n (C_r^*(G;F))
  }
  \label{Bost-Baum_Connes_diagram}
\end{equation}
where the isomorphism $i$ is given by Corollary~\ref{corol:LHS_BC_equality}, the
homomorphism $q$ is induced by the canonical inclusion $L^1(G;F) \to C^*_r(G;F)$, and the
horizontal maps are the assembly maps.

\begin{theorem}[Explanation of the failure of the Baum--Connes Conjecture  in terms of the Bost Conjecture]%
  \label{the:Explanation_of_the_failure_the_Baum--Connes_Conjecture_in_terms_of_the_Bost_Conjecture}
  \ \\
  Let $G$ be a group and $F = \IR,\IC$. Suppose that $G$ satisfies the Bost Conjecture
  without coefficients, i.e., the assembly map
  \begin{equation*}
   \underline{\mu}_{L^1}\colon  H_n^G(\eub{G};\bfK^{\TOPcat}_{L^1(?;F)}) \to K_n(L^1(G;F ))
  \end{equation*}
  is bijective.

Then the  assembly map 
\[
H_n^G(\eub{G};\bfK^{\TOPcat}_{C_r^*(?;F)}) \to K_n(C_r^*(G;F))
\]
is injective or surjective, respectively, if and only if the map
\[
q \colon K_n(L^1(G;F)) \to K_n(C_r^*(G;F))
\]
is injective or surjective, respectively.
\end{theorem}
\begin{proof}This follows from diagram~\eqref{Bost-Baum_Connes_diagram}, since $i$ is bijective.
\end{proof}

Once one has worked out the construction of  the super-exponential decay Fr\'echet
algebra proposed in Problem~\ref{pro:Frechet_group_algebra}, one can, for a
finitely generated group $G$,  extend the
diagram~\eqref{Bost-Baum_Connes_diagram} to the following diagram
\[
  \xymatrix{
    H_n^G(\eub{G};\bfK^{\TOPcat}_{\calr(?;F)}) \ar[r] \ar[d]^{i'}_{\cong}
    &
    K_n(\calr(G;F)) \ar[d]^{q'}
    \\
    H_n^G(\eub{G};\bfK^{\TOPcat}_{L^1(?;F)}) \ar[r] \ar[d]^i_{\cong}
    &
    K_n(L^1(G;F)) \ar[d]^q
    \\
    H_n^G(\eub{G};\bfK^{\TOPcat}_{C_r^*(?;F)})  \ar[r] 
    &
    K_n (C_r^*(G;F)).
  }
\]


\subsection{The Novikov Conjecture and the Stable Gromov--Lawson--Rosenberg
  Conjecture in relation to the Baum--Connes Conjecture
  and the  Farrell--Jones Conjecture}%
\label{subsec:Novikov_follows_from_both_Baum--Connes_and_Farrell--Jones}

The Novikov Conjecture~\ref{con:Novikov_Conjecture} holds for $G$ if $G$ satisfies the
Farrell--Jones Conjecture for algebraic $L$-theory with coefficients in the ring with
involution $\IZ$ after inverting $2$. This follows from~\cite[Lemma~13.38 on
page~391]{Lueck(2025book)} combined with Kreck--L\"uck~\cite[Lemma~23.2 on
page~192]{Kreck-Lueck(2005)} or Ranicki~\cite[Proposition~6 on page~300]{Ranicki(1995b)}.
In particular, the Novikov Conjecture~\ref{con:Novikov_Conjecture} follows from the Full
Farrell--Jones Conjecture.

The Novikov Conjecture~\ref{con:Novikov_Conjecture}  also follows from the
Baum--Connes Conjecture for the reduced group $C^*$-algebra over $\IC$,
see for instance~\cite[Theorem~14.29 on page~422]{Lueck(2025book)},
see also  Kasparov~\cite[\S~9]{Kasparov(1995)},~\cite{Kasparov(1993)}, or
Kaminker--Miller~\cite{Kaminker-Miller(1985)}.

Actually in both cases the rational injectivity of the corresponding assembly maps is
sufficient to conclude that the Novikov Conjecture~\ref{con:Novikov_Conjecture} is true,
and even the Maximal Strong Novikov
Conjecture~\ref{con:Maximal_Strong_Novikov_Conjecture}, i.e., the rational injectivity of
the maximal Baum--Connes assembly map $\mu^m_F$ for $BG$, implies the Novikov
Conjecture~\ref{con:Novikov_Conjecture}.

The Stable Gromov--Lawson--Rosenberg Conjecture follows from
Conjecture~\ref{con:Injectivity_of_the_assembly_map_for_the_maximal_group_C_upper_ast-algebra},
the (integral) injectivity of the maximal Baum--Connes assembly map. Hence it
also follows from all stronger variants of this conjecture, in particular the
injectivity for the reduced version, and the isomorphism versions, i.e., the
reduced and maximal Baum--Connes Conjecture.

Rational injectivity alone is not sufficient, since there are also torsion obstructions to
the existence of a Riemannian metric of positive scalar curvature.

There is no known relation between the Stable Gromov--Lawson--Rosenberg
Conjecture and the Farrell--Jones Conjectures.


\section{Some arguments in favour of the
  Full Farrell--Jones Conjecture, the Bost Conjecture, or the Novikov Conjecture}%
\label{sec:Some_arguments_in_favour_of_the_Full_Farrell--Jones_Conjecture_the_Bost_Conjecture_or_the_Novikov_Conjecture}

\typeout{----------------------------- Some arguments in favour    -------------------------------}

We have already mentioned that OpenAI has constructed counterexamples to the reduced
Baum--Connes Conjecture without coefficients, where the assembly maps fail to be rationally
injective for some torsion-free discrete group,
see~\cite{OpenAI(2026A-Torsion-Free-Counterexample-to-Reduced-Baum-Connes-Injectivity-September-23-2026)},
or to be surjective for some finitely generated discrete group,
see~\cite{OpenAI(2026An-Irrational-Trace-Counterexample-to-Reduced-Baum-Connes-September-23-2026)}.

At the time of writing, there are no counterexamples to the Full Farrell--Jones Conjecture, the Bost Conjecture
with coefficients (in $C^*$-algebras), the Novikov Conjecture, and the Stable Gromov--Lawson--Rosenberg Conjecture
known to the authors. This raises the following question.

\begin{question}\label{que:conjectures_true}
  Are the Full Farrell--Jones Conjecture, the Bost Conjecture with coefficients,
  the Novikov Conjecture, or the Stable Gromov--Lawson--Rosenberg Conjecture true for all groups?
\end{question}

The authors tend to believe that the answer to this question  is negative,
although it is clear that the class of groups for which they hold is substantially larger than the class of groups
for which the Baum--Connes Conjecture is true.
Nevertheless, in this section we discuss some arguments in favour of the
conjectures of Bost, Farrell--Jones, and Novikov and of the Stable Gromov--Lawson--Rosenberg Conjecture,
and why it is much harder to disprove them
than the Baum--Connes Conjecture.


\subsection{The known  counterexamples to the surjectivity of the Baum--Connes assembly map satisfy
  the Full Farrell--Jones Conjecture  and
Conjecture~\ref{con:Injectivity_of_the_assembly_map_for_the_maximal_group_C_upper_ast-algebra_with_coefficients}
on Injectivity of the Maximal Baum--Connes Assembly map}%
\label{subsec:The_counterexamples_to_the_surjectivity__of_BC_satisfy_the_other_conjectures}

We note here that for the proof of
Conjecture~\ref{con:Injectivity_of_the_assembly_map_for_the_maximal_group_C_upper_ast-algebra_with_coefficients}
we use the new inheritance results established in
Subsection~\ref{subsec:Consequence_for_Conjecture_on_Injectivity_of_BC_max}.

\begin{theorem}\label{the:FC_and_Novikov_are_true_for_BC_surjectivity_counterexamples}
  The groups $G_{\sur}$ appearing in the counterexamples to the surjectivity of the
  assembly map of the Baum--Connes Conjecture without coefficients
  in~\cite{OpenAI(2026An-Irrational-Trace-Counterexample-to-Reduced-Baum-Connes-September-23-2026)}
  and the groups $G_r$ and $\widetilde{G_r}$ appearing in Yu~\cite{Yu(2026traces)}
  satisfy the Full Farrell--Jones Conjecture and
  Conjecture~\ref{con:Injectivity_of_the_assembly_map_for_the_maximal_group_C_upper_ast-algebra_with_coefficients}.
  Hence they also satisfy
  Conjecture~\ref{con:Injectivity_of_the_assembly_map_for_the_maximal_group_C_upper_ast-algebra},
  the Novikov Conjecture~\ref{con:Novikov_Conjecture}, and the Stable Gromov--Lawson--Rosenberg
  Conjecture~\ref{conj:GLR}.
\end{theorem}
\begin{proof}
  We start with the group $G_{\sur}$ for which it is proved
  in~\cite{OpenAI(2026An-Irrational-Trace-Counterexample-to-Reduced-Baum-Connes-September-23-2026)}
  that the assembly map of the Baum--Connes Conjecture without coefficients is not surjective
  and the image of $\tr \colon K_0(C^*_r(G_{\sur};\IC)) \to \IR$ contains
  irrational numbers. We have a decomposition as a semidirect product
  $G_{\sur} = V \rtimes \Gamma$, where $V$ is a countable
  abelian group and $\Gamma$ is one of the groups constructed by
  Osajda~\cite{Osajda(2020)}.  These groups $\Gamma$ are directed
  colimits of hyperbolic groups $\Gamma_n$.  Hence $\Gamma$ satisfies the Full Farrell--Jones
Conjecture, see~\cite[Theorem~16.1~(ia) and~(iif) on pages~481 and~482]{Lueck(2025book)}
  (and the Bost Conjecture with coefficients, see
  Bartels--Echterhoff--L\"uck~\cite[Theorem~1.9]{Bartels-Echterhoff-Lueck(2008colim)}).
  Hence $G_{\sur}$ satisfies the Full Farrell--Jones Conjecture by~\cite[Theorem~16.1~(ic)
  and~(iic) on pages~481 and~482]{Lueck(2025book)}.  This implies that it also
  satisfies the Novikov Conjecture~\ref{con:Novikov_Conjecture}. By construction, we obtain $G_{\sur}$ as
  directed colimit of the extensions $V \rtimes \Gamma_n$ with the hyperbolic
  groups $\Gamma_n$. These are groups acting on the hyperbolic Cayley graph of
  $\Gamma_n$ with stabilizers the amenable group $V$. By Ozawa~\cite[Theorem~1]{Ozawa(2006boundary)}
  they hence act amenably on a compact space, i.e., are
  exact in the sense of~\cite{Ozawa(2006boundary)}. By our new inheritance
  result from Section~\ref{sec:Inheritance}, specifically by
  Theorem~\ref{the:Consequence_for_Conjecture_on_Injectivity_of_BC_max}~%
\ref{item:max_BC_inj_for_exact_and_dir_colim_exact}
the group $G_{\sur}$ satisfies
Conjecture~\ref{con:Injectivity_of_the_assembly_map_for_the_maximal_group_C_upper_ast-algebra}
and Conjecture~\ref{con:Injectivity_of_the_assembly_map_for_the_maximal_group_C_upper_ast-algebra_with_coefficients}.

 The same argument works for the groups $G_r$ appearing in Yu~\cite{Yu(2026traces)}, since
  they are colimits of groups $G_{r,n}$ which, like the groups $V \rtimes \Gamma_n$ above,
  are extensions $1 \to V_{r,n} \to G_{r,n} \to Q_{r,n} \to 1$ of abelian groups $V_{r,n}$
  by hyperbolic groups $Q_{r,n}$.

    The groups $\widetilde{G_r} = G_r \ast \IZ$ satisfy the
  Full Farrell--Jones Conjecture by~\cite[Theorem~16.1~(iig) on
  page~483]{Lueck(2025book)} and Conjecture~\ref{con:Injectivity_of_the_assembly_map_for_the_maximal_group_C_upper_ast-algebra_with_coefficients}
  by Theorem~\ref{the:Consequence_for_Conjecture_on_Injectivity_of_BC_max}~%
\ref{the:Consequence_for_Conjecture_on_Injectivity_of_BC_max:amalgamated_products}.

The Stable Gromov--Lawson--Rosenberg Conjecture follows from
  Conjecture~\ref{con:Injectivity_of_the_assembly_map_for_the_maximal_group_C_upper_ast-algebra}
  for $F = \IR$ by Stolz~\cite{Stolz(2002)}, see
  Subsection~\ref{subsec:status_of_stable-gromov-lawson}.

    \end{proof}

\begin{remark}\label{rem:Bost_for_surjectivity_counterexamples}
  We are convinced that the known counterexamples to the surjectivity of the
  Baum--Connes assembly map also satisfy the Bost Conjecture with
  coefficients.

  The Bost Conjecture with coefficients holds for hyperbolic groups, see
  Lafforgue~\cite[Theorem~0.0.2]{Lafforgue(2002)}. We are interested in groups which are
  extensions of abelian (hence amenable) kernel groups by hyperbolic quotient
  groups. Ozawa~\cite[Theorem 1]{Ozawa(2006boundary)} shows that such
  groups act amenably on a compact Hausdorff space.
  This is a main input in~\cite[Sections~1 and~2]{Lafforgue(2002)}, and we
  expect that one can directly show with the methods there that the Bost Conjecture with
  coefficients holds for these extensions. Alternatively, recall for inspiration that the
  Baum--Connes Conjecture with coefficients has the following inheritance property, see
  Oyono-Oyono~\cite{Oyono-Oyono(2001)}.  Given any exact sequence of groups
  \begin{equation*}
    1 \to K \to G \xrightarrow{p}  Q \to 1,
  \end{equation*}
  it holds
  for $G$ if it holds for $Q$ and for $p^{-1}(H)$ for any finite subgroup $H \subseteq Q$.
  The proof of this inheritance property should carry over to the setting of the Bost
  Conjecture, and we leave it to the reader to check the
  details. This should imply that the Bost
  Conjecture with coefficients holds for $G_{\sur}$. 

   As above, the same argument works for the groups $G_r$ appearing in Yu~\cite{Yu(2026traces)}.

    Finally, for the groups $\widetilde{G_r} =G_r*\IZ$ one should clarify whether a
    version of the Pimsner exact sequence for free products also holds for the
    $K$-theory of $L^1(G;F)$, which we expect. The Bost Conjecture for $\widetilde{G_r}$
    does then follow exactly as in the proof of
    Theorem~\ref{the:Consequence_for_Conjecture_on_Injectivity_of_BC_max}~%
\ref{the:Consequence_for_Conjecture_on_Injectivity_of_BC_max:amalgamated_products}. 
\end{remark}


     \subsection{The known counterexamples to  the 
       injectivity of the Baum--Connes assembly map  satisfy
       the Full Farrell--Jones Conjecture and
       Conjecture~\ref{con:Injectivity_of_the_assembly_map_for_the_maximal_group_C_upper_ast-algebra_with_coefficients}}
    \label{subsec:The_counterexamples_to_the_Injectivity__of_BC_satisfy_the_other_conjectures}

In this subsection we deal with the groups appearing in the counterexamples to the
injectivity of the reduced Baum--Connes assembly map
in~\cite{OpenAI(2026A-Torsion-Free-Counterexample-to-Reduced-Baum-Connes-Injectivity-September-23-2026)}.
We briefly recall their construction,
see~\cite[Sections~6 and~9]{OpenAI(2026A-Torsion-Free-Counterexample-to-Reduced-Baum-Connes-Injectivity-September-23-2026)}.
Let
\[
  \mathsf{H} = \langle x,y,z \mid [x,y] = z, [x,z] = [y,z] = 1\rangle
\]
be the integral $3$-dimensional Heisenberg group. One constructs a connected countable locally finite graph $X$ whose
oriented edges are labelled by the elements of a countable set $S$ and carry voltages in
$\mathsf{H}$. The labelling is folded, i.e., at each vertex each signed letter is
assigned to at most
one outgoing edge. The graph $X$ contains a base vertex $v_*$ and two loops based at
$v_*$, whose voltages are $x$ and $y$ and whose edges carry private letters, i.e., letters
which do not occur on any other edge of $X$. Let $\widetilde{X}$ be the associated voltage
cover. By definition, its vertices are the pairs $(v,h)$ for a vertex $v$ of $X$ and $h \in \mathsf{H}$, and an
edge $e \colon v \to w$ of $X$ with voltage $h_e$ lifts to the edges
$(v,h) \to (w,hh_e)$ carrying the label of $e$. The group $\mathsf{H}$ acts freely on $\widetilde{X}$
by deck transformations $f\cdot (v,h) = (v,fh)$. The graph $\widetilde{X}$ is connected,
see~\cite[Lemma~6.1]{OpenAI(2026A-Torsion-Free-Counterexample-to-Reduced-Baum-Connes-Injectivity-September-23-2026)}.
Define
\begin{equation}
  \Gamma = \langle S \mid \operatorname{lab}(c) \;\text{for every closed walk $c$ in $\widetilde{X}$}\rangle,
  \label{Lambda_for_G_inj}
\end{equation}
where a walk is a sequence of consecutive edges without backtracking and $\operatorname{lab}(c)$
is the word read along $c$. The group $\Gamma$ is torsion-free and contains
$\mathsf{H}$ as a subgroup, see~\cite[Proposition~6.4 and
Proposition~7.11]{OpenAI(2026A-Torsion-Free-Counterexample-to-Reduced-Baum-Connes-Injectivity-September-23-2026)}.
The group $G_{\inj}$ is a finitely generated subgroup of $\Gamma$ containing $\mathsf{H}$,
see~\cite[Lemma~8.9 and
Subsection~9.2]{OpenAI(2026A-Torsion-Free-Counterexample-to-Reduced-Baum-Connes-Injectivity-September-23-2026)}.
(Actually there is a sequence of such constructions, indexed by an accuracy parameter $\nu$,
and $\Gamma = \Gamma_{\nu}$ for one fixed sufficiently large $\nu$.)

The construction is designed such that the following two estimates hold for a function
$m$ from the set of vertices of $X$ to the real numbers $\ge 10^6$, which we pull back to
$\widetilde{X}$,
see~\cite[Lemma~6.1~(4) and~(5)]{OpenAI(2026A-Torsion-Free-Counterexample-to-Reduced-Baum-Connes-Injectivity-September-23-2026)}:
\begin{enumerate}
\item\label{G_inj_estimate:cycles}
  Every simple cycle $C$ in $\widetilde{X}$ satisfies $|C| > 6.03 \cdot m(v)$ for every vertex
  $v$ of $C$;
\item\label{G_inj_estimate:pieces}
  If two immersed paths in $\widetilde{X}$ read the same word, but their projections to
  $X$ are different paths, then their common length is less than $1.003 \cdot m(v)$, where
  $v$ is the initial vertex of either of them.
\end{enumerate}

Recall that a finitely generated group $G$ is called \emph{hyperbolic relative} to a
finite collection $\{H_1, \ldots, H_k\}$ of subgroups of $G$ if it is relatively
hyperbolic with respect to this collection of peripheral subgroups in the sense of
Bowditch, Farb, and Osin. For finitely generated groups this is equivalent to the
characterization by Dru\c{t}u--Osin--Sapir in terms of asymptotically tree-graded Cayley
graphs, which is used in~\cite{Han(2025)}.

\begin{theorem}\label{the:G_inj}
  Let $G_{\inj}$ be one of the groups appearing as counterexamples to the injectivity of
  the reduced Baum--Connes assembly map
  in~\cite{OpenAI(2026A-Torsion-Free-Counterexample-to-Reduced-Baum-Connes-Injectivity-September-23-2026)}.
  Then:
  \begin{enumerate}
  \item\label{the:G_inj:colimit} The group $G_{\inj}$ is the colimit of a directed system
    of groups $G_n$, $n \ge n_0$, such that each $G_n$ is a subgroup of a finitely
    generated group $\Gamma_n$ which is hyperbolic relative to a finite collection of
    subgroups, each of which is isomorphic to the integral Heisenberg group $\mathsf{H}$
    (in fact, all of them are conjugate).  In particular, each $G_n$ is exact;

  \item\label{the:G_inj:FJ}
    The group $G_{\inj}$ satisfies the Full Farrell--Jones Conjecture and hence the
    Novikov Conjecture~\ref{con:Novikov_Conjecture};

    \item\label{the:G_inj:max}
    For every real or complex $G_{\inj}$-$C^*$-algebra $A$ the assembly map
    \[
      H_n^{G_{\inj}}(\eub{G_{\inj}};\bfK^{\TOPcat}_{C_m^*(?;A)}) \to K_n(C_m^*(G_{\inj};A))
    \]
    is injective for every $n \in \IZ$. In particular, $G_{\inj}$ satisfies
    Conjecture~\ref{con:Injectivity_of_the_assembly_map_for_the_maximal_group_C_upper_ast-algebra_with_coefficients},
    Conjecture~\ref{con:Injectivity_of_the_assembly_map_for_the_maximal_group_C_upper_ast-algebra},
    the Maximal Strong Novikov Conjecture~\ref{con:Maximal_Strong_Novikov_Conjecture} for $F = \IR, \IC$,
    and the Stable Gromov--Lawson--Rosenberg Conjecture~\ref{conj:GLR}.
  \end{enumerate}
\end{theorem}
\begin{proof}~\ref{the:G_inj:colimit}
  Choose finite connected subgraphs $X_1 \subseteq X_2 \subseteq \cdots$ of $X$ such that
  $X = \bigcup_{n \ge 1} X_n$ and each $X_n$ contains $v_*$ and the two loops based at
  $v_*$. Let $\widetilde{X_n} \subseteq \widetilde{X}$ be the preimage of $X_n$ under the
  projection $\widetilde{X} \to X$. It is an $\mathsf{H}$-invariant subgraph whose edges are
  labelled by the finite set $S_n \subseteq S$ of letters occurring on the edges of $X_n$.
  It is connected, since any vertex $(v,h)$ of $\widetilde{X_n}$ can be reached from
  $(v_*,1)$ by first running through words in the two loops, whose voltages $x$ and $y$
  generate $\mathsf{H}$, and then lifting a path in $X_n$ from $v_*$ to $v$. Define
  \[
    \Gamma_n = \langle S_n \mid \operatorname{lab}(c) \;\text{for every closed walk $c$ in $\widetilde{X_n}$}\rangle.
  \]
  Since $\widetilde{X_n} \subseteq \widetilde{X_{n+1}} \subseteq \widetilde{X}$, every
  relator of $\Gamma_n$ is a relator of $\Gamma_{n+1}$ and of $\Gamma$. Hence the
  inclusions $S_n \subseteq S_{n+1} \subseteq S$ induce homomorphisms
  $\Gamma_n \to \Gamma_{n+1} \to \Gamma$. Since every closed walk in
  $\widetilde{X}$ is finite, its projection lies in $X_n$ for some $n$, and hence the walk
  itself lies in $\widetilde{X_n}$. Therefore we get
  $\Gamma = \colim_{n \to \infty} \Gamma_n$.

  Next we show that each $\Gamma_n$ is hyperbolic relative to a finite collection of
  subgroups, each of which is isomorphic to $\mathsf{H}$ (in fact, all of them are conjugate).
    The $S_n$-labelled graph $\widetilde{X_n}$ is folded and connected. Note that a folded
  labelling is the same as a reduced labelling in the sense of~\cite[Section~2.1]{Han(2025)}.
  Every label-preserving automorphism $\alpha$ of $\widetilde{X_n}$ is a deck
  transformation. Namely, the private letter of one of the two loops based at $v_*$,
  call this loop $e_0$, occurs only on the lifts of $e_0$. Hence there is a deck
  transformation $f$ such that   $f \circ \alpha$ fixes a lift of $e_0$ and hence its initial vertex.
Since  $\widetilde{X_n}$ is connected and folded, an automorphism fixing a vertex fixes every
  path starting at this vertex and hence is the identity. Thus the group of
  label-preserving automorphisms of $\widetilde{X_n}$ is $\mathsf{H}$.

  Recall that a \emph{piece} of a labelled graph $\Delta$ is a path $p$ which admits two
  label-preserving maps $\phi_1, \phi_2 \colon p \to \Delta$ such that there is no
  label-preserving automorphism $\alpha$ of $\Delta$ with $\phi_2 = \alpha \circ \phi_1$,
  see~\cite[Definition~2.1]{Han(2025)}. Consider a piece $p$ of $\widetilde{X_n}$. If the
  projections of $\phi_1(p)$ and $\phi_2(p)$ to $X$ agree, then $\phi_1$ and $\phi_2$ differ
  by a deck transformation due to the uniqueness of lifts of paths, a contradiction. Hence
  these projections differ. The label of $p$ is a freely reduced word, since $p$ is a
  reduced labelled path in the sense of~\cite[Definition~2.1]{Han(2025)}. Since the
  labelling of $\widetilde{X_n}$ is folded, a path in $\widetilde{X_n}$ is immersed if and
  only if its word is freely reduced. Hence both $\phi_1(p)$ and $\phi_2(p)$ are immersed.
For $i = 1,2$ let $v_i$ be the initial vertex of $\phi_i(p)$. The
  estimate~\ref{G_inj_estimate:pieces} above, which holds for $\widetilde{X_n}$ since
  $\widetilde{X_n}$ is a subgraph of $\widetilde{X}$, implies $|p| < 1.003 \cdot m(v_i)$
  for $i = 1,2$. Suppose that $p$ is contained in a simple cycle $C$ of
  $\widetilde{X_n}$, i.e., $\phi_i(p) \subseteq C$ for $i =1$ or $i=2$. Then $v_i$
  lies on $C$ and the estimate~\ref{G_inj_estimate:cycles} implies
  \[
    |p| < 1.003 \cdot m(v_i) < \frac{1.003}{6.03} \cdot |C| < \frac{1}{6}\cdot |C|.
  \]
  Hence $\widetilde{X_n}$ is a $Gr'(1/6)$-labelled graph in the sense
  of~\cite[Definition~2.2]{Han(2025)}. Moreover, every piece $p$ satisfies
  $|p| < 1.003 \cdot \max\{m(v) \mid v \in X_n\}$, and the maximum exists since $X_n$ is
  finite. Hence the pieces of $\widetilde{X_n}$ have uniformly bounded length.

  The group defined by $\widetilde{X_n}$ in the sense of~\cite[Section~2.1]{Han(2025)} is presented
  by the labels of the simple cycles in $\widetilde{X_n}$. It agrees with $\Gamma_n$,
  since every closed walk in a graph is homotopic relative to its base point to a product
  of conjugates of simple cycles and the label of a closed walk depends only on its
  homotopy class as an element in the free group on $S_n$. Now we conclude
  from~\cite[Corollary~1.4 and Lemma~2.6]{Han(2025)}, applied to the graph
  $\widetilde{X_n}$, which is labelled by the finite set $S_n$ and has precisely one
  component, that $\Gamma_n$ is hyperbolic relative to a subgroup which is isomorphic to
  the group of label-preserving automorphisms of $\widetilde{X_n}$, namely, to $\mathsf{H}$.

  This conclusion does not depend on how the peripheral subgroups are chosen in the proof
  of~\cite[Corollary~1.4]{Han(2025)}. Namely, by~\cite[Theorem~1.2]{Han(2025)} each
  peripheral subgroup is the stabilizer in $\Gamma_n$ of an embedded component of
  $\widetilde{X_n}$. Since $\widetilde{X_n}$ is connected, all embedded components are
  $\Gamma_n$-translates of one another, see the paragraph
  after~\cite[Definition~2.4]{Han(2025)}, and hence their stabilizers are conjugate to one
  another and isomorphic to $\mathsf{H}$ by~\cite[Lemma~2.6]{Han(2025)}. The collection of
  peripheral subgroups is not empty, since otherwise $\Gamma_n$ would be hyperbolic, which
  is impossible, since $\Gamma_n$ contains a subgroup isomorphic to $\mathsf{H}$ and hence
  one isomorphic to $\IZ^2$. Below we only use that $\Gamma_n$ is hyperbolic relative to a
  finite collection of subgroups each of which is isomorphic to $\mathsf{H}$.

  Since $G_{\inj} \subseteq \Gamma$ is finitely generated and
  $\Gamma = \colim_{n \to \infty} \Gamma_n$, we can choose $n_0$ and finitely many
  elements $\gamma_1, \ldots, \gamma_k$ in $\Gamma_{n_0}$ whose images in $\Gamma$
  generate $G_{\inj}$. For $n \ge n_0$ let $G_n \subseteq \Gamma_n$ be the subgroup
  generated by the images of $\gamma_1, \ldots, \gamma_k$. The structure maps
  $\Gamma_n \to \Gamma_{n'}$ for $n_0 \le n \le n'$ restrict to maps $G_n \to G_{n'}$.
  Since directed colimits preserve injectivity, the map
  $\colim_{n \to \infty} G_n \to \colim_{n \to \infty} \Gamma_n = \Gamma$ is injective.
  Its image is the subgroup generated by the images of $\gamma_1, \ldots, \gamma_k$, namely
  $G_{\inj}$. Hence $G_{\inj} = \colim_{n \to \infty} G_n$.

  The group $\mathsf{H}$ is nilpotent and hence amenable and in particular exact. Here,
  we use the definition of exactness of~\cite{Ozawa(2006boundary)}, i.e., that
  the group acts topologically amenably on a compact Hausdorff space. A finitely
  generated group which is hyperbolic relative to exact subgroups is exact,
  see Ozawa~\cite[Corollary~3]{Ozawa(2006boundary)}. Hence $\Gamma_n$ is exact. Since exactness
  passes to subgroups, $G_n$ is exact.
  \\[1mm]~\ref{the:G_inj:FJ}
  The integral Heisenberg group $\mathsf{H}$ is solvable and hence satisfies the Full Farrell--Jones
  Conjecture by~\cite[Theorem~16.1~(ic) on page~481]{Lueck(2025book)}. A group which is hyperbolic
  relative to subgroups satisfying the Full Farrell--Jones Conjecture satisfies the Full
  Farrell--Jones Conjecture by~\cite[Theorem~16.21 on page~497]{Lueck(2025book)}.
  Hence each $\Gamma_n$ satisfies the Full
  Farrell--Jones Conjecture. Since the Full Farrell--Jones Conjecture is inherited under
  directed colimits and passes to subgroups, see
  Subsection~\ref{subsec:Status_of_the_Full_Farrell-Jones_Conjecture}, it holds for
  $\Gamma = \colim_{n \to \infty} \Gamma_n$ and hence for $G_{\inj} \subseteq \Gamma$.
  The Novikov Conjecture~\ref{con:Novikov_Conjecture} follows from the Full Farrell--Jones Conjecture, see
  Subsection~\ref{subsec:Novikov_follows_from_both_Baum--Connes_and_Farrell--Jones}.
  \\[1mm]~\ref{the:G_inj:max}
We have shown in~\ref{the:G_inj:colimit} that $G_{\inj}$ is the directed
colimit of countable exact groups. Hence by
Theorem~\ref{the:Consequence_for_Conjecture_on_Injectivity_of_BC_max}~%
\ref{item:max_BC_inj_for_exact_and_dir_colim_exact}
it satisfies
Conjecture~\ref{con:Injectivity_of_the_assembly_map_for_the_maximal_group_C_upper_ast-algebra_with_coefficients}.

Since $G_{\inj}$ is torsion-free, we have $\eub{G_{\inj}} = EG_{\inj}$, and hence the
Maximal Strong Novikov Conjecture~\ref{con:Maximal_Strong_Novikov_Conjecture} for
$F = \IR,\IC$ is the special case $A = F$ with the trivial action.

The Stable Gromov--Lawson--Rosenberg Conjecture follows from
  Conjecture~\ref{con:Injectivity_of_the_assembly_map_for_the_maximal_group_C_upper_ast-algebra}
  for $F = \IR$ by Stolz~\cite{Stolz(2002)}, see
  Subsection~\ref{subsec:status_of_stable-gromov-lawson}.
\end{proof}

\begin{remark}\label{rem:G_inj}
  Theorem~\ref{the:G_inj} shows that the assembly map for the maximal group $C^*$-algebra
  with real or complex coefficients is injective for groups for which the reduced Baum--Connes
  assembly map is not even rationally injective. Note that the group $G_{\inj}$ itself
  is not exact, since otherwise the reduced Baum--Connes assembly map for $G_{\inj}$ would
  be injective by Higson~\cite{Higson(2000)} or Skandalis--Tu--Yu~\cite{Skandalis-Tu-Yu(2002)}.
  So $G_{\inj}$ is a directed colimit of exact groups which is not exact, as is the
  case for the groups constructed by Osajda~\cite{Osajda(2020)}.

  The group $G_{\inj}$ is not described explicitly
  in~\cite{OpenAI(2026A-Torsion-Free-Counterexample-to-Reduced-Baum-Connes-Injectivity-September-23-2026)}.
  It is the subgroup of $\Gamma$ generated by $\mathsf{H}$ and by the finitely many group
  elements which occur in polynomial approximations of a $K$-theoretic witness,
  see~\cite[Lemma~8.9]{OpenAI(2026A-Torsion-Free-Counterexample-to-Reduced-Baum-Connes-Injectivity-September-23-2026)}.
  The proof of Theorem~\ref{the:G_inj} uses about $G_{\inj}$ only that it is a finitely
  generated subgroup of $\Gamma$. Hence assertions~\ref{the:G_inj:colimit}
  and~\ref{the:G_inj:max} of Theorem~\ref{the:G_inj} hold for every finitely generated
  subgroup of $\Gamma$, and assertion~\ref{the:G_inj:FJ} holds for every subgroup of
  $\Gamma$. Assertion~\ref{the:G_inj:max} also holds for $\Gamma$ itself, since
  $\Gamma = \colim_{n \to \infty} \Gamma_n$ is a directed colimit of exact groups.

  The proof of Theorem~\ref{the:G_inj} was proposed by the AI Claude (Anthropic).
\end{remark}

\subsection{Does the strategy for finding counterexamples to the surjectivity
  of the Baum--Connes assembly map extend to
the conjectures of Farrell--Jones or Bost?}%
\label{subsec:Does_the_strategy_for_finding_counterxamples_to_the_surjectivity_of_the_Baum--Connes_assembly_map_extends_to_FJ}
The basic idea for the counterexample to surjectivity of the assembly map appearing in the Baum--Connes
Conjecture without coefficients is to find an element in the topological $K$-theory of the
reduced group $C^*$-algebra with irrational trace, since the trace of any element in the
image of the assembly map is rational by L\"uck~\cite[Theorem~0.3]{Lueck(2002d)}.
Actually, for every number $r$ in $(0,1)$ there is a finitely generated group $G$
such that $r$ can be realized as the trace of an element of
 the topological $K$-theory of the reduced group $C^*$-algebra of  $G$, see Yu~\cite{Yu(2026traces)}.

So in order to
apply this method to find counterexamples to the Farrell--Jones Conjecture for algebraic
$L$-theory with coefficients in the ring with involution $\IZ $ after inverting $2$ or to
the Bost Conjecture without coefficients, one would like to show that the composite
\begin{multline}
  L_0^{\langle - \infty \rangle} (\IZ G)[1/2] \xrightarrow{j_0^{-1}} L_0^p(\IZ G)[1/2]
  \xrightarrow{j_1}  L_0^p(\IQ G)[1/2] \xrightarrow{j_2}  L_0^p (\IR G)[1/2]
  \\
 \xrightarrow{j_3}  L_0^p (C^*_r(G;\IR))[1/2]  
 \xrightarrow{j_4^{-1}}  K_0(C^*_r(G;\IR))[1/2] \xrightarrow{\tr} \IR
 \label{trace-composite_FJ}
\end{multline}
or  the composite
\begin{equation}
K_0(L^1(G;\IR))[1/2] \xrightarrow{q} K_0(C^*_r(G;\IR))[1/2]
\xrightarrow{\tr} \IR
\label{trace-composite_Bost}
\end{equation}
has an irrational number in its image, since then we would get
from
the diagrams~\eqref{really_big_diagram} and~\eqref{Bost-Baum_Connes_diagram} counterexamples
to the Farrell--Jones Conjecture for algebraic
$L$-theory with coefficients in the ring with involution $\IZ $ after inverting $2$ or  to
the Bost Conjecture without coefficients.

Note  that the composite
\[
L_0^p (\IR G)[1/2]\xrightarrow{ j_3}  L_0^p (C^*_r(G;\IR))[1/2]  
\xrightarrow{j_4^{-1}}  K_0(C^*_r(G;\IR))[1/2] \xrightarrow{\tr} \IR
\]
is given by the $L^2$-signature, since
there is an explicit isomorphism
\[
L^p_0(\caln(G)) \xrightarrow{\cong} K_0(\caln(G))
\]
for the complex group von Neumann algebra $\caln(G)$,
see~\cite[Theorem~9.31~(1) and~(3) on page~349]{Lueck(2002)}, and the trace
$\tr \colon K_0(C^*_r(G;\IR))[1/2] \to \IR$ factorizes as the composite
\[
  K_0(C^*_r(G;\IR))[1/2]  \to K_0(C^*_r(G;\IC))[1/2]  \to K_0(\caln(G))[1/2]
  \xrightarrow{\dim_{\caln(G)}} \IR.
\]
Since $j_0$ and $j_1$ are bijective, the image of~\eqref{trace-composite_FJ}
is the same as the image of the composite  of the $L^2$-signature homomorphism
\[
\sign^{(2)} \colon L_0^p (\IR G)[1/2] \to \IR
\]
with $j_2 \colon L_0^p(\IQ G)[1/2] \to   L_0^p (\IR G)[1/2]$. For
more information about the $L^2$-signature we refer for instance
to~\cite{Lueck-Schick(2003),Lueck-Schick(2005)}.

Note that the Farrell--Jones Conjecture for algebraic $L$-theory with coefficients in
the ring with involution $\IZ $ after inverting $2$ implies that the image of the
map~\eqref{trace-composite_FJ} is contained in $\IQ$, whereas the Bost Conjecture without
coefficients implies that the image of the map~\eqref{trace-composite_Bost} is contained in $\IQ$. So
Theorem~\ref{the:FC_and_Novikov_are_true_for_BC_surjectivity_counterexamples} implies for the groups appearing
in the counterexamples to the surjectivity of the assembly map of the Baum--Connes Conjecture
without coefficients
in~\cite{OpenAI(2026An-Irrational-Trace-Counterexample-to-Reduced-Baum-Connes-September-23-2026)}
or Yu~\cite{Yu(2026traces)} that the map~\eqref{trace-composite_FJ} has an image
contained in $\IQ$ and that the map
\[j_3 \colon  L^p_0(\IR G)[1/2] \to L^p_0(C_r^*(G;\IR))[1/2]
\]
is not surjective, see Proposition~\ref{prop:counterex_to_passage_L_alg_Cstar}.
The corresponding statement for the map~\eqref{trace-composite_Bost}
would follow from the Bost Conjecture for these groups. We expect that it holds, but we
only sketch an argument in
Remark~\ref{rem:Bost_for_surjectivity_counterexamples}.

So this approach to finding counterexamples to the Farrell--Jones Conjecture using a group
$G$ for which there is an element in the topological $K$-theory of the
reduced group $C^*$-algebra with irrational trace
only makes sense if one can find other groups than the ones appearing as counterexamples 
in~\cite{OpenAI(2026An-Irrational-Trace-Counterexample-to-Reduced-Baum-Connes-September-23-2026)}
and Yu~\cite{Yu(2026traces)}. The same holds for the Bost Conjecture, provided that
these groups indeed satisfy the Bost Conjecture, see
Remark~\ref{rem:Bost_for_surjectivity_counterexamples}.

\smallskip


\subsection{Functoriality of the assembly maps}\label{subsec:Functoriality_of_the_assembly_maps}
The Baum--Connes Conjecture has always been under the suspicion of being false for the following reason.
The source of the assembly map
\[
H_n^G(\eub{G};\bfK^{\TOPcat}_{C_r^*(?;F)}) \to K_n(C_r^*(G;F))
\]
is functorial under arbitrary group homomorphisms, which is not directly true for the target,
since the functor sending a group to its reduced group $C^*$-algebra is definitely
not functorial under arbitrary group homomorphisms,
see~\cite[Remark~14.20 on page~420]{Lueck(2025book)}.
This problem does not occur  for the assembly maps appearing in the Full Farrell--Jones Conjecture,
the Baum--Connes Conjecture for the maximal group $C^*$-algebra, and  the Bost Conjecture,
since $RG$, $C^*_m(G;F)$, and $L^1(G;F)$ are functorial under arbitrary group homomorphisms.

\smallskip


\subsection{The $L^1$-Bass Conjecture}\label{subsec:The_L_upper_1_Bass_Conjecture}
Let $G$ be a group and $F = \IR,\IC$.  Denote by $\con(G)$ the set of conjugacy classes of elements in $G$.
Let $L^1(\con(G);F)$ be the $F$-vector space of formal sums $\sum_{(g) \in \con(G)} \lambda_{(g)} \cdot (g)$
with coefficients $\lambda_{(g)}\in F$
which are $L^1$-summable, i.e., $\sum_{(g) \in \con(G)} |\lambda_{(g)}| < \infty$.
Using the Hattori--Stallings rank, one gets a homomorphism
\[
\HS_{L^1(G;F)} \colon K_0(L^1(G;F)) \to L^1(\con(G);F).
\]
Let $\con(G)_f$ be the subset of $\con(G)$ consisting of elements $(g)$ for which $g$ has finite order.
Denote by
\[
  F[\con(G)_f] \subseteq L^1(\con(G);F)
\]
the $F$-vector space of elements $\sum_{(g) \in \con(G)} \lambda_{(g)} \cdot (g)$ for which there is a finite subset
$S \subseteq \con(G)_f$ satisfying  $\lambda_{(g)} \not = 0 \implies (g) \in S$. Note  that
$F[\con(G)_f]$ can be identified with $\bigoplus_{(g) \in \con(G)_f} F$.

\begin{conjecture}[$L^1$-Bass Conjecture]\label{con:L_upper_1_Bass_Conjecture} The group $G$ satisfies the
  \emph{$L^1$-Bass Conjecture} if the image of
  $\HS_{L^1(G;F)} \colon K_0(L^1(G;F)) \to L^1(\con(G);F)$ is contained in $F[\con(G)_f]$.
\end{conjecture}

The Bost Conjecture without coefficients implies the $L^1$-Bass Conjecture~\ref{con:L_upper_1_Bass_Conjecture},
see Berrick--Chatterji--Mislin~\cite[Theorem~2.1]{Berrick-Chatterji-Mislin(2004)}.
The $L^1$-Bass Conjecture~\ref{con:L_upper_1_Bass_Conjecture}  holds unconditionally for all groups $G$
by~\cite{OpenAI(2026The-l1-Bass-Conjecture-for-Discrete-Groups-October-5-2026)}.

This shows that it is challenging to find counterexamples to the Bost Conjecture since any such
counterexample must satisfy the $L^1$-Bass
Conjecture~\ref{con:L_upper_1_Bass_Conjecture}.

\smallskip


\subsection{The classical Bass Conjecture for fields of characteristic zero}%
\label{subsec:The_classical_Bass_Conjecture_for_fields_of_characteristic_zero}

Let $G$ be a group and $R$ be a commutative ring. Let $\class(G,R)$ be the $R$-module of
class functions with values in $R$, i.e., maps $\con(G) \to R$ with finite support, or,
equivalently, the free $R$-module with $\con(G)$ as basis.  Using the Hattori--Stallings
rank, one can define for every commutative ring $R$ a homomorphism
\[
\HS_{RG} \colon K_0(RG) \to \class(G,R).
\]
Let $R[\con(G)_f] \subseteq \class(G,R)$ be the $R$-submodule of functions $f \colon \con(G) \to R$
for which there exists a finite subset $S \subseteq \con(G)_f$ satisfying $f((g)) \not = 0 \implies (g) \in S$.
Note  that $R[\con(G)_f]$ can be identified with $\bigoplus_{(g) \in \con(G)_f} R$, which is the set of functions
$\con(G)_f \to R$ with finite support.

\begin{conjecture}[Bass Conjecture for fields of characteristic zero]%
\label{con:Bass_Conjecture_for_fields_of_characteristic_zero}
  The group $G$ satisfies the \emph{Bass Conjecture for fields of characteristic zero}
  if for every field $F$ of characteristic zero the image of  $\HS_{FG} \colon K_0(FG) \to \class(G,F)$
  is contained in $F[\con(G)_f]$.
\end{conjecture}

\begin{remark}\label{rem_FJC_implies_classical_Bass}
The Full Farrell--Jones Conjecture implies the Bass Conjecture for fields of characteristic
zero~\ref{con:Bass_Conjecture_for_fields_of_characteristic_zero},
see~\cite[Theorem~2.96 on page~57 and Theorem~13.65 on page~405]{Lueck(2025book)}. The
Bass Conjecture~\ref{con:Bass_Conjecture_for_fields_of_characteristic_zero} for the case $F = \IC$  follows from the
$L^1$-Bass Conjecture~\ref{con:L_upper_1_Bass_Conjecture},
see Berrick--Chatterji--Mislin~\cite[Lemma~1.5~(a)]{Berrick-Chatterji-Mislin(2004)}.
Using~\cite[Remark~2.84 on page~54]{Lueck(2025book)}
it is not hard to prove  that the Bass Conjecture
for $\IC$ implies the 
Bass Conjecture for fields of characteristic zero~\ref{con:Bass_Conjecture_for_fields_of_characteristic_zero}.
Hence the  Bass Conjecture for fields of characteristic zero~\ref{con:Bass_Conjecture_for_fields_of_characteristic_zero}
is true for all groups $G$.
\end{remark}

This shows that it is not so easy to find counterexamples to the Full Farrell--Jones Conjecture since any such
counterexample does satisfy the
Bass Conjecture for fields of characteristic zero~\ref{con:Bass_Conjecture_for_fields_of_characteristic_zero}.


\subsection{The Bass Conjecture for integral domains}%
\label{subsec:The_classical_Bass_Conjecture_for_integral_domains}

\begin{conjecture}[Bass Conjecture for integral domains as coefficients]%
\label{con:Bass_Conjecture_for_integral_domains}%
Let $R$ be a commutative integral domain and let $G$ be a group. Let
$g \in G$ be an element in $G$. Suppose that either the order $|g|$ is
infinite or that the order $|g|$ is finite and not invertible in $R$.

Then for every finitely generated projective $RG$-module $P$ the value of
its Hattori--Stallings rank $\HS_{RG}(P)$ at $(g)$ is trivial.
\end{conjecture}

Sometimes the Bass Conjecture~\ref{con:Bass_Conjecture_for_integral_domains}
for integral domains as coefficients
is called the \emph{Strong Bass Conjecture}, see Bass~\cite[4.5]{Bass(1979)}.
The \emph{Weak Bass Conjecture}, see Bass~\cite[4.4]{Bass(1979)},
says  for a finitely generated projective $\IZ G$-module $P$ that
the evaluation of its Hattori--Stallings rank at the unit $\HS_{\IZ G}(P)(1)$ agrees
with $\dim_{\IZ}(\IZ \otimes_{\IZ G} P)$. If $P$ is a finitely generated projective $\IZ G$-module, then
$\HS_{\IZ G}(P)(1)$ agrees with the  von Neumann dimension $\dim_{\caln(G)}(\caln(G) \otimes_{\IZ G} P)$,
  see~\cite[Corollary~9.61 on page~362]{Lueck(2002)}.
  The Weak Bass Conjecture follows from the
  Bass Conjecture for integral domains as coefficients~\ref{con:Bass_Conjecture_for_integral_domains}.

  The Bass Conjecture for integral domains as
  coefficients~\ref{con:Bass_Conjecture_for_integral_domains} follows from the Full
  Farrell--Jones Conjecture,
  see~\cite[Theorem~2.101 on page~58 and Theorem~13.65 on  page~405]{Lueck(2025book)}.
  The class of groups for which the Bass Conjecture for integral
  domains as coefficients~\ref{con:Bass_Conjecture_for_integral_domains} is known is
  substantially larger than the class of groups for which the Full Farrell--Jones
  Conjecture is known.

For $R = \IZ$ the Bass Conjecture for integral domains as
  coefficients~\ref{con:Bass_Conjecture_for_integral_domains}, and hence the Weak Bass
  Conjecture, holds for all groups. Namely, Linnell~\cite[Lemma~4.1 and the remarks
  following it]{Linnell(1983b)} has shown for every finitely generated projective
  $\IZ G$-module $P$ that $\HS_{\IZ G}(P)$ vanishes at $(g)$ for every element $g \not= 1$
  of finite order. Since $\HS_{\IZ G}(P)(g) = \HS_{\IC G}(\IC \otimes_{\IZ} P)(g)$, it vanishes
  at $(g)$ for every element $g$ of infinite order by the Bass Conjecture for fields of
  characteristic zero~\ref{con:Bass_Conjecture_for_fields_of_characteristic_zero}, which
  holds for all groups, see
  Subsection~\ref{subsec:The_classical_Bass_Conjecture_for_fields_of_characteristic_zero}.

  The authors are at the time of writing not aware of a proof of the Bass Conjecture for
  integral domains as coefficients~\ref{con:Bass_Conjecture_for_integral_domains} for all
  groups and all commutative integral domains $R$.

More information about the Bass Conjectures can be found
in~\cite{Bass(1976),Bass(1979), Berrick-Chatterji-Mislin(2004), Berrick-Hesselholt(2015), Burger-Valette(1998),
Chatterji-Mislin(2009), Eckmann(1986), Emmanouil(1998a), Emmanouil(1998b), Emmanouil(2006),
Karlsson-Neuhauser(2004), Linnell(1983b), Lueck(2002), Panagopoulos(2008), Schafer(1991), Schafer(2000)}.

\smallskip


\subsection{The Idempotent Conjecture of Kaplansky}%
\label{subsec:The_Idempotent_Conjecture_of_Kaplansky}

\begin{conjecture}[Kaplansky's Idempotent Conjecture]%
\label{con:Idempotent_Conjecture}
Let $F$ be a field and let $G$ be a torsion-free group.
Then every  idempotent $e$  of $FG$ is trivial, i.e., $e$ is equal to $0$ or $1$.
\end{conjecture}

\begin{remark}[Kaplansky's Idempotent Conjecture for prime characteristic]%
  \label{rem:Kaplanskys_Idempotent_Conjecture_for_prime_characteristic}
  If $F$ has prime characteristic $p$, then there is a more general version of
  Conjecture~\ref{con:Idempotent_Conjecture}, where one replaces the condition that $G$ is
  torsion-free by the weaker condition that any finite subgroup $H$ of $G$ is a $p$-group.
\end{remark}

\begin{theorem}[Kaplansky's Idempotent Conjecture in characteristic zero]%
  \label{the:Kaplanskys_Idempotent_Conjecture_in_characteristic_zero}
  Kaplansky's Idempotent Conjecture~\ref{con:Idempotent_Conjecture} is true in characteristic zero.
\end{theorem}

\begin{proof}
  It follows from the Bass Conjecture for fields of characteristic
zero~\ref{con:Bass_Conjecture_for_fields_of_characteristic_zero}, which holds for all groups by
Remark~\ref{rem_FJC_implies_classical_Bass}, using Kaplansky's positivity of the trace,
see~\cite{OpenAI(The-Bass-trace-conjecture-for-complex-group-rings-September-24-2026)}.
  \end{proof}

\begin{remark}[Kaplansky's Idempotent Conjecture in characteristic $2$]%
\label{rem:Status_of_Kaplanskys_Idempotent_Conjecture_in_char_2}
Conjecture~\ref{con:Idempotent_Conjecture} is false for $\IF_2$ and hence for any field of
characteristic $2$.  Namely,
by~\cite[Theorem~1.1]{OpenAI(2026A-Torsion-Free-Group-Algebra-That-Is-Not-Directly-Finite-October-4-2026)}
there are a finitely presented torsion-free group $G$ and elements $a,b,c \in \IF_2G$ with
$ab = 1$, $ac = 0$, and $c \not= 0$. Then $e := ba$ is an idempotent since
$e^2 = b(ab)a = ba = e$. We have $e \not= 0$, since $aeb = (ab)(ab) = 1$, and $e \not= 1$,
since otherwise $c = (ba)c = b(ac) = 0$. Hence $e$ is a non-trivial idempotent in
$\IF_2G$.  In particular, also the more general version of
Remark~\ref{rem:Kaplanskys_Idempotent_Conjecture_for_prime_characteristic} fails for any
field $F$ of characteristic $2$.  Note that $FG$ is not directly finite for this group
$G$.
\end{remark}

 An $R$-module $M$ is called \emph{directly finite} if every $R$-module $N$ satisfying
$M \cong_R M \oplus N$ is trivial. A ring $R$ is called \emph{directly finite} (or
\emph{von Neumann finite}) if it is directly finite as a module over itself, or,
equivalently, if $rs = 1$ implies $sr = 1$ for all $r,s \in R$. A ring is called
\emph{stably finite} if the matrix algebra $\operatorname{M}_{n}(R)$ is directly finite
for all $n \ge 1$.

Stable finiteness for a ring $R$ is equivalent to the following statement.  Every finitely
generated projective $R$-module $P$ whose class in $K_0(R)$ is zero is already the trivial
module, i.e., $0 = [P] \in K_0 ( R)$ implies $P \cong 0$.

The next theorem is taken from Bartels--L\"uck--Reich~\cite[Theorem~1.12]{Bartels-Lueck-Reich(2008appl)}.

\begin{theorem}[The Farrell--Jones Conjecture and Kaplansky's Idempotent  Conjecture]%
\label{the:The_Farrell--Jones_Conjecture_and_Kaplanskys_Idempotent_Conjecture}
  Let $G$ be a group. Let $R$ be a ring whose idempotents are all trivial. Suppose that
  \[
  K_0(R) \otimes_{\IZ} \IQ  \xrightarrow{} K_0(RG) \otimes_{\IZ} \IQ
  \]
  is an isomorphism.

  Then $0$ and $1$ are the only idempotents in $RG$ if one of the
  following conditions is satisfied:

\begin{enumerate}

\item $RG$ is stably finite;

\item $R$ is a field of characteristic zero;

\item $R$ is a skew-field and $G$ is sofic.

\end{enumerate}

\end{theorem}

\begin{remark}\label{rem:Full_FJC_implies_Idempotent_in_char_zero}
Let $G$ be a torsion-free group satisfying the Full Farrell--Jones Conjecture and let $D$
be a skew-field. Then $K_0(D) \to K_0(DG)$ is bijective.
Hence Theorem~\ref{the:The_Farrell--Jones_Conjecture_and_Kaplanskys_Idempotent_Conjecture}
implies that $0$ and $1$ are the only idempotents in $DG$ if $D$ is a field of
characteristic zero, or if $G$ is sofic, or more generally if $DG$ is stably finite.
So the Full Farrell--Jones Conjecture implies the Idempotent
Conjecture~\ref{con:Idempotent_Conjecture} in characteristic zero and for sofic groups in
all characteristics. Recall that the Idempotent Conjecture~\ref{con:Idempotent_Conjecture}
in characteristic zero holds for any torsion-free group by
Theorem~\ref{the:Kaplanskys_Idempotent_Conjecture_in_characteristic_zero}, whereas it is
false in characteristic $2$ by
Remark~\ref{rem:Status_of_Kaplanskys_Idempotent_Conjecture_in_char_2}.
\end{remark}

If $F$ is a field of characteristic zero, then $FG$ is stably finite for every group $G$.
This is proved by Kaplansky~\cite{Kaplanski(1969)}, see also Passman~\cite[Corollary~1.9
on page~38]{Passman(1977)}.  If $D$ is a skew-field and $G$ is a sofic group, then $DG$
is stably finite.  This is proved for free-by-amenable groups by
Ara--O'Meara--Perera~\cite{Ara-Meara-Perera(2002)} and extended to sofic groups by
Elek--Szab{\'o}~\cite[Corollary~4.7]{Elek-Szabo(2004)}.  These results have been extended to
extensions with a finitely generated residually finite group as kernel and a sofic
finitely generated group as quotient by Berlai~\cite{Berlai(2015)}.
By~\cite[Theorem~1.1]{OpenAI(2026A-Torsion-Free-Group-Algebra-That-Is-Not-Directly-Finite-October-4-2026)}
there is a finitely presented torsion-free group $G$ such that $\IF_2 G$ is not directly
finite. This disproves Kaplansky's Direct Finiteness Conjecture. By the result of
Elek--Szab{\'o} mentioned above, such a group $G$ is not sofic.

\begin{theorem}\label{the:Full_Farrell-Jones_Conjecture_and_Idempotent_Conjecture}
  Consider a prime $p$, a field $F$ of characteristic $p$, and a group $G$ such that every
  finite subgroup of $G$ is a $p$-group.  Suppose that $G$ satisfies the Full
  Farrell--Jones Conjecture and that $FG$ is  stably finite.

  Then $0$ and $1$ are the only idempotents in $FG$; in other  words, $G$ satisfies the
  version of the Idempotent Conjecture appearing in
  Remark~\ref{rem:Kaplanskys_Idempotent_Conjecture_for_prime_characteristic}.
\end{theorem}
\begin{proof}
  We conclude
  from~\cite[Conjecture~2.69 on page~50 and Theorem~13.65~(i) and~(iv) on page~405]{Lueck(2025book)}
that the canonical homomorphism
\[
\colim_{H \in \SubGF{G}{\calfin}} K_0(FH)  \to  K_0(FG)
\]
coming from the various inclusions of finite subgroups $H$ of $G$ into
$G$ is an isomorphism after inverting $p$. Consider a finite subgroup $H$ of $G$.
Since  $H$ is by assumption a $p$-group and the field $F$ has
characteristic $p$, the group ring $FH$ is a local ring, and hence the inclusion $F \to FH$
induces an isomorphism $K_0(F) \to K_0(FH)$
by~\cite[Theorem~2.123 on page~65]{Lueck(2025book)}. Since the category $\SubGF{G}{\calfin}$ is connected,
we conclude  that the inclusion $F \to FG$ induces
a map $K_0(F) \to K_0(FG)$ which is an isomorphism after inverting $p$ and hence a rational isomorphism.
Theorem~\ref{the:The_Farrell--Jones_Conjecture_and_Kaplanskys_Idempotent_Conjecture} implies  that
$0$ and $1$ are the only idempotents in $FG$.
\end{proof}

By Theorem~\ref{the:Full_Farrell-Jones_Conjecture_and_Idempotent_Conjecture}, a group $G$ for which
every finite subgroup is a $p$-group together with a field $F$ of prime characteristic $p$
such that $FG$ is stably finite and contains a non-trivial idempotent would be a
counterexample to the Full Farrell--Jones Conjecture.  The counterexample over $\IF_2$ described in
Remark~\ref{rem:Status_of_Kaplanskys_Idempotent_Conjecture_in_char_2}  does not have this property,
since $\IF_2G$ is not directly finite there. It is also consistent with the Full Farrell--Jones Conjecture,
which predicts  that $\widetilde{K}_0(\IF_2 G)$ vanishes, 
since  for the  (left)  $\IF_2 G$-modules $\IF_2G \cdot (1-e) $ generated by $(1 - e)$ and
$\IF_2G \cdot e$ generated by $e$ we get in $K_0(\IF_2G)$
\begin{eqnarray*}
  {[\IF_2G \cdot (1-e)]} & = & 0;
  \\
  {[\IF_2G \cdot e]} & = & {[\IF_2G]},
\end{eqnarray*}                            
by the following argument.

As $e = ba$ is an idempotent, we get $\IF_2G  \cong_{\IF_2 G}  (\IF_2G \cdot e) \oplus (\IF_2G \cdot (1-e))$.
Since we have $aba = a$, we get a well-defined $\IF_2G$-homomorphism
$\IF_2G\to \IF_2G \cdot e$ sending $x$ to  $xa$ and  a well-defined $\IF_2G$-homomorphism
$\IF_2G \cdot e \to \IF_2G$ sending $ye$ to $yeb$. These are inverse to one another.
This implies $\IF_2 G \cong_{\IF_2 G} \IF_2 G \cdot e$ and hence
$\IF_2G \cong_{\IF_2G} \IF_2G \oplus \IF_2G \cdot (1 - e)$.
Therefore $[\IF_2G\cdot(1-e)] = 0$ and $[\IF_2G\cdot e] = [\IF_2G]$ in $K_0(\IF_2G)$.
In particular $\IF_2G\cdot(1-e)$ is a non-trivial finitely generated projective module
with trivial class in $K_0(\IF_2G)$, which illustrates that $\IF_2G$ is not stably finite.

So it is not so easy to find a torsion-free group $G$ which is a counterexample to the Full
Farrell--Jones Conjecture, since $G$ does satisfy the Idempotent
Conjecture~\ref{con:Idempotent_Conjecture} in characteristic zero.


\subsection{The Zero-Divisor Conjecture, the Embedding Conjecture, and the Atiyah Conjecture}%
\label{subsec:The_Zero-Divisor_Conjecture_the_Embedding_Conjecture_and_the_Atiyah_Conjecture}

There are also the \emph{Zero-Divisor Conjecture}
due to Kaplansky, which predicts for any field $F$ and a
  torsion-free group $G$ that $FG$ has no non-trivial zero-divisors, and the
  \emph{Embedding Conjecture} due to Malcev, which
  predicts for any field $F$  and a torsion-free group $G$ that $FG$ can be
  embedded into a skew-field. Obviously, the Embedding Conjecture implies the Zero-Divisor
  Conjecture, which in turn implies the Idempotent
  Conjecture~\ref{con:Idempotent_Conjecture}.

  Counterexamples to the Zero-Divisor Conjecture over the group ring $\IF_2 G$ have been constructed
  in~\cite{OpenAI(2026A-Torsion-Free-Group-Algebra-with-Zero-Divisors-September-23-2026)}.
   The authors are at the time of writing not aware of a counterexample to the Zero-Divisor Conjecture
  over $FG$ for a field $F$  of characteristic zero.
  
The authors are not aware of any proof that the Zero-Divisor Conjecture
follows from the Full Farrell--Jones Conjecture.
So counterexamples to the Zero-Divisor Conjecture do not, as far as is known,
give counterexamples to the Full Farrell--Jones Conjecture.

  Consider a field $F$ with $\IQ\subseteq F \subseteq \IC$ and a torsion-free
  group $G$. Then the \emph{Atiyah Conjecture} predicts that for any finitely presented
  $FG$-module $M$ we get $\dim_{\caln(G)}(\caln(G) \otimes_{FG} M) \in \IZ$,
  see~\cite[Conjecture~10.3 on page~370]{Lueck(2002)}.  This implies that the $L^2$-Betti
  numbers of the universal covering of any closed manifold $N$ with $\pi_1(N) \cong G$
  are integers. The Atiyah Conjecture implies the
  Embedding Conjecture and hence the Zero-Divisor Conjecture for $FG$ because
  of~\cite[Lemma~10.39 on page~388]{Lueck(2002)} and~\cite[Remark~2.84 on
  page~54]{Lueck(2025book)}. Note  that there is no proof that the  Full Farrell--Jones Conjecture implies
  the Atiyah Conjecture for torsion-free groups.

   The Full Farrell--Jones Conjecture only implies that for any finitely generated projective
  $FG$-module $M$ we get $\dim_{\caln(G)}(\caln(G) \otimes_{FG} M) \in \IZ$. This
  is now known for all torsion-free groups $G$, since it follows from the Bass Conjecture
  for fields of characteristic zero~\ref{con:Bass_Conjecture_for_fields_of_characteristic_zero},
  which holds for all groups, see
  Subsection~\ref{subsec:The_classical_Bass_Conjecture_for_fields_of_characteristic_zero}.

  The authors are at the time of writing not aware of counterexamples to  the Atiyah
  Conjecture for torsion-free groups. One may hope to get counterexamples to  the Atiyah
  Conjecture for torsion-free groups by finding counterexamples to the Zero-Divisor
  Conjecture over the group ring $FG$ for some field $F$ of characteristic
  zero. This
  may be in reach in view of the existence of counterexamples over $\IF_2 G$.
  This is in analogy with the Unit Conjecture, where counterexamples were first found over
  $\IF_2$ by Gardam~\cite{Gardam(2021unit)}  and shortly after over $\IC$ by
  Gardam~\cite{Gardam(2023complex)}.


  \subsection{Consequences of the Full Farrell--Jones Conjecture which hold for all groups or groups
    satisfying mild assumptions}%
\label{subsec:Consequences_of_the_Full_Farrell--Jones_Conjecture_which_hold_for_all_groups}

We have already explained that the Bass Conjecture for fields of characteristic
zero~\ref{con:Bass_Conjecture_for_fields_of_characteristic_zero} and the Idempotent
Conjecture~\ref{con:Idempotent_Conjecture} in characteristic zero follow from the Full
Farrell--Jones Conjecture and are known to be true in full generality, see
Remarks~\ref{rem_FJC_implies_classical_Bass}
and~\ref{rem:Full_FJC_implies_Idempotent_in_char_zero}.

In the following paragraphs we list some further results which hold  for all discrete groups or groups
satisfying mild assumptions, are non-trivial, and are consequences of 
the Full Farrell--Jones Conjecture.

\subsubsection{Whitehead groups}
Let $i\colon H \to G$ be the inclusion of a finite normal subgroup
$H \subseteq G$.  It induces a homomorphism $i_0\colon \Wh(H) \to \Wh(G)$.  The conjugation
actions of $G$ on $H$ and on $G$ induce $G$-actions on $\Wh(H)$ and on $\Wh(G)$ which
turn out to be trivial on $\Wh(G)$. Hence $i_0$ induces homomorphisms
\begin{eqnarray*}
i_1\colon  \IZ \otimes_{\IZ G} \Wh(H) & \to & \Wh(G);
\\
i_2\colon  \Wh(H)^G  & \to & \Wh(G).
\end{eqnarray*}

By~\cite[Theorem~9.38 on page~354]{Lueck(2002)}, see also
L\"uck--R{\o}rdam~\cite{Lueck-Roerdam(1993)}, the maps $i_1$ and $i_2$ above have finite
kernels.

In L\"uck--Oliver~\cite{Lueck-Oliver(2026)}
there is a systematic study of those finite groups $H$
for which the result above implies  that
for every  group $G$ with $\IQ \otimes _{\IZ} \Wh(G) = \{0\}$
the group $H$ cannot occur as a normal subgroup in $G$.

\subsubsection{Injectivity of a $K$-theoretic assembly map}
The following result is taken from L\"uck--Reich~\cite[Theorem~0.7]{Lueck-Reich(2006)}.
For every group $G$ and every integer $n \ge 0$, there exist injective homomorphisms
\begin{eqnarray*}
\bigoplus_{(C) \in (\FCYC)} H_{n}( B N_G C;\IQ) & \to  & K_{n} ( \IQ G ) \otimes_{\IZ } \IQ;
\\[.2em]
\bigoplus_{(g) \in \con(G)_f} H_{n}( B C_G\langle g \rangle;\IC) & \to  &
K_{n} ( \IC G ) \otimes_{\IZ } \IC,
\end{eqnarray*}
where we denote by $(\FCYC)$ the conjugacy classes of finite cyclic subgroups of $G$,
by $N_GC$ the normalizer of $C \subseteq G$, and by
 $C_G\langle g \rangle$ the centralizer of $g \in G$.

 \subsubsection{Schatten class operators}
 It was proved by Yu~\cite[Theorem~1.1]{Yu(2017)}, see also
Corti{\~n}as--Tartaglia~\cite{Cortinas-Tartaglia(2014)},  that the
$K$-theoretic assembly map $H_n^G(\edub{G};\bfK_{\cals}) \to K_n(\cals G)$
appearing in the $K$-theoretic Farrell--Jones
Conjecture
with coefficients in the ring $\cals$ of Schatten class operators of an infinite-dimensional separable
Hilbert space is rationally injective for every group $G$.

\subsubsection{Zalesskii's Theorem}
Zalesskii~\cite{Zalesskii(1972)}, see also Burger--Valette~\cite[Theorem~3.1]{Burger-Valette(1998)},
has shown  for  every  field $F$, every  group $G$, and every idempotent $x \in FG$
that $\HS_{FG}((x))$
evaluated at the unit $e \in G$ belongs to the prime field of $F$, where $(x)$
is the finitely generated projective left $FG$-module spanned by $x$ in $FG$.

\subsubsection{Whitehead groups and cyclotomic traces}
In this subsection one needs mild assumptions on the group.
Let $G$ be a group. Assume for every finite cyclic subgroup $C$ of $G$ that the
  homology groups $H_1(C_GC;\IZ)$ and $H_2(C_GC;\IZ)$ of its centralizer
  $C_GC$ are finitely generated as abelian groups.

  Then by L\"uck--Reich--Rognes--Varisco~\cite[Theorem~1.1]{Lueck-Reich-Rognes-Varisco(2017)} the  canonical map
  \[
  \colim_{H\in\SubGF{G}{\calfin}}  \IQ \otimes_{\IZ} \Wh(H) \to \IQ\otimes_{\IZ} \Wh(G)
  \]
  is injective.

This shows that it is not so easy to find counterexamples to the Full Farrell--Jones Conjecture since any such
counterexample does satisfy the results above.


\subsection{Exotic groups}\label{subsec:Exotic_Groups}

The class of groups for which the Full Farrell--Jones Conjecture is known to be true is
more advanced on the right ---hyperbolic--- branch of Martin Bridson's universe of groups,
see Bridson~\cite{Bridson(2006ICM)}, than on the left ---amenable--- branch. This is the other way
around for the Baum--Connes Conjecture, and the counterexamples to it lie on the right branch.
This suggests looking for counterexamples to the
Full Farrell--Jones Conjecture on the left branch instead of the right branch.

Since the Full Farrell--Jones Conjecture is known for directed colimits of hyperbolic groups
(with arbitrary structure maps), there are many groups in the ``wild'' region (Hic Abundant
Leones) of Bridson's universe of groups which do satisfy the Full Farrell--Jones
Conjecture.

We do not know of a property of a group for which one may expect that groups with this
property are automatically counterexamples to the Full Farrell--Jones Conjecture. Next we
list some groups with an exotic property for which the Full Farrell--Jones Conjecture is
known to be true at least for some groups satisfying this property. More details about the list
can be found in~\cite[Subsection~16.10.2]{Lueck(2025book)} except the last item,
which follows from the construction of a non-sofic hyperbolic group due to
Sandhu--Thom~\cite{Sandhu-Thom(2026non-sofic_hyperbolic)}.

\begin{itemize}

\item  Finitely generated  infinite torsion $p$-groups;

\item Finitely generated groups containing expanders in their Cayley graph;

\item Self-similar groups;

\item Infinite torsion-free simple groups;

\item Groups which do not possess a finite-dimensional model or a model of finite type for $EG$ or $\eub{G}$;

\item Groups with property (T);

\item Groups for which certain decision problems  are unsolvable;

\item Non-sofic groups.

\end{itemize}


\subsection{Surjectivity versus injectivity}\label{subsec:Surjectivity_versus_Injectivity}

It is fair to say that from an algebraic perspective surjectivity results about assembly
maps are more important than injectivity results.  One reason is that surjectivity tells
us something about the elements in the relevant $K$-group such as $K_n(RG)$ or
$K_n(C^*_r(G;F))$, and most of the striking applications of the Full Farrell--Jones
Conjecture and the Baum--Connes Conjecture to problems in algebra, geometry, topology, and
other fields rely on surjectivity. The exceptions are the Novikov Conjecture and the
Stable Gromov--Lawson--Rosenberg Conjecture, the latter concerning the existence of
Riemannian metrics with positive scalar curvature.  Moreover, often an argument for
surjectivity can be turned into a relative setting, where it implies injectivity.  This is
reflected by the fact that injectivity of the relevant assembly maps is known for a
substantially larger class of groups than surjectivity.

As a consequence it seems easier to find counterexamples to surjectivity than to
injectivity of the assembly maps.  A general strategy of finding counterexamples to the
surjectivity of the assembly maps is to construct maps with the target of the assembly map
as source so that the image of this map is strictly larger than the image of the composite
of this map with the assembly map. The problem is that it is not so easy to find
reasonable maps defined on the target of the assembly map such as $K_n(RG)$,
$L_n^{\langle -\infty \rangle}(RG)$, $K_n (L^1(G;F))$, $K_n (C_m^*(G;F))$, or
$K_n (C_r^*(G;F))$.  Often variants of a trace, e.g., the Hattori--Stallings rank or the
cyclotomic trace, are used for $K$-theory. Recall that this was the basic idea
in~\cite{OpenAI(2026An-Irrational-Trace-Counterexample-to-Reduced-Baum-Connes-September-23-2026)}
and~\cite{Yu(2026traces)}. But recall also the fact that the
Bass Conjecture for fields of characteristic zero~\ref{con:Bass_Conjecture_for_fields_of_characteristic_zero}  is
unconditionally true for all groups.

Injectivity results about the assembly maps in the Baum--Connes and the Farrell--Jones
setting are discussed in~\cite[Sections~16.5 and~16.6]{Lueck(2025book)} for the
Baum--Connes Conjecture and the Farrell--Jones Conjecture and in Section~\ref{sec:Inheritance} for the
Baum--Connes Conjecture for maximal group $C^*$-algebras.


\subsection{Maximal group $C^*$-algebras}\label{subsec:Maximal_group_C_upper_ast_algebras}
The injectivity of the assembly map for the topological $K$-theory of the maximal group
$C^*$-algebra stated in
Conjecture~\ref{con:Injectivity_of_the_assembly_map_for_the_maximal_group_C_upper_ast-algebra}
is harder to disprove than the one for the reduced group $C^*$-algebra.  The
source $H_n^G(\eub{G};\bfK^{\TOPcat}_{C^*_m(?;F)})$ is assembled from proper $G$-spaces, and
$C^*_m(G;F)$ is universal in the sense that any unitary representation of $G$ extends
to a $*$-homomorphism on $C^*_m(G;F)$.  An element in the kernel of the assembly map for the
topological $K$-theory of the maximal group $C^*$-algebra would have to be invisible to
every unitary representation of $G$.  Actually, there are no counterexamples to
Conjecture~\ref{con:Injectivity_of_the_assembly_map_for_the_maximal_group_C_upper_ast-algebra}
known to the authors at the time of writing.


\section{Are there counterexamples to the Full Farrell--Jones Conjecture and how can one find them?}%
\label{sec:Are_there_and_how_to_find_counterexamples_to_the_Full_Farrell--Jones_Conjecture}

\typeout{-------- Are there and how to find counterexamples to the Full Farrell--Jones Conjecture   ----------}

We are not aware of any group for which the Full Farrell--Jones Conjecture is known to be
false. But it is hard to believe that the Full Farrell--Jones Conjecture is true for all
groups, since there have been so many prominent conjectures about groups which were open
for a long time and for which counterexamples were finally found. Moreover, the Full
Farrell--Jones Conjecture implies so many other deep conjectures such as the
Borel Conjecture in dimension $\ge 5$.  On the other hand, the Full Farrell--Jones
Conjecture is known for so many groups that we currently have no promising strategy to
find counterexamples, as we have explained already in
Section~\ref{sec:Some_arguments_in_favour_of_the_Full_Farrell--Jones_Conjecture_the_Bost_Conjecture_or_the_Novikov_Conjecture}
and will discuss further below.

In order to find counterexamples one seems to need completely new
ideas, maybe from random groups or logic. Either the potential
counterexample will be based on the construction of a concrete group,
or it will be a group with certain strange properties whose existence
can be shown by abstract methods but not by a concrete construction.


\subsection{Open cases}\label{subsec:Open_Cases}

Here is a list of some interesting groups for which  the Full Farrell--Jones Conjecture
is open in general:

\begin{itemize}

\item  Elementary amenable, amenable, or a-T-menable groups;
\item $\operatorname{Out}(F_n)$ for $n \ge 3$;
\item Artin groups;
\item Thompson's groups $F$, $V$, and $T$;
\item Torsion-free one-relator groups;
\item Linear groups;
\item Subgroups of almost connected Lie groups;
\item Residually finite groups;
\item (Bi-)Automatic groups;
\item Locally indicable groups.

\end{itemize}

As already mentioned in Subsection~\ref{subsec:Exotic_Groups}, one should look for
counterexamples to the Full Farrell--Jones Conjecture on the left amenable branch instead
of the right hyperbolic branch of Martin Bridson's universe of groups.


\subsection{Nil-terms}\label{subsec:Nil-Terms}
The source of the $K$-theoretic Farrell--Jones assembly map for a ring $R$ as coefficients
\[H_n^G(\edub{G};\bfK_R) \to K_n(RG)
\]
splits as
\[H_n^G(\edub{G};\bfK_R) \cong H_n^G(\eub{G};\bfK_R) \oplus H_n^G(\eub{G} \to \edub{G};\bfK_R),
\]
see Bartels~\cite[Theorem~1.3]{Bartels(2003b)}. The part
$H_n^G(\eub{G} \to \edub{G};\bfK_R)$ is rather mysterious and related to Nil-terms, or,
equivalently, the $\NK$-groups.  It does not appear in the setting of the Baum--Connes
Conjecture or the Bost Conjecture, whereas the part $H_n^G(\eub{G};\bfK_R)$ does.

Here is some information about $\NK_n(R)$.

Weibel~\cite[Corollary~3.3]{Weibel(1981)} proved  that for a ring $S$ of finite characteristic $N$ we get for $n \in \IZ$
\[
\NK_n(S)[1/N]=0.
\]
This was extended to the twisted case in~\cite[Theorem~10.11~(iii)]{Lueck(2025relass)}. Hence
$H_n^G(\eub{G} \to \edub{G};\bfK_R)[1/N]$ vanishes if $R$ has finite characteristic $N$,
since this relative term is built from (twisted) Nil-groups of the rings $RV$ for virtually
cyclic subgroups $V \subseteq G$, which have characteristic $N$ as well.

The following result is due to Prasolov~\cite{Prasolov(1983)}, extending a result of Farrell~\cite{Farrell(1977)} from
$n = 1$ to $n \ge 1$. Let $R$ be a ring. Then $\NK_n(R)$ is either trivial or infinitely generated as an abelian group for
$n \ge 1$. One may wonder under which conditions on $G$ this result  implies that
$H_n^G(\eub{G} \to \edub{G};\bfK_R)$ is either trivial or infinitely generated for $n \ge 1$.  This is
interesting in connection with the question of  whether $K_n(RG)$ is finitely generated
and whether  $H_n^G(\edub{G};\bfK_R)$ is finitely generated.  Recall that the Full Farrell--Jones Conjecture predicts
$H_n^G(\edub{G};\bfK_R) \cong K_n(RG)$.

Moreover, we mention the following result of L\"uck~\cite[Theorem~1.2]{Lueck(2025relass)}, where more
generally additive categories with coefficients are treated
in~\cite[Theorem~9.1]{Lueck(2025relass)}. Let $G$ be a group and let $R$ be a regular ring.
Let $\calp(G,R)$ be the set of primes $p$ which are not invertible in $R$ and for which
$G$ contains an element of order $p$. Then for all $m \in \IZ$ the relative assembly map
    \[
      H_m^{G}(\eub{G};\bfK_R) \to H_m^{G}(\edub{G};\bfK_R)
    \]
    is a $\calp(G,R)$-isomorphism, i.e., it becomes an isomorphism after inverting all
    primes in $\calp(G,R)$.

Let $R$ be a ring and let $G$ be a finite group. Fix $n \in \IZ$. Suppose $\NK_n(R) = 0$.
Then we get, see Hambleton--L\"uck~\cite[Theorem~A]{Hambleton-Lueck(2012)},
\[
\NK_n(RG) [1/|G|] = 0.
\]

Maybe one can find counterexamples
to the injectivity or  surjectivity of the assembly map $H_n^G(\edub{G};\bfK_R) \to K_n(RG)$ by investigating
the part $H_n^G(\eub{G} \to \edub{G};\bfK_R)$.


\subsection{Infinite direct products}\label{subsec:Infinite_Direct_Products}

Not much  is known about inheritance under infinite products. It would be very interesting if one could show
that for a family of groups $\{G_i \mid i \in I\}$  the Full
Farrell--Jones Conjecture is true for the
direct product $\prod_{i \in I } G_i$ if it holds for each $G_i$. This is known if $I$ is finite but not for infinite $I$.
For this problem  see also~\cite[Lemma~15.103 on page~479]{Lueck(2025book)}.

The group $G = \prod_{i \in I} G_i$ does satisfy the Full Farrell--Jones Conjecture if  all the $G_i$'s are
solvable with bounded derived length, since then $G$ is solvable.

\begin{question}[Products of finite groups]\label{que:Products_of_finite_groups}
Let $G = \prod_{i \in I} G_i$ be a  product of finite groups $G_i$. Does $G$
satisfy the Full Farrell--Jones Conjecture?
\end{question}

Consider a collection of finite groups $\{G_i \mid i \in I\}$.
Every subgroup of $\prod_i G_i$ is residually finite.  Conversely, every residually finite
group $H$ embeds into a product of finite groups, namely, into $\prod_{N} H/N$, where $N$ runs
through the normal subgroups of finite index in $H$.  Since the Full Farrell--Jones Conjecture
passes to subgroups, Question~\ref{que:Products_of_finite_groups} is equivalent
to the question whether every residually finite group satisfies the Full Farrell--Jones
Conjecture. To the authors' knowledge, at the time of writing the answer to these two equivalent
questions is not known.

Suppose that the orders of the finite groups $G_i$ are uniformly bounded.
Zelmanov~\cite{Zelmanov(1990odd), Zelmanov(1991two-groups),  Zelmanov(1991ICM)} has solved
the restricted Burnside problem. This implies that every finitely generated residually
finite group of bounded exponent is finite.  Hence $G = \prod_i G_i$ is locally finite and therefore 
satisfies the Full Farrell--Jones Conjecture.

It may be worthwhile to look at infinite direct products of (finite) groups in order to
find a counterexample to the Full Farrell--Jones Conjecture, since it is not known whether
the Full Farrell--Jones Conjecture passes to inverse limits, but we cannot offer a concrete
strategy.


\section{Inheritance of injectivity of the maximal Baum--Connes assembly map}%
\label{sec:Inheritance}

This section contains some new results  about inheritance properties
which apply to 
Conjecture~\ref{con:Injectivity_of_the_assembly_map_for_the_maximal_group_C_upper_ast-algebra_with_coefficients}.

Fix a non-empty class of groups $\calf$ closed under isomorphisms, taking subgroups, and taking
quotients, e.g., the class consisting of the trivial group $\caltr$, the  class of finite
groups $\calfin$,  or the class  of virtually cyclic groups $\calvcyc$. For a group $G$ let
$\calf(G)$ be the family of subgroups of $G$ which belong to $\calf$.


\subsection{Colimits over directed systems of groups}\label{subsec:Colimits_over_directed_systems_of_groups}

Let $G$ be a group. Let $H^{?}_*$ be an equivariant homology theory over $G$
in the sense of~\cite[Definition~2.3]{Bartels-Echterhoff-Lueck(2008colim)}.
An equivariant homology theory $H^?_*$ over $G$ is called \emph{strongly continuous}
if for every group $(K,\xi)$ over $G$  and every directed system of
groups $\{K_i \mid i \in I\}$ with $K = \colim_{i \in I} K_i$ and structure maps $\psi_i
\colon K_i \to K$ for $i \in I$ the map
\[
t^K_n(\pt) \colon \colim_{i \in I} H^{K_i}_n(\pt) \to
H^K_n(\pt)
\]
coming from  the various projections
$K/K_i = K \times_{K_i} \pt \to \pt$ and the induction structure is an isomorphism for every $n \in \IZ$,
see~\cite[Definition~3.3]{Bartels-Echterhoff-Lueck(2008colim)}.

For the remainder of this subsection we assume that $G = \colim_{i \in I}G_i$ for a
directed system of groups $\{G_i \mid i \in I\}$ over the directed index set $I$ with
arbitrary structure maps $\psi_{i,j} \colon G_i \to G_j$ for $i,j \in I$ with $i \le j$.
Let $\psi_i \colon G_i \to G$ be the structure map to $G$ for $i \in I$.

The main result of
this subsection is the following theorem.

\begin{theorem}\label{colim_and_inj}
        Suppose that each element in $\calf(G)$ is finitely presented. Assume that
        the equivariant homology theory $H_*^{?}$ over $G$ is strongly
        continuous. Consider $n \in \IZ$.
        Assume that for every $i \in I$ the assembly map
       \[
        H_n^{G_i}(\EGF{G_i}{\calf(G_i)}) \to  H_n^{G_i}(G_i/G_i)
      \]
      is injective or rationally injective, respectively.

      Then also the assembly map
      \[
        H_n^{G}(\EGF{G}{\calf(G)}) \to  H_n^{G}(G/G) 
      \]
      is injective or rationally injective, respectively.
    \end{theorem}

Its proof needs some preparation.

Let $G$ be a group and $S$ be a collection of subgroups of $G$. Put
\[
X(G,S) = \coprod_{H \in S}  G/H.
\]
Obviously $X(G,S)$ is a $G$-$CW$-complex whose isotropy groups are conjugate to elements in $S$.

Recall that the \emph{join} of two $G$-$CW$-complexes $Y_0$ and $Y_1$ is defined as the
$G$-pushout
  \begin{equation}
    \label{eq:def_of_join}
    \xymatrix{Y_0 \times Y_1 \ar[r] \ar[d]
      & \cone(Y_0) \times Y_1 \ar[d]
      \\
      Y_0 \times \cone(Y_1) \ar[r]
      &
      Y_0 \ast Y_1.
    }
  \end{equation}
  
  The $G$-isotropy groups of  $Y_0 \ast Y_1$ consist of the union of the isotropy groups of $Y_0$,
  the isotropy groups of $Y_1$, and the intersections $H_0 \cap H_1$
  for $H_0$ an isotropy group of $Y_0$ and $H_1$ an isotropy group of $Y_1$. For $H \subseteq G$ we have
  $(Y_0 \ast Y_1)^H = Y_0^H \ast Y_1^H$. If $Y_0^H$ is $k$-connected and $Y_1^H$ is $l$-connected, then
  $(Y_0 \ast Y_1)^H$ is $(k+l+2)$-connected.
  
   The infinite join is defined to be the colimit
  \[
  \ast_{k =1 } ^{\infty} X(G,S) = \colim_{r \to \infty}  \ast_{k = 1}^r X(G,S).
  \]
  This is a $G$-$CW$-complex whose isotropy groups are  finite intersections of conjugates of elements in $S$.

  \begin{lemma}\label{lem:join-model_for_E(G)(calc(G))}
    The $G$-$CW$-complex  $\ast_{k =1 } ^{\infty} X(G,\calf(G))$ is a model for $\EGF{G}{\calf(G)}$.
  \end{lemma}
  \begin{proof} This follows from the discussion above since one only needs to show
    that $\bigl(\ast_{k =1 } ^{\infty} X(G,\calf(G))\bigr)^{H}$ is weakly contractible for $H \in \calf(G)$
    and that all isotropy groups belong to $\calf(G)$.
    For a more detailed discussion we refer
    to~\cite[Proof of Theorem~2.5]{Lueck(2005s)}.
  \end{proof}

  Recall the following elementary facts about the directed colimit
$G = \colim_{i \in I} G_i$. Every element of $G$ lies in the image of $\psi_i$ for some
$i \in I$, and for every $i \in I$ we have
\begin{equation}\label{kernel_of_psi_i}
  \ker(\psi_i) = \bigcup_{j \in I,\, i \le j} \ker(\psi_{i,j}).
\end{equation}

  \begin{lemma}\label{lem:pushing_H-forward}
  Suppose that each element in $\calf(G)$ is finitely presented. Let $H \in \calf(G)$.
  Then there exist $j \in I$ and a subgroup $K \subseteq G_j$ such that $\psi_j$ restricts
  to an isomorphism $\psi_j|_K \colon K \xrightarrow{\cong} H$. Moreover, for every
  $j' \in I$ with $j \le j'$ the map $\psi_{j'}$ restricts to an isomorphism
  $\psi_{j,j'}(K) \xrightarrow{\cong} H$. In particular, $K \in \calf(G_j)$ and
  $\psi_{j,j'}(K) \in \calf(G_{j'})$.
\end{lemma}
\begin{proof}
  Choose a finite presentation $H = \langle s_1, s_2, \ldots, s_a \mid R_1, R_2, \ldots,
  R_b\rangle$. Since $G = \colim_{i \in I} G_i$ and $I$ is directed, we can choose an index
  $i \in I$ and elements $t_1, t_2, \ldots, t_a \in G_i$ satisfying $\psi_i(t_m) = s_m$ for
  $m = 1,2, \ldots, a$. Let $R_k' \in G_i$ be the element obtained from the word $R_k$ by
  replacing $s_m$ by $t_m$. Since $\psi_i(R_k') = 1$ holds for $k = 1,2, \ldots, b$ and  $I$ is directed,  there exists
  by~\eqref{kernel_of_psi_i} an index $j \in I$ with $i \le j$
  such that $\psi_{i,j}(R_k') = 1$ holds for $k = 1,2, \ldots, b$.  Let $K \subseteq G_j$ be the subgroup generated by
  $\psi_{i,j}(t_1), \ldots, \psi_{i,j}(t_a)$. Since the relations $R_1, \ldots, R_b$ are
  satisfied by these elements, there is a well-defined epimorphism
  $\sigma \colon H \to K$ sending $s_m$ to $\psi_{i,j}(t_m)$ for $m = 1,2, \ldots, a$. The
  composite $\psi_j \circ \sigma \colon H \to G$ is the inclusion. Hence $\sigma$ is
  injective and therefore bijective, and $\psi_j|_K = \sigma^{-1}$ is an isomorphism onto
  $H$.

  If $j \le j'$, then $\psi_{j'} \circ \psi_{j,j'} = \psi_j$ implies that
  $\psi_{j,j'}|_K$ is injective and that $\psi_{j'}$ maps $\psi_{j,j'}(K)$ isomorphically
  onto $H$. The last assertion follows since $\calf$ is closed under isomorphisms.
\end{proof}

Since $\calf$ is closed under taking quotients, the isotropy groups of
$(\psi_i)_*\EGF{G_i}{\calf(G_i)}$, which are of the form $g\psi_i(U)g^{-1}$ for $g \in G$
and $U \in \calf(G_i)$, belong to $\calf(G)$. Hence by the universal property
of $\EGF{G}{\calf(G)}$ for every $i \in I$ there is a $G$-map
\[
  f_i \colon (\psi_i)_*\EGF{G_i}{\calf(G_i)} \to \EGF{G}{\calf(G)},
\]
which is unique up to $G$-homotopy. Analogously, we get for $i \le j$ a $G_j$-map
$f_{i,j} \colon (\psi_{i,j})_*\EGF{G_i}{\calf(G_i)} \to \EGF{G_j}{\calf(G_j)}$, unique up
to $G_j$-homotopy. Under the identification
$(\psi_j)_*(\psi_{i,j})_* = (\psi_i)_*$, the $G$-maps $f_j \circ (\psi_j)_*f_{i,j}$ and
$f_i$ are $G$-homotopic, since both have $\EGF{G}{\calf(G)}$ as target.

\medskip

Next we fix some notation. Making explicit the
definition~\eqref{eq:def_of_join}, for $G$-$CW$-complexes $Y_1, Y_2, \ldots, Y_r$ their $r$-fold join
\[
 \ast_{k = 1} ^r Y_k =  Y_1 \ast \cdots \ast Y_r
\]
consists of equivalence classes of tuples
$(y_1, \ldots, y_r; t_1, \ldots, t_r)$ with $y_k \in Y_k$, $t_k \in [0,1]$ and
$\sum_{k} t_k = 1$, where $y_k$ is irrelevant if $t_k = 0$. This is a $G$-$CW$-complex.
We stress that we are working in the category of compactly generated spaces.
For $p = 0,1, \ldots, r-1$ let
$(Y_1 \ast \cdots \ast Y_r)_{(p)}$ be the $G$-$CW$-subcomplex consisting of those points for
which at most $p+1$ of the numbers $t_k$ are non-zero. Then we get
\[
  (\ast_{k = 1} ^r Y_k)_{(0)}\subseteq(\ast_{k = 1} ^r Y_k)_{(1)}
  \subseteq\cdots\subseteq (\ast_{k = 1} ^r Y_k)_{(r-1)} =\ast_{k = 1} ^r Y_k.
 \]
For a subset
$T \subseteq \{1,2, \ldots, r\}$ put $Y_T = \prod_{k \in T} Y_k$ with the diagonal
$G$-action, and let $\Delta_T$ be the simplex spanned by $T$. We put
$(\ast_{k = 1} ^r Y_k)_{(-1)} = \emptyset$ and $\partial \Delta_T = \emptyset$ for $|T| = 1$.
Then we get a $G$-pushout
\begin{equation}\label{join-pushout}
  \xymatrix{\coprod_{|T| = p+1} Y_T \times \partial \Delta_T \ar[r] \ar[d]
    &
    (\ast_{k = 1} ^r Y_k)_{(p-1)} \ar[d]
    \\
    \coprod_{|T| = p+1} Y_T \times \Delta_T \ar[r]
    &
    (\ast_{k = 1} ^r Y_k)_{(p)},
  }
\end{equation}
which is natural in $Y_1, \ldots, Y_r$. Restriction along a group homomorphism commutes with
joins, products, and the pushouts~\eqref{join-pushout}. Induction along a group homomorphism
commutes with the pushouts~\eqref{join-pushout} and with taking the product with a space
with trivial action, but not with products and joins.

Now fix a finite subset $S \subseteq \calf(G)$ and $r \in \IZ_{\ge 1}$. Put
\[
  Z = \ast_{k=1}^r X(G,S), \quad\text{where } X(G,S) = \coprod_{H \in S} G/H.
\]
Suppose that each element in $\calf(G)$ is finitely presented. By
Lemma~\ref{lem:pushing_H-forward}, and since $S$ is finite and $I$ is directed, we can
choose $j_0 \in I$ and for each $H \in S$ a subgroup $H^{j_0} \subseteq G_{j_0}$ such that
$\psi_{j_0}|_{H^{j_0}} \colon H^{j_0} \xrightarrow{\cong} H$ is an isomorphism. For $j \in I$ with
$j_0 \le j$ put $H^j = \psi_{j_0,j}(H^{j_0})$. Then
$\psi_j|_{H^j} \colon H^j \xrightarrow{\cong} H$ is an isomorphism by
Lemma~\ref{lem:pushing_H-forward}. Put
\[
  X_j = \coprod_{H \in S} G_j/H^j \quad \text{and} \quad Z_j = \ast_{k=1}^r X_j.
\]
The $G_j$-map $X_j \to \psi_j^*X(G,S)$, $gH^j \mapsto \psi_j(g)H$, induces a $G_j$-map
$Z_j \to \psi_j^*Z$, whose adjoint is a $G$-map
\[
  \varphi_j \colon (\psi_j)_*Z_j \to Z.
\]
Analogously the $G_j$-maps $X_j \to \psi_{j,j'}^*X_{j'}$, $gH^j \mapsto
\psi_{j,j'}(g)H^{j'}$, for $j_0 \le j \le j'$ induce $G$-maps
$\tau_{j,j'} \colon (\psi_j)_* Z_j \to (\psi_{j'})_* Z_{j'}$ satisfying
$\varphi_{j'} \circ \tau_{j,j'} = \varphi_j$ and
$\tau_{j',j''} \circ \tau_{j,j'} = \tau_{j,j''}$.

\begin{lemma}\label{lem:lifting_finite_joins}
  Suppose that each element in $\calf(G)$ is finitely presented. With the notation above the
  following holds:

  \begin{enumerate}
  \item\label{lem:lifting_finite_joins:isotropy} For $j_0 \le j$ every isotropy group of
    the $G_j$-$CW$-complex $Z_j$ belongs to $\calf(G_j)$ and intersects $\ker(\psi_j)$
    trivially;
  \item\label{lem:lifting_finite_joins:colim} For every $n \in \IZ$ the canonical map
    \[
      \colim_{j \ge j_0} H_n^G\bigl((\psi_j)_*Z_j\bigr)\to  H_n^G(Z)
    \]
    induced by the maps $H_n^G(\varphi_j)$ is bijective.
  \end{enumerate}
\end{lemma}
\begin{proof}~\ref{lem:lifting_finite_joins:isotropy} Every isotropy group of $Z_j$ is
  a finite intersection of isotropy groups of points in $X_j$, i.e., of subgroups of the
  shape $gH^jg^{-1}$ for $g \in G_j$ and $H \in S$. In particular it is contained in some
  $gH^jg^{-1}$. Since $\psi_j$ maps $gH^jg^{-1}$ injectively onto
  $\psi_j(g)H\psi_j(g)^{-1}$, the claim follows from the fact that $\calf$ is closed under
  isomorphisms and taking subgroups.
  \\[1mm]~\ref{lem:lifting_finite_joins:colim} The $G$-$CW$-complexes $(\psi_j)_*Z_j$ and
  $Z$ inherit from~\eqref{join-pushout} finite filtrations which are respected by the maps
  $\varphi_j$ and $\tau_{j,j'}$. The associated long exact sequences of pairs together with
  excision and the suspension isomorphism yield for $p \ge 0$ the identification
  \[
    H_n^G\bigl(Z_{(p)}, Z_{(p-1)}\bigr) \cong \bigoplus_{|T| = p+1} H_{n-p}^G\bigl(X(G,S)_T\bigr)
  \]
  and analogously for $(\psi_j)_*Z_j$ with $X(G,S)_T$ replaced by $(\psi_j)_*((X_j)_T)$.
  Since taking directed colimits is exact, an induction over $p$ using the Five-Lemma shows
  that it suffices to prove that for every $n \in \IZ$ and every subset
  $T \subseteq \{1, 2, \ldots, r\}$ the canonical map
  \[
    \colim_{j \ge j_0} H_n^G\bigl((\psi_j)_*((X_j)_T)\bigr) \to H_n^G\bigl(X(G,S)_T\bigr)
  \]
  is bijective. Since $(X_j)_T$ and $X(G,S)_T$ are finite disjoint unions of products of
  homogeneous spaces indexed by the set $S^T$ of maps $T \to S$,
  and $H_*^G$ is compatible with finite disjoint unions,
  it suffices to show for $m \ge 1$ and $H_1, \ldots, H_m \in S$ that
  \begin{equation}\label{colim_for_D_j}
    \colim_{j \ge j_0} H_n^G(D_j) \to H_n^G(E)
  \end{equation}
  is bijective, where we put for $j \ge j_0$
  \begin{eqnarray*}
    D_j
    & = &
     (\psi_j)_*\bigl(G_j/K_1^j \times \cdots \times G_j/K_m^j\bigr) = G \times_{G_j}
    \bigl(G_j/K_1^j \times \cdots \times G_j/K_m^j\bigr);
    \\
    E  & = & G/H_1 \times \cdots \times G/H_m,
  \end{eqnarray*}
  and abbreviate  $K_k^j = H_k^j$. Recall that in $G \times_{G_j} Y$ we have
  $[g\psi_j(b),y] = [g,by]$ for $g \in G$, $b \in G_j$, and $y \in Y$. The $G$-map
  $D_j \to E$ sends $[g,(a_kK_k^j)_k]$ to $(g\psi_j(a_k)H_k)_k$. For $j_0 \le j \le j'$ the
  transition map $D_j \to D_{j'}$ sends $[g,(a_kK_k^j)_k]$ to
  $[g,(\psi_{j,j'}(a_k)K_k^{j'})_k]$. These maps are well-defined $G$-maps, since
  $\psi_{j,j'}(K_k^j) = K_k^{j'}$ and $\psi_{j'} \circ \psi_{j,j'} = \psi_j$ hold. They are
  compatible with the maps to $E$, and they are the maps induced by $\tau_{j,j'}$ and
  $\varphi_j$ on the relevant summands. We first show
  \\[1mm]
  \emph{Claim A: The map of $G$-sets $\colim_{j \ge j_0} D_j \to E$ is bijective.}
  \\[1mm]
  Consider $(g_1H_1, \ldots, g_mH_m) \in E$. Since every element of $G$ lies in the image
  of some $\psi_j$ and $I$ is directed, there are $j \ge j_0$ and $a_k \in G_j$ with
  $\psi_j(a_k) = g_1^{-1}g_k$ for $k = 1,2, \ldots, m$. Then
  $[g_1,(a_kK_k^j)_k] \in D_j$ is mapped to $(g_1H_1, \ldots, g_mH_m)$. This shows
  surjectivity.

  Suppose that two elements of $D_j$ have the same image in $E$. Using
  $[g,(a_kK_k^j)_k] = [g\psi_j(a_1),(a_1^{-1}a_kK_k^j)_k]$ we can write them as
  $[g,(a_kK_k^j)_k]$ and $[g',(a_k'K_k^j)_k]$ with $a_1 = a_1' = 1$. Since $gH_1 = g'H_1$
  and $\psi_j(K_1^j) = H_1$, there is $\kappa \in K_1^j$ with $g' = g\psi_j(\kappa)$, and
  $[g',(a_k'K_k^j)_k] = [g,(\kappa a_k'K_k^j)_k]$, where $\kappa a_1'K_1^j = K_1^j =
  a_1K_1^j$. Hence we can additionally assume $g = g'$. Then
  $\psi_j(a_k)H_k = \psi_j(a_k')H_k$ and hence
  $\psi_j(a_k^{-1}a_k') \in H_k = \psi_j(K_k^j)$ for $k = 1,2, \ldots, m$. So we can write
  $a_k' = a_kc_kn_k$ for some $c_k \in K_k^j$ and $n_k \in \ker(\psi_j)$.
  By~\eqref{kernel_of_psi_i} and since $I$ is directed, we can choose $j' \ge j$ with
  $\psi_{j,j'}(n_k) = 1$ for $k = 1,2, \ldots, m$. Then
  $\psi_{j,j'}(a_k')K_k^{j'} = \psi_{j,j'}(a_k)\psi_{j,j'}(c_k)K_k^{j'}
  = \psi_{j,j'}(a_k)K_k^{j'}$ holds for all $k$, and hence the two elements have the same
  image in $D_{j'}$. This shows injectivity and finishes the proof of Claim A.
  \\[1mm]
  \emph{Claim B: For every $j \ge j_0$ and $d \in D_j$ there is $j' \ge j$ such that for
    every $j'' \ge j'$ the $G$-isotropy group of the image of $d$ in $D_{j''}$ agrees with the
    $G$-isotropy group of the image of $d$ in $E$.}
  \\[1mm]
  Let $e = (g_1H_1, \ldots, g_mH_m)$ be the image of $d$ in $E$. Its $G$-isotropy group is
  $L = \bigcap_{k=1}^m g_kH_kg_k^{-1}$, which is a subgroup of $g_1H_1g_1^{-1} \cong H_1$.
  Since $\calf$ is closed under isomorphisms and taking subgroups, $L$ belongs to $\calf(G)$
  and is therefore finitely presented, in particular finitely generated. For $j' \ge j$ let
  $L_{j'}$ be the $G$-isotropy group of the image $d_{j'}$ of $d$ in $D_{j'}$. Since the maps
  $D_j \to D_{j'} \to D_{j''} \to E$ are compatible $G$-maps, we get
  $L_{j'} \subseteq L_{j''} \subseteq L$ for $j \le j' \le j''$. Consider $l \in L$. Then
  $ld \in D_j$ and $d$ have the same image $le = e$ in $E$. Hence, by Claim A, there is
  $j' \ge j$ such that $ld$ and $d$ have the same image in $D_{j'}$, i.e.,
  $l d_{j'} = d_{j'}$ and hence $l \in L_{j'}$. Choose generators $l_1, \ldots, l_q$ of $L$
  and indices $j_1, \ldots, j_q \ge j$ with $l_c \in L_{j_c}$. Since $I$ is directed, there
  is $j' \in I$ with $j_c \le j'$ for $c = 1, \ldots, q$. Then $L \subseteq L_{j''}
  \subseteq L$ holds for every $j'' \ge j'$. This finishes the proof of Claim B.
  \\[1mm]
  Now we prove that~\eqref{colim_for_D_j} is bijective. By the disjoint union axiom we have
  $H_n^G(D) = \bigoplus_{O \in G\backslash D} H_n^G(O)$ for a $G$-set $D$, naturally in
  $D$. If $O \subseteq D_j$ is a $G$-orbit containing $d$ such that the $G$-isotropy groups of $d$
  and of its image $e \in E$ agree, then $O \to Ge$ is a $G$-isomorphism, and hence
  $H_n^G(O) \to H_n^G(Ge)$ is bijective.

  Surjectivity of~\eqref{colim_for_D_j} follows, since every element of $H_n^G(E)$ lies
  in the sum of the $H_n^G(O)$ over finitely many $G$-orbits $O$ of $E$, by Claim A each of
  them is the image of a $G$-orbit of some $D_j$, and by Claim B, and because $I$ is directed, 
  we can find one $j$ such that each of these $G$-orbits of $D_j$ is mapped
  $G$-isomorphically onto the corresponding $G$-orbit of $E$.
  It remains to prove injectivity.

  Consider $u \in H_n^G(D_j)$ which is mapped under~\eqref{colim_for_D_j} to zero in
  $H_n^G(E)$. By the disjoint union axiom we can write $u = \sum_{l=1}^s u_l$ with
  $u_l \in H_n^G(O_l)$ for finitely many $G$-orbits $O_1, \ldots, O_s$ of $D_j$, and for a
  $G$-map $f \colon D \to D'$ of $G$-sets the map $H_n^G(f)$ sends the summand $H_n^G(O)$
  to the summand $H_n^G(f(O))$ by $H_n^G(f|_O)$. Suppose that $O_a$ and $O_b$ for some
  $a,b \in \{1,2, \ldots, s\}$ have the same image in $E$. Choose $d_a \in O_a$ and
  $d_b \in O_b$; then there is $g \in G$ such that $gd_a$ and $d_b$ have the same image in
  $E$, and hence, by Claim A, the same image in $D_{j''}$ for some $j'' \ge j$. Using
  Claim B and that $I$ is directed, we find $j' \ge j$ such that
  \begin{enumerate}
  \item two of the $G$-orbits $O_1, \ldots, O_s$ have the same image in $D_{j'}$ if and only if
    they have the same image in $E$;
  \item for each $l$, the image $O_l'$ of $O_l$ in $D_{j'}$ is mapped $G$-isomorphically
    onto its image in $E$.
  \end{enumerate}
  Here we use that, once the images of two points or the $G$-isotropy groups agree at some
  stage, they agree at all later stages. Hence the distinct $G$-orbits among
  $O_1', \ldots, O_s'$ are mapped to distinct $G$-orbits of $E$, each by a $G$-isomorphism,
  and therefore the map
  $\bigoplus_{O'} H_n^G(O') \to H_n^G(E)$, where $O'$ runs through the distinct $G$-orbits
  among $O_1', \ldots, O_s'$, is injective. Since the image of $u$ in $H_n^G(D_{j'})$ lies
  in this sum and is mapped to zero in $H_n^G(E)$, it is trivial.
  This implies that the map~\eqref{colim_for_D_j}  is injective
  and hence bijective.  This finishes the proof of Lemma~\ref{lem:lifting_finite_joins}. 
\end{proof}

\begin{lemma}\label{lem:in_the_image_for_some_j}
  Suppose that each element in $\calf(G)$ is finitely presented. Consider any element
  $x \in H_n^G(\EGF{G}{\calf(G)})$.

  Then there exists an index $j\in I$ such that $x$ is in the image of the composite
  \[
    v_j \colon H_n^{G_j}(\EGF{G_j}{\calf(G_j)}) \xrightarrow{\ind_{\psi_j}}
    H_n^G((\psi_j)_*\EGF{G_j}{\calf(G_j)})
    \xrightarrow{H_n^G(f_j)} H_n^G(\EGF{G}{\calf(G)}).
  \]
\end{lemma}
\begin{proof}
  By Lemma~\ref{lem:join-model_for_E(G)(calc(G))} we can take
  $\EGF{G}{\calf(G)} = \ast_{k=1}^\infty X(G,\calf(G))$. This $G$-$CW$-complex is the
  directed union of its $G$-$CW$-subcomplexes $\ast_{k=1}^r X(G,S)$, where $r$ runs through
  $\IZ_{\ge 1}$ and $S$ through the finite subsets of $\calf(G)$. Since $H_*^G$ satisfies
  the disjoint union axiom, it commutes with directed unions of $G$-$CW$-subcomplexes,
  see~\cite[Lemma~12.5  on page~343]{Lueck(2025book)}. Hence
  we can find $r \in \IZ_{\ge 1}$, a finite subset $S \subseteq \calf(G)$, and an element
  $y \in H_n^G(Z)$ for $Z = \ast_{k=1}^r X(G,S)$ such that $H_n^G(l)(y) = x$ holds for the
  inclusion $l \colon Z \to \EGF{G}{\calf(G)}$.

  We use the notation introduced before Lemma~\ref{lem:lifting_finite_joins}. By
  Lemma~\ref{lem:lifting_finite_joins}~\ref{lem:lifting_finite_joins:colim} there are
  $j \ge j_0$ and $y' \in H_n^G((\psi_j)_*Z_j)$ with $H_n^G(\varphi_j)(y') = y$. By
  Lemma~\ref{lem:lifting_finite_joins}~\ref{lem:lifting_finite_joins:isotropy} the group
  $\ker(\psi_j)$ acts freely on $Z_j$, so that
  $\ind_{\psi_j} \colon H_n^{G_j}(Z_j) \to H_n^G((\psi_j)_*Z_j)$ is bijective,
  see~\cite[Lemma~2.5]{Bartels-Echterhoff-Lueck(2008colim)}, and all isotropy groups of
  $Z_j$ belong to $\calf(G_j)$, so that there is a $G_j$-map
  $l' \colon Z_j \to \EGF{G_j}{\calf(G_j)}$. The $G$-maps
  $f_j \circ (\psi_j)_*l'$ and $l \circ \varphi_j$ from $(\psi_j)_*Z_j$ to
  $\EGF{G}{\calf(G)}$ are $G$-homotopic. Hence the following diagram commutes
  \[
    \xymatrix@!C= 11em{H_n^{G_j}(Z_j)
      \ar[r]^-{\ind_{\psi_j}}_-{\cong}\ar[d]_{H_n^{G_j}(l')}
      &
      H_n^G((\psi_j)_*Z_j)
      \ar[r]^-{H_n^G(\varphi_j)} \ar[d]_{H_n^G((\psi_j)_*l')}
      &
      H_n^G(Z) \ar[d]^{H_n^G(l)}
      \\
      H_n^{G_j}(\EGF{G_j}{\calf(G_j)})
      \ar[r]_-{\ind_{\psi_j}}
      &
      H_n^G((\psi_j)_*\EGF{G_j}{\calf(G_j)})
      \ar[r]_-{H_n^G(f_j)}
      &
      H_n^G(\EGF{G}{\calf(G)}).
    }
  \]
  Put $y'' = \ind_{\psi_j}^{-1}(y') \in H_n^{G_j}(Z_j)$. Then
  $v_j\bigl(H_n^{G_j}(l')(y'')\bigr) = H_n^G(l) \circ H_n^G(\varphi_j)(y') = x$.
\end{proof}

Now we can give the proof of Theorem~\ref{colim_and_inj}.

\begin{proof}[Proof of Theorem~\ref{colim_and_inj}]
  We give the proof only for injectivity; the one for rational injectivity is analogous.

  For $i \in I$ let
  \begin{equation*}
    a_i \colon H_n^{G_i}(\EGF{G_i}{\calf(G_i)}) \to H_n^{G_i}(G_i/G_i); \qquad
    a \colon H_n^{G}(\EGF{G}{\calf(G)}) \to H_n^{G}(G/G)
  \end{equation*}
  be the assembly maps. Let
  $c_i \colon H_n^{G_i}(G_i/G_i) \to H_n^G(G/G)$ be the composition of
  $\ind_{\psi_i} \colon H_n^{G_i}(G_i/G_i) \to H_n^G(G/\psi_i(G_i))$ with the map induced
  by the projection $G/\psi_i(G_i) \to G/G$, and define
  $c_{i,j} \colon H_n^{G_i}(G_i/G_i) \to H_n^{G_j}(G_j/G_j)$ analogously for $i \le j$.
  Define $v_i$ as in Lemma~\ref{lem:in_the_image_for_some_j}, and let
  $v_{i,j} \colon H_n^{G_i}(\EGF{G_i}{\calf(G_i)}) \to H_n^{G_j}(\EGF{G_j}{\calf(G_j)})$ be
  the composition of $\ind_{\psi_{i,j}}$ with $H_n^{G_j}(f_{i,j})$. The naturality and
  functoriality of the induction structure together with the fact that $f_j \circ
  (\psi_j)_*f_{i,j}$ and $f_i$ are $G$-homotopic imply
  \[
    v_j \circ v_{i,j} = v_i, \quad a \circ v_i = c_i \circ a_i,
    \quad a_j \circ v_{i,j} = c_{i,j} \circ a_i,
    \quad \text{and} \quad c_j \circ c_{i,j} = c_i.
  \]

  Consider an element $x \in H_n^{G}(\EGF{G}{\calf(G)})$ with $a(x) = 0$. Because of
  Lemma~\ref{lem:in_the_image_for_some_j} we can find $i \in I$ and
  $x_i \in H_n^{G_i}(\EGF{G_i}{\calf(G_i)})$ with $v_i(x_i) = x$. Put
  $y_i = a_i(x_i) \in H_n^{G_i}(G_i/G_i)$. Then $c_i(y_i) = a(v_i(x_i)) = a(x) = 0$. Since
  $H^{?}_*$ is strongly continuous, the map
  \[
    \colim_{i \in I} H_n^{G_i}(G_i/G_i) \xrightarrow{\cong} H_n^{G}(G/G)
  \]
  induced by the maps $c_i$ is bijective. Hence there is an index $j \in I$ with $i \le j$
  and $c_{i,j}(y_i) = 0$. Put $x_j = v_{i,j}(x_i)$. Then
  $a_j(x_j) = c_{i,j}(a_i(x_i)) = c_{i,j}(y_i) = 0$. Since $a_j$ is injective by assumption,
  we get $x_j = 0$. This implies $x = v_i(x_i) = v_j(v_{i,j}(x_i)) = v_j(x_j) = 0$. This
  finishes the proof of Theorem~\ref{colim_and_inj}.
\end{proof}

  \begin{corollary}\label{cor:inheritance_under_directed_colimits_maximal}
  Let $A$ be a $G$-$C^*$-algebra. Fix $n \in \IZ$. Suppose that each element in $\calf(G)$ is finitely presented.
  Suppose  that for every $i \in I$ the assembly map, which we will explain in
  Subsection~\ref{subsec:Consequence_for_Conjecture_on_Injectivity_of_BC_max},
  \begin{multline*}
  \asmb_{G_i,\calf,\psi_i^* A} \colon H_n^{G_i}(\EGF{G_i}{\calf(G_i)};\bfK^{\TOPcat}_{C_m^*(?;\psi^*_iA)})
  \\
  \to
  H_n^{G_i}(G_i/G_i;\bfK^{\TOPcat}_{C_m^*(?;\psi_i^*A)})= K_n(C^*_m(G_i;\psi^*_iA))
\end{multline*}
is injective or rationally injective, respectively.

Then the assembly map
\[
  \asmb_{G,\calf,A} \colon H_n^G(\EGF{G}{\calf(G)};\bfK^{\TOPcat}_{C_m^*(?;A)}) \to
  H_n^G(G/G;\bfK^{\TOPcat}_{C_m^*(?;A)} )= K_n(C^*_m(G;A))
\]
is  injective or rationally injective, respectively.
\end{corollary}   
\begin{proof}
  This follows directly from Theorem~\ref{colim_and_inj} applied to the equivariant
  homology theory over $G$ sending a group $\psi \colon H \to G$ over $G$ to the $H$-homology
  theory $H_*^H(-;\bfK^{\TOPcat}_{C_m^*(?;\psi^*A)})$ since it is strongly continuous
  by~\cite[Lemma~6.2]{Bartels-Echterhoff-Lueck(2008colim)}.
\end{proof}

Corollary~\ref{cor:inheritance_under_directed_colimits_maximal}
generalizes~\cite[Proposition~10.3]{Yu(2026traces)}.

Note that we can  prove the reduced version of Theorem~\ref{colim_and_inj}  and
Corollary~\ref{cor:inheritance_under_directed_colimits_maximal}  only under
the additional assumption that all structure maps $\psi_{i,j} \colon G_i \to G_j$ are
injective, cf.~Subsection~\ref{subsec:Functoriality_of_the_assembly_maps}.  The results of
the next two subsections do hold for both the reduced and the maximal version.


  \subsection{An adjunction}\label{subsec:An_adjunction}

   We will need the following adjunction.

  \begin{lemma}\label{lem:adjunction}
    Consider an exact sequence of groups
    $1\to K \xrightarrow{i} G \xrightarrow{p} Q \to 1$.  Let $A$ be a (real or complex)
    $G$-$C^*$-algebra. Then there are $Q$-$C^*$-algebras $\ind_{p}^r A$ and $\ind_{p}^m A$ with the following
    property:

    For any  $Q$-$CW$-complex $X$, the $G$-space $p^*X$ obtained from $X$ by
    restriction with $p$ is a $G$-$CW$-complex, and there are  isomorphisms natural in $X$
    \begin{eqnarray*}
     H_n^G(p^*X;\bfK^{\TOPcat}_{C_r^*(?;A)})
      & \xrightarrow{\cong}  &
      H_n^Q(X;\bfK^{\TOPcat}_{C_r^*(?;\ind_p^rA)});
      \\
      H_n^G(p^*X;\bfK^{\TOPcat}_{C_m^*(?;A)})
      & \xrightarrow{\cong}  &
      H_n^Q(X;\bfK^{\TOPcat}_{C_m^*(?;\ind_p^mA)}).
    \end{eqnarray*}
  \end{lemma}
  Before we  turn to its  proof, we give some explanations and preparations.

  Such an adjunction theorem is established in the Farrell--Jones setting
  in~\cite[Lemma~9.5]{Bartels-Lueck(2009coeff)}.  Note that
  in~\cite{Bartels-Lueck(2009coeff)} additive categories are 
  allowed as coefficients. This has the advantage that crossed product rings $R \ast G$
  are allowed as well, see~\cite[Section~6]{Bartels-Lueck(2009coeff)}. Note that for an
  extension of groups $1 \to K \to G \xrightarrow{p}Q \to 1$, one can write $RG$ as a twisted crossed product
  ring $RK \ast Q$, but in general not as a semi-direct product $RK \rtimes Q$. The latter is only
  possible if $p$ has a group-theoretic section. In the Baum--Connes setting one only considers
  $A\rtimes G$ but not more general twisted crossed products. It is certainly possible but
  technically demanding to work out all the details to extend the standard setting of
  Baum--Connes to twisted crossed products and then more generally to coefficients in additive
  $C^*$-categories following~\cite{Bartels-Lueck(2009coeff)}.  Instead we use the trick
which we learned from Oyono-Oyono~\cite{Oyono-Oyono(2001)}. One passes first to $G \times Q$ 
and then considers the projection $G \times Q \to Q$ using the identity
$B \rtimes (G \times Q)= (B \rtimes G) \rtimes Q$ for a $(G \times Q)$-$C^*$-algebra $B$.

Note that our adjunction result in Lemma~\ref{lem:adjunction} holds for every
$Q$-$CW$-complex $X$, although $p^*X$ is not proper in general, whereas
equivariant $KK$-homology $K\!K^G(-;A)$ is only defined for proper $G$-$CW$-complexes.
The relation is that for a proper $G$-$CW$-complex $Z$ we have
\begin{equation}
K\!K_n^G(Z;A) = H_n^G(Z;\bfK^{\TOPcat}_{C_r^*(?;A)}) =H_n^G(Z;\bfK^{\TOPcat}_{C_m^*(?;A)}).
\label{KK_is_H}
\end{equation}

Next we formulate and prove Lemma~\ref{lem:adjunction_on_K-theory_level} needed for the
proof of Lemma~\ref{lem:adjunction}. In the sequel  we consider the situation described in
Lemma~\ref{lem:adjunction}.

The group $G \times Q$ acts from the left on the minimal
tensor product $A \otimes_{\min} C_0(Q)$ via the diagonal action. Namely, $G$ acts on $A$ by the given
action and on $C_0(Q)$ by left multiplication via $p$,
\[
   (g \cdot f)(q) \;=\; f\!\bigl(p(g)^{-1}q\bigr),
   \qquad g \in G,\; f \in C_0(Q),\; q \in Q,
\]
while $Q$ acts trivially on $A$ and on $C_0(Q)$ by right multiplication,
\[
   (q' \cdot f)(q) \;=\; f(qq'),
   \qquad q' \in Q.
\]
Since the $G$- and the $Q$-actions commute, the two actions combine to a
$(G \times Q)$-action.

Define the \emph{induced $Q$-$C^*$-algebras}
\begin{eqnarray*}
 \ind_p^r A & = & (A \otimes_{\min} C_0(Q)) \rtimes_r G;
   \\
  \ind_p^m A & = & (A \otimes_{\max} C_0(Q)) \rtimes_m G.
\end{eqnarray*}
Since $C_0(Q)$ is nuclear, we have $A \otimes_{\min} C_0(Q) = A \otimes_{\max} C_0(Q)$.

\begin{lemma}\label{lem:adjunction_on_K-theory_level}
For every subgroup $H \subseteq Q$ there are canonical isomorphisms 
\begin{eqnarray*}
   K_n\!\bigl(A \rtimes_r p^{-1}(H)\bigr)
   & \xrightarrow{\cong} &
   K_n((\ind_p^r A) \rtimes_r H);
  \\
  K_n\!\bigl(A \rtimes_m p^{-1}(H)\bigr)
   & \xrightarrow{\cong} &
    K_n((\ind_p^m A) \rtimes_m H)
\end{eqnarray*}
for all $n \in \IZ$.
\end{lemma}
\begin{proof}
  We give the proof only in the reduced (= minimal) setting; the proof for the maximal
  setting is analogous.

In the sequel we abbreviate $B = \ind_p^r A$.
The left and right actions of $G$ and $H \subseteq Q$ on $C_0(Q)$ commute, so the
$G$-action and the $H$-action on $A \otimes_{\min} C_0(Q)$ commute.  The
standard iterated crossed product identity therefore gives
\[
   B \rtimes_r H
   \;=\;
   \bigl((A \otimes_{\min} C_0(Q)) \rtimes_r G\bigr) \rtimes_r H
   \;\cong\;
   (A \otimes_{\min} C_0(Q)) \rtimes_r (G \times H).
\]

Consider the action of $G \times H$ on $Q$ defined by
\[
   (g, h) \cdot q \;:=\; p(g)\, q\, h^{-1} \qquad \text{for}\;  (g,h) \in G \times H,\; q \in Q.
\]
Since $p$ is surjective, there exists for every $q \in Q$ an element
$g \in G$ with $p(g) = q$; then $(g,e) \cdot e = q$.  Hence
$G \times H$ acts transitively on $Q$. We get for the $(G \times H)$-stabilizer of $e \in Q$
\begin{align*}
  (G \times H)_e
   &= \bigl\{(g, h) \in G \times H \mid p(g)\, h^{-1} = e \bigr\} \\
   &= \bigl\{(g,\, p(g)) \mid g \in G,\; p(g) \in H\bigr\} \\
   &= \bigl\{(g,\, p(g)) \mid g \in p^{-1}(H)\bigr\}.
\end{align*}
We get a group isomorphism $p^{-1}(H) \xrightarrow{\cong} (G \times H)_e$  by sending $g$
to $(g,p(g))$.  Under this identification, the action of $(G \times H)_e$ on the fibre
$A|_e \cong A$ is simply the restriction of the $G$-action on $A$ to the subgroup
$p^{-1}(H) \subseteq  G$.

The $(G \times H)$-$C^*$-algebra $A \otimes_{\min} C_0(Q)$ is a
continuous field of $C^*$-algebras over the (discrete) space $Q$ with
constant fibre $A$.  Since $G \times H$ acts transitively on $Q$ with
stabilizer of $e$ isomorphic to $p^{-1}(H)$, Green's Imprimitivity
Theorem, see~\cite[Theorem~4.22]{Williams(2007)},
 provides a canonical
  $\bigl((A \otimes_{\min} C_0(Q)) \rtimes_r (G \times H)\bigr)$-$\bigl(A \rtimes_r p^{-1}(H)\bigr)$
  imprimitivity bimodule implementing a strong Morita equivalence
\[
   (A \otimes_{\min} C_0(Q)) \rtimes_{r} (G \times H)
   \;\sim_{\mathrm{Morita}}\;
   A \rtimes_{r} p^{-1}(H).
\]
Strong Morita equivalence induces isomorphisms on $K$-theory, so we get a
canonical isomorphism
\[
   K_n\!\bigl(A \rtimes_r p^{-1}(H)\bigr)
   \;\cong\;
   K_n\!\bigl((A \otimes_{\min} C_0(Q)) \rtimes_r (G \times H)\bigr)
   \;=\;
   K_n((\ind_p^r A) \rtimes_r H). 
\]
\end{proof}

\begin{remark}
  The two $C^*$-algebras $A \rtimes_r p^{-1}(H)$ and $(\ind_p^r A) \rtimes_r H$ are
  \emph{not} isomorphic in general.  A concrete counterexample is provided by
  $G = H = \IZ/2$, $p = \id$, $A = \IC$: one obtains $\IC\oplus \IC$ on the
  left and $M_2(\IC) \oplus M_2(\IC)$ on the right.  These are strongly Morita
  equivalent but not isomorphic as $C^*$-algebras.
\end{remark}

Now we can give the proof of Lemma~\ref{lem:adjunction}.

\begin{proof}[Proof of Lemma~\ref{lem:adjunction}]
  We claim without giving the details that one can implement the isomorphism appearing in
  Lemma~\ref{lem:adjunction_on_K-theory_level} as a transformation of covariant
  $\Or(Q)$-spectra for $\Or(Q)$ the orbit category
\[
  p_*\bfK^{\TOPcat}_{C_r^*(?;A)} \to \bfK^{\TOPcat}_{C_r^*(?;\ind_p^rA)}
\]
where $p_*\bfK^{\TOPcat}_{C_r^*(?;A)}$ is the induction of the covariant $\Or(G)$-spectrum
$\bfK^{\TOPcat}_{C_r^*(?;A)}$ with respect to the functor
$\Or(p) \colon \Or(G) \to \Or(Q)$ sending $G/L$ to $Q/p(L)$ in the sense
of~\cite[Definition~1.8]{Davis-Lueck(1998)}. More precisely, we get for a homogeneous $Q$-space $Q/L$
a natural weak homotopy equivalence
\[(p_*\bfK^{\TOPcat}_{C_r^*(?;A)})(Q/L) \xrightarrow{\simeq} \bfK^{\TOPcat}_{C_r^*(?;A)}(G/p^{-1}(L)).
\]
It induces a transformation of $Q$-homology theories with
\[
T_*(X) \colon H_*^G(p^*X;\bfK^{\TOPcat}_{C_r^*(?;A)})
 \to 
 H_*^Q(X;\bfK^{\TOPcat}_{C_r^*(?;\ind_p^rA)})
\]
for every $Q$-$CW$-complex $X$. Now the adjunction~\cite[Lemma~1.9]{Davis-Lueck(1998)}
comes into play.  If we take $X$ to be the homogeneous space $Q/H$ for some subgroup
$H \subseteq Q$, then by construction $T_n(Q/H)$ can be identified with the isomorphism
appearing in Lemma~\ref{lem:adjunction_on_K-theory_level}
\[
   K_n\!\bigl(A \rtimes_r p^{-1}(H)\bigr)
   \xrightarrow{\cong} 
   K_n((\ind_p^r A) \rtimes_r H)
 \]
 for every $n \in \IZ$. Now Lemma~\ref{lem:adjunction}  in the reduced setting follows
 from~\cite[Lemma~12.6 on page~343]{Lueck(2025book)}. The proof in the maximal setting is analogous.
\end{proof}


\subsection{Extensions}\label{subsec:Extensions}

     \begin{lemma}\label{lem:inheritance_under_exact_sequences} Consider an exact
       sequence of groups $1\to K \xrightarrow{i} G \xrightarrow{p} Q \to 1$.  Let $A$ be
       a $G$-$C^*$-algebra. 
       Let $\ind_{p}^m A$ be the $Q$-$C^*$-algebra appearing in Lemma~\ref{lem:adjunction}.
       Suppose:

   \begin{itemize}
     \item For every  $L \subseteq G$ with $p(L) \in \calf$ the assembly map
     \[
       \asmb_{L,\calf,A|_L}
       \colon H_n^{L}(\EGF{L}{\calf(L)};\bfK^{\TOPcat}_{C_m^*(?;A|_{L})}) \to K_n(C^*_m(L;A|_{L}))
     \]
     is bijective for all $n \in \IZ$;

    \item The assembly map
    \[
       \asmb_{Q,\calf,\ind_p^m A} \colon H_n^Q(\EGF{Q}{\calf(Q)};\bfK^{\TOPcat}_{C_m^*(?;\ind_p^mA)})
      \to K_n(C^*_m(Q; \ind_p^mA))
    \]
    is injective, surjective, or bijective, respectively, for $n \in \IZ$.
  \end{itemize}

  Then the assembly map
  \[
       \asmb_{G,\calf,A} \colon H_n^G(\EGF{G}{\calf(G)};\bfK^{\TOPcat}_{C_m^*(?;A)})
      \to K_n(C^*_m(G; A))
    \]
    is injective, surjective, or bijective, respectively, for $n \in \IZ$.

    The same holds in the reduced setting.
  \end{lemma}
  \begin{proof}
  By  Lemma~\ref{lem:adjunction} we have for $n \in \IZ$
    isomorphisms
    \begin{eqnarray*}
     H_n^G(p^*\EGF{Q}{\calf(Q)};\bfK^{\TOPcat}_{C_m^*(?;A)})
      & \xrightarrow{\cong} &
    H_n^Q(\EGF{Q}{\calf(Q)};\bfK^{\TOPcat}_{C_m^*(?;\ind_p^mA)});
      \\
      H_n^G(p^*\pt;\bfK^{\TOPcat}_{C_m^*(?;A)})
      & \xrightarrow{\cong} &
     H_n^Q(\pt;\bfK^{\TOPcat}_{C_m^*(?;\ind_p^mA)}).
    \end{eqnarray*}
 Note  that the latter isomorphism says  that the canonical map
    \[K_n(C_m^*(G;A))  \xrightarrow{\cong}     K_n(C_m^*(Q;\ind_p^m A))
  \]
  is bijective for all $n \in \IZ$.
  From the Transitivity Principle, see~\cite[Theorem~4.3]{Bartels-Echterhoff-Lueck(2008colim)}
  or~\cite[Theorem~15.12 on page~441]{Lueck(2025book)},  and the assumptions we get an isomorphism
    \[
      H_n^G(\EGF{G}{\calf(G)};\bfK^{\TOPcat}_{C_m^*(?;A)})
      \xrightarrow{\cong} H_n^G(p^*\EGF{Q}{\calf(Q)};\bfK^{\TOPcat}_{C_m^*(?;A)}).
  \]
  Hence we obtain a commutative diagram with isomorphisms as horizontal arrows
  \[
    \xymatrix{H_n^G(\EGF{G}{\calf(G)};\bfK^{\TOPcat}_{C_m^*(?;A)}) \ar[r]^-{\cong} \ar[d]_{\asmb_{G,\calf,A}}
      &
      H_n^Q(\EGF{Q}{\calf(Q)};\bfK^{\TOPcat}_{C_m^*(?;\ind_p^mA)}) \ar[d]^{\asmb_{Q,\calf,\ind_p^m A}}
      \\
      K_n(C_m^*(G;A))  \ar[r]_-{\cong}
      &
      K_n(C_m^*(Q;\ind_p^m A)).
    }
  \]
  Since the right vertical arrow is  injective, surjective, or bijective, respectively, for $n \in \IZ$ by assumption,
  the same is true for the left vertical arrow.
\end{proof}

Note  that, in view of~\eqref{KK_is_H}, Lemma~\ref{lem:inheritance_under_exact_sequences}
can be viewed as a generalization of a result of Oyono-Oyono~\cite{Oyono-Oyono(2001)}.


\subsection{Consequence for
  Conjecture~\ref{con:Injectivity_of_the_assembly_map_for_the_maximal_group_C_upper_ast-algebra}
(with coefficients)}%
\label{subsec:Consequence_for_Conjecture_on_Injectivity_of_BC_max}

Let $G$ be a group and $A$ be a (real or complex) $G$-$C^*$-algebra.  Denote by 
$H_*^G(-;\bfK^{\TOPcat}_{C_m^*(?;A)})$ the $G$-homology theory appearing
in~\cite[Subsection~1.1]{Bartels-Echterhoff-Lueck(2008colim)}. Note that it extends to  an
equivariant homology theory over $G$ by assigning to a group homomorphism $\psi \colon H \to G$ the
$H$-homology theory $H_*^H(-;\bfK^{\TOPcat}_{C_m^*(?;\psi^*A)})$, see~\cite[Definition~2.3
and Theorem~6.1]{Bartels-Echterhoff-Lueck(2008colim)}.  The \emph{maximal
  Baum--Connes assembly map for $(\calf,A)$} is the map induced by the projection
$\EGF{G}{\calf(G)} \to G/G$
\[
  \asmb_{G,\calf,A} \colon H_n^G(\EGF{G}{\calf(G)};\bfK^{\TOPcat}_{C_m^*(?;A)}) \to
  H_n^G(G/G;\bfK^{\TOPcat}_{C_m^*(?;A)}) = K_n(A\rtimes_m G)
\]
where $A\rtimes_m G = C^*_m(G;A)$ is the maximal group $C^*$-algebra with coefficients in $A$.

If we take $\calf = \calfin$ and $A = F$ with the trivial $G$-action for $F = \IR,\IC$,
this is the assembly map appearing in
Conjecture~\ref{con:Injectivity_of_the_assembly_map_for_the_maximal_group_C_upper_ast-algebra}.
If we take $\calf = \caltr$ and $A = F$ with the trivial $G$-action for $F = \IR,\IC$,
this is the assembly map appearing in the Maximal Strong Novikov Conjecture~\ref{con:Maximal_Strong_Novikov_Conjecture}.

Here is the version of Conjecture~\ref{con:Injectivity_of_the_assembly_map_for_the_maximal_group_C_upper_ast-algebra}
where one allows coefficients.

\begin{conjecture}[Injectivity of the assembly map for the maximal group $C^*$-algebra with coefficients]%
  \label{con:Injectivity_of_the_assembly_map_for_the_maximal_group_C_upper_ast-algebra_with_coefficients}
  Let $G$ be a group. Then for any (real or complex) $G$-$C^*$-algebra $A$
  the assembly map for the maximal group $C^*$-algebra
   \[\underline{\mu}^m_A \colon  H_n^G(\eub{G};\bfK^{\TOPcat}_{C_m^*(?;A)}) \to K_n(C_m^*(G;A))
   \]
   is injective for every  $n \in \IZ$.
 \end{conjecture}

 \begin{remark}\label{rem:reduction_to_separable_coefficients}
  If $G$ is countable, it suffices to consider separable $G$-$C^*$-algebras $A$ in
  Conjecture~\ref{con:Injectivity_of_the_assembly_map_for_the_maximal_group_C_upper_ast-algebra_with_coefficients}.
  Namely, $A$ is the directed union of its separable $G$-invariant $C^*$-subalgebras. The
  target $K_n(C_m^*(G;A))$ is compatible with this directed colimit, since the maximal
  crossed product and topological $K$-theory are. The same is true for the source, since it
  holds for $G/H$ with $H$ finite, where the value is $K_n(C_m^*(H;A))$, and hence for
  every $G$-$CW$-complex by a Mayer--Vietoris and colimit argument. Since directed colimits
  of injective maps are injective, the claim follows.
\end{remark}

\begin{remark}\label{rem:general_reduction_to_separable_coefficients}
  Conjecture~\ref{con:Injectivity_of_the_assembly_map_for_the_maximal_group_C_upper_ast-algebra_with_coefficients}
  holds for all groups if it holds for all countable groups and all separable
  coefficients. This follows from
  Theorem~\ref{the:Consequence_for_Conjecture_on_Injectivity_of_BC_max}~%
\ref{the:Consequence_for_Conjecture_on_Injectivity_of_BC_max:(colimit)}
  and Remark~\ref{rem:reduction_to_separable_coefficients}, since every group is
  the directed colimit of its countable subgroups.
\end{remark}

 Obviously
 Conjecture~\ref{con:Injectivity_of_the_assembly_map_for_the_maximal_group_C_upper_ast-algebra_with_coefficients}
 implies
 Conjecture~\ref{con:Injectivity_of_the_assembly_map_for_the_maximal_group_C_upper_ast-algebra};
 take $A$ to be $\IR$ or $\IC$ with the trivial $G$-action. Recall that for an infinite  hyperbolic group
 with property (T) the assembly map appearing in
 Conjecture~\ref{con:Injectivity_of_the_assembly_map_for_the_maximal_group_C_upper_ast-algebra}
 is not surjective.

 \begin{theorem}\label{the:Consequence_for_Conjecture_on_Injectivity_of_BC_max}
 \

\begin{enumerate}

\item\label{the:Consequence_for_Conjecture_on_Injectivity_of_BC_max:BC_implies_Con}
  Conjecture~\ref{con:Injectivity_of_the_assembly_map_for_the_maximal_group_C_upper_ast-algebra_with_coefficients}
  holds for the group $G$ and a $G$-$C^*$-algebra $A$ if the assembly map appearing in the
  Baum--Connes Conjecture for $G$ with coefficients in $A$ (for the reduced group
  $C^*$-algebra $C^*_r(G;A)$) is injective.

  In particular, the Baum--Connes Conjecture with coefficients for $G$ implies
  Conjecture~\ref{con:Injectivity_of_the_assembly_map_for_the_maximal_group_C_upper_ast-algebra_with_coefficients};
\item\label{the:Consequence_for_Conjecture_on_Injectivity_of_BC_max:BC_implies_Con-Rationally}
  The assembly map appearing in
  Conjecture~\ref{con:Injectivity_of_the_assembly_map_for_the_maximal_group_C_upper_ast-algebra_with_coefficients}
  for the group $G$ and a $G$-$C^*$-algebra $A$ is rationally injective if the assembly map
  appearing in the Baum--Connes Conjecture for $G$ with coefficients in $A$ (for the
  reduced group $C^*$-algebra $C_r^*(G;A)$) is rationally injective;

\item\label{the:Consequence_for_Conjecture_on_Injectivity_of_BC_max:(colimit)}
  Let  $\{G_i \mid i \in I\}$ be a directed system of groups (with arbitrary
  structure maps) $\psi_{i,j} \colon G_i \to G_j$ for $i \le j$. 
  Let  $G = \colim_{i \in I} G_i$.

  If
  Conjecture~\ref{con:Injectivity_of_the_assembly_map_for_the_maximal_group_C_upper_ast-algebra}
  holds for $G_i$ for every $i \in I$, then
  Conjecture~\ref{con:Injectivity_of_the_assembly_map_for_the_maximal_group_C_upper_ast-algebra}
  holds for $G$.

  If
  Conjecture~\ref{con:Injectivity_of_the_assembly_map_for_the_maximal_group_C_upper_ast-algebra_with_coefficients}
  holds for $G_i$ for every $i \in I$, then
  Conjecture~\ref{con:Injectivity_of_the_assembly_map_for_the_maximal_group_C_upper_ast-algebra_with_coefficients}
  holds for $G$;
\item\label{item:max_BC_inj_for_exact_and_dir_colim_exact}  
  Let $G$ be a countable exact group in the sense of~\cite{Ozawa(2006boundary)}, or let
  $G$ be the colimit (with arbitrary structure maps) of a  directed system of
  countable exact groups. Then $G$ satisfies
  Conjecture~\ref{con:Injectivity_of_the_assembly_map_for_the_maximal_group_C_upper_ast-algebra_with_coefficients}.

\item\label{the:Consequence_for_Conjecture_on_Injectivity_of_BC_max:extensions}
  Consider an exact sequence of groups $1\to K \xrightarrow{i} G \xrightarrow{p} Q \to 1$.
  Suppose  that $K$ is a-T-menable and  that $Q$ satisfies
  Conjecture~\ref{con:Injectivity_of_the_assembly_map_for_the_maximal_group_C_upper_ast-algebra_with_coefficients}.
  Then $G$ satisfies
  Conjecture~\ref{con:Injectivity_of_the_assembly_map_for_the_maximal_group_C_upper_ast-algebra_with_coefficients};
 
\item\label{the:Consequence_for_Conjecture_on_Injectivity_of_BC_max:amalgamated_products}
  Let $G$ be the amalgamated product $G = G_1 \ast_{G_0} G_2$.  Suppose that $G_0$
  satisfies the Baum--Connes Conjecture with coefficients for the maximal group
 $C^*$-algebra, e.g., $G_0$ is a-T-menable, see~\cite[Theorem~1.1]{Higson-Kasparov(2001)}
  and~\cite[Corollary~2.13]{Schick(2004real_versus_complex)}.  Assume that both $G_1$ and $G_2$ satisfy
  Conjecture~\ref{con:Injectivity_of_the_assembly_map_for_the_maximal_group_C_upper_ast-algebra_with_coefficients}
  or
  Conjecture~\ref{con:Injectivity_of_the_assembly_map_for_the_maximal_group_C_upper_ast-algebra},
  respectively.

  Then $G$ satisfies
  Conjecture~\ref{con:Injectivity_of_the_assembly_map_for_the_maximal_group_C_upper_ast-algebra_with_coefficients}
  or Conjecture~\ref{con:Injectivity_of_the_assembly_map_for_the_maximal_group_C_upper_ast-algebra}, respectively.

\end{enumerate}

\end{theorem}
\begin{proof}~\ref{the:Consequence_for_Conjecture_on_Injectivity_of_BC_max:BC_implies_Con}
  We have the commutative diagram 
  \[\xymatrix{H_n^G(\eub{G};\bfK^{\TOPcat}_{C_m^*(?;A)}) \ar[d]^{\cong} \ar[r]
        &
        K_n(C_m^*(G;A)) \ar[d]
        \\
        H_n^G(\eub{G};\bfK^{\TOPcat}_{C_r^*(?;A)}) \ar[r]
        &
        K_n(C_r^*(G;A))
      }
      \]
      whose left vertical arrow is an isomorphism. The lower horizontal arrow is injective
      by assumption.  Hence the upper horizontal arrow is injective.
      \\[1mm]~\ref{the:Consequence_for_Conjecture_on_Injectivity_of_BC_max:BC_implies_Con-Rationally}
      The proof is analogous to the one of
      assertion~\ref{the:Consequence_for_Conjecture_on_Injectivity_of_BC_max:BC_implies_Con}.
      \\[1mm]~\ref{the:Consequence_for_Conjecture_on_Injectivity_of_BC_max:(colimit)} This
      follows from Corollary~\ref{cor:inheritance_under_directed_colimits_maximal} applied
      to $\calf = \calfin$.  \\[1mm]~\ref{item:max_BC_inj_for_exact_and_dir_colim_exact}
      If $G$ is exact in the sense of~\cite{Ozawa(2006boundary)} then
      Higson~\cite[Theorem~1.1]{Higson(2000)} shows that for every separable complex
      $G$-$C^*$-algebra $A$ the assembly map appearing in the Baum--Connes Conjecture with
      coefficients in $A$ is split injective. The same is true for every separable real
      $G$-$C^*$-algebra $A$, since the proof of~\cite[Theorem~3.2]{Higson(2000)} carries
      over as follows.

  By~\cite[Lemmas~3.5 and~3.6]{Higson(2000)} there is a compact metrizable space $Z$
  on which $G$ acts amenably such that also the induced action on the compact metrizable
  convex space $W = \operatorname{prob}(Z)$ of Borel probability measures on $Z$ is
  amenable. Every finite subgroup $H \subseteq G$ has a fixed point $w_H \in W$, for
  instance the average of the $H$-orbit of any point, and the linear contraction of $W$
  to $w_H$ is $H$-equivariant. Put $B = C(W;\IR) \otimes_{\IR} A$, which is a separable
  real $G$-$C^*$-algebra with respect to the diagonal $G$-action. Let $i \colon A \to B$
  be the inclusion as constant functions. We get a commutative diagram
  \[
    \xymatrix{
      H_n^G(\eub{G};\bfK^{\TOPcat}_{C_r^*(?;A)}) \ar[r]^-{\underline{\mu}_A} \ar[d]_{i_*}
      & K_n(C_r^*(G;A)) \ar[d]^{i_*}
      \\
      H_n^G(\eub{G};\bfK^{\TOPcat}_{C_r^*(?;B)}) \ar[r]^-{\underline{\mu}_B}
      & K_n(C_r^*(G;B)).
    }
  \]
  The left vertical arrow is bijective. To see this, we observe that it is induced by a
  transformation of $G$-homology theories for $G$-$CW$-complexes with finite isotropy, so it
  suffices to show bijectivity for $G/H$ with $H \subseteq G$ finite by a Mayer--Vietoris
  and colimit argument. The map $K_n(C_r^*(H;A)) \to K_n(C_r^*(H;B))$ is bijective, since
  $i$ is an $H$-equivariant homotopy equivalence with homotopy inverse given by evaluation
  at $w_H$. This is the real analogue of~\cite[Proposition~3.7]{Higson(2000)}. The lower
  horizontal arrow $\underline{\mu}_B$ is bijective. Namely, the complexification of $B$ is
  $B_{\IC} = C(W;\IC) \otimes_{\IC} A_{\IC}$, the assembly map for $B_{\IC}$ is bijective
  by~\cite[Theorem~3.4]{Higson(2000)}, and hence $\underline{\mu}_B$ is bijective
  by~\cite[Corollary~2.13]{Schick(2004real_versus_complex)}. Therefore
  $(\underline{\mu}_B \circ i_*)^{-1} \circ i_*$ is a left inverse of $\underline{\mu}_A$, and $\underline{\mu}_A$ is split
injective. Hence, by
  assertion~\ref{the:Consequence_for_Conjecture_on_Injectivity_of_BC_max:BC_implies_Con},
  the maximal Baum--Connes assembly map with coefficients in $A$ is injective for every
  separable (real or complex) $G$-$C^*$-algebra $A$. Since $G$ is countable,
  Remark~\ref{rem:reduction_to_separable_coefficients} implies that $G$ satisfies
  Conjecture~\ref{con:Injectivity_of_the_assembly_map_for_the_maximal_group_C_upper_ast-algebra_with_coefficients}.

  It follows then from~\ref{the:Consequence_for_Conjecture_on_Injectivity_of_BC_max:(colimit)} that
  also directed colimits of countable exact groups satisfy
  Conjecture~\ref{con:Injectivity_of_the_assembly_map_for_the_maximal_group_C_upper_ast-algebra_with_coefficients}.
      \\[1mm]~\ref{the:Consequence_for_Conjecture_on_Injectivity_of_BC_max:extensions}
      Let $L \subseteq G$ be a subgroup of $G$ such that $p(L)$ is finite. Then
      $L \cap \ker(p)$ is a subgroup of finite index in $L$. It is a-T-menable as a subgroup
      of the a-T-menable group $\ker(p)$. Hence $L$ is a-T-menable, since a-T-menability
      passes to overgroups of finite index.
      We claim that the assembly map
      \[
      H_n^{L}(\EGF{L}{\calfin};\bfK^{\TOPcat}_{C_m^*(?;A|_L)}) \to  K_n(C_m^*(L;A|_L))
      \]
      is bijective for $n \in \IZ$. If $L$ is countable and $A$ is separable, this follows
      from Higson--Kasparov~\cite[Theorem~1.1]{Higson-Kasparov(2001)}, combined
      with~\cite[Corollary~2.13]{Schick(2004real_versus_complex)} in the real case. If $L$
      is countable and $A$ is arbitrary, write $A$ as the directed union of its separable
      $L$-invariant $C^*$-subalgebras. As explained in
      Remark~\ref{rem:reduction_to_separable_coefficients}, source and target of the
      assembly map are compatible with this directed colimit, and directed colimits of
      isomorphisms are isomorphisms. If $L$ is arbitrary, it is the directed union of its
      countable subgroups, each of which is a-T-menable, and the claim follows
      from~\cite[Theorem~1.8~(ii)]{Bartels-Echterhoff-Lueck(2008colim)}.
      Now assertion~\ref{the:Consequence_for_Conjecture_on_Injectivity_of_BC_max:extensions}
     follows from
     Lemma~\ref{lem:inheritance_under_exact_sequences}.
     \\[1mm]~\ref{the:Consequence_for_Conjecture_on_Injectivity_of_BC_max:amalgamated_products}
     We conclude from~\cite[Theorem~18]{Pimsner(1986)} and~\cite[Example~4.10]{Lueck(2005s)}
     that we obtain for every $G$-$C^*$-algebra $A$  a commutative  diagram with exact columns
     and assembly maps as horizontal arrows
     \[
        \xymatrix@C=2em{H_n^{G_0}(\eub{G_0};\bfK^{\TOPcat}_{C_m^*(?;A|_{G_0})}) \ar[d] \ar[r]^-{\cong}
                &
         K_n(A \rtimes_m G_0) \ar[d]
         \\
         H_n^{G_1}(\eub{G_1};\bfK^{\TOPcat}_{C_m^*(?;A|_{G_1})}) 
         \oplus
         H_n^{G_2}(\eub{G_2};\bfK^{\TOPcat}_{C_m^*(?;A|_{G_2})}) \ar[r] \ar[d]
         &
         K_n(A \rtimes_m G_1) \oplus K_n(A \rtimes_m G_2) \ar[d]
         \\
         H_n^{G}(\eub{G};\bfK^{\TOPcat}_{C_m^*(?;A)}) \ar[r] \ar[d]
         &
         K_n(A \rtimes_m G) \ar[d]
         \\
         H_{n-1}^{G_0}(\eub{G_0};\bfK^{\TOPcat}_{C_m^*(?;A|_{G_0})})  \ar[r]^-{\cong} 
         &
         K_{n-1}(A \rtimes_m G_0).
       }
     \]
     The arrows marked with $\cong$ are bijective by assumption. The second 
     horizontal arrow from above is  injective by assumption.  Now an
     easy diagram chase shows that the third  
     horizontal arrow from above is injective. This finishes the
     proof of Theorem~\ref{the:Consequence_for_Conjecture_on_Injectivity_of_BC_max}.
     \end{proof}


\typeout{----------------------------- A flowchart of the conjectures     -------------------------------}

   \appendix

   \section{A flowchart of the conjectures}\label{sec:flowchart}

   \typeout{----------------------------- Appendix: Some arguments in favour    -------------------------------}

\tikzset{conj/.style={draw, rounded corners=2pt, align=flush center, text width=3.0cm,
    minimum height=1.05cm, inner sep=2pt, font=\scriptsize},
  open/.style={conj, fill=white},
  true/.style={conj, fill=green!18},
  false/.style={conj, fill=red!18},
  impl/.style={->, >=stealth, thick},
  cond/.style={->, >=stealth, thick, dashed},
  num/.style={midway, fill=white, inner sep=0.8pt, font=\tiny},
}

\begin{figure}[H]
  \centering
  \begin{tikzpicture}
    \node[false] (Idemp)    at (-3.6,  0)   {Idempotent Conj.\ in prime characteristic\\ Rem.~\ref{rem:Kaplanskys_Idempotent_Conjecture_for_prime_characteristic}};
    \node[open]  (Atiyah)   at (-3.6, -4.4) {Atiyah Conjecture\\ ($\IQ \subseteq F \subseteq \IC$)\\ Subsec.~\ref{subsec:The_Zero-Divisor_Conjecture_the_Embedding_Conjecture_and_the_Atiyah_Conjecture}};
    \node[open]  (Emb)      at (-3.6, -6.6) {Embedding Conjecture\\ ($\IQ \subseteq F \subseteq \IC$)\\ Subsec.~\ref{subsec:The_Zero-Divisor_Conjecture_the_Embedding_Conjecture_and_the_Atiyah_Conjecture}};
    \node[open]  (ZD)       at (-3.6, -8.8) {Zero-Divisor Conjecture\\ ($\IQ \subseteq F \subseteq \IC$)\\ Subsec.~\ref{subsec:The_Zero-Divisor_Conjecture_the_Embedding_Conjecture_and_the_Atiyah_Conjecture}};
    \node[open]  (FJC)      at (0,  0)      {Full Farrell--Jones\\ Conjecture\\ Subsec.~\ref{subsec:The_Full_Farrell--Jones_Conjecture}};
    \node[open]  (BassID)   at (0, -2.2)    {Bass Conjecture for integral domains\\ Conj.~\ref{con:Bass_Conjecture_for_integral_domains}};
    \node[true]  (WBass)    at (0, -4.4)    {Weak Bass Conjecture\\ Subsec.~\ref{subsec:The_classical_Bass_Conjecture_for_integral_domains}};
    \node[true]  (Idem0)    at (0, -11)     {Idempotent Conjecture in characteristic zero\\ Thm.~\ref{the:Kaplanskys_Idempotent_Conjecture_in_characteristic_zero}};
    \node[open]  (Bostc)    at (3.6,  0)    {Bost Conjecture\\ with coefficients\\ Subsec.~\ref{subsec:Status_of_the_Bost_Conjecture}};
    \node[open]  (Bost)     at (3.6, -2.2)  {Bost Conjecture\\ (without coefficients)\\ Subsec.~\ref{subsec:Some_versions_of_the_conjectures_due_to_Bost_Baum--Connes_and_Farrell--Jones_without_coefficients}};
    \node[true]  (L1Bass)   at (3.6, -4.4)  {$L^1$-Bass Conjecture\\ Conj.~\ref{con:L_upper_1_Bass_Conjecture}};
    \node[true]  (BassC)    at (3.6, -6.6)  {Bass Conjecture\\ for $\IC G$\\ Rem.~\ref{rem_FJC_implies_classical_Bass}};
    \node[true]  (Bass0)    at (3.6, -8.8)  {Bass Conjecture for fields of characteristic zero\\ Conj.~\ref{con:Bass_Conjecture_for_fields_of_characteristic_zero}};
    \draw[cond] (FJC) -- (Idemp) node[midway, above, font=\tiny] {19};
    \draw[impl] (FJC) -- (BassID) node[num] {20};
    \draw[impl] (BassID) -- (WBass) node[num] {21};
    \draw[impl] (FJC.east) -- (1.8,0) |- (Bass0.west) node[num, pos=0.25] {22};
    \draw[impl] (Bostc) -- (Bost) node[num] {23};
    \draw[impl] (Bost) -- (L1Bass) node[num] {24};
    \draw[impl] (L1Bass) -- (BassC) node[num] {25};
    \draw[impl] (BassC) -- (Bass0) node[num] {26};
    \draw[impl] (Bass0.south west) -- (Idem0.north east) node[num] {27};
    \draw[impl] (Atiyah) -- (Emb) node[num] {28};
    \draw[impl] (Emb) -- (ZD) node[num] {29};
    \draw[impl] (ZD.south east) -- (Idem0.north west) node[num] {30};
    \draw[impl] (BassC.north west) -- (WBass.south east) node[num, pos=0.15] {33};
    \node[false] (ZDall)    at (-3.6, -11)  {Zero-Divisor Conjecture\\ (all fields)\\ Subsec.~\ref{subsec:The_Zero-Divisor_Conjecture_the_Embedding_Conjecture_and_the_Atiyah_Conjecture}};
    \node[false] (Unit)     at (-3.6, -13.2) {Unit Conjecture\\ Subsec.~\ref{subsec:The_Zero-Divisor_Conjecture_the_Embedding_Conjecture_and_the_Atiyah_Conjecture}};
    \node[false] (DirFin)   at (0, -13.2)   {Direct Finiteness Conjecture\\ Subsec.~\ref{subsec:The_Idempotent_Conjecture_of_Kaplansky}};
    \draw[impl] (ZDall) -- (ZD) node[num] {32};
  \end{tikzpicture}
  \caption{Conjectures about $K_0$, idempotents, and zero-divisors of group rings and their
    relation to the Full Farrell--Jones Conjecture and the Bost Conjecture.}
  \label{fig:flowchart_algebraic}
\end{figure}
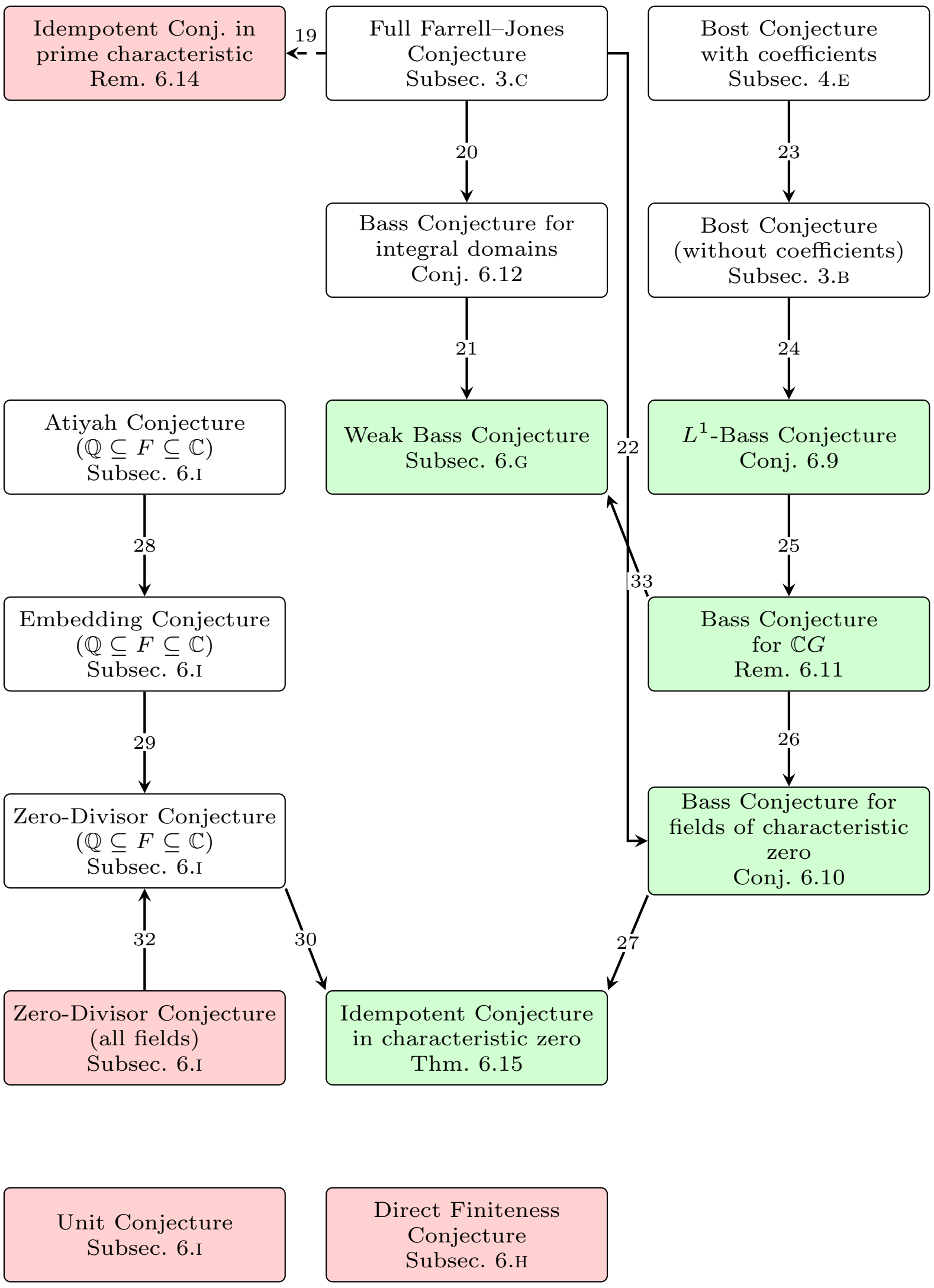

In this appendix we summarize in two flowcharts the conjectures discussed in this survey
and the implications between them which are explained in the text. An arrow $A \to B$
means that $A$ implies $B$ for every group $G$ (with the coefficients specified in the
boxes); a dashed arrow means that the implication needs an additional hypothesis, which
is stated in the list below. The numbers on the arrows refer to this list.
The colour of a box indicates the status at the time of writing:\footnote{This
  reflects the situation as of December 6, 2026. Compare
  Addendum~\ref{subsec:Addendum} for some of the recent developments.}
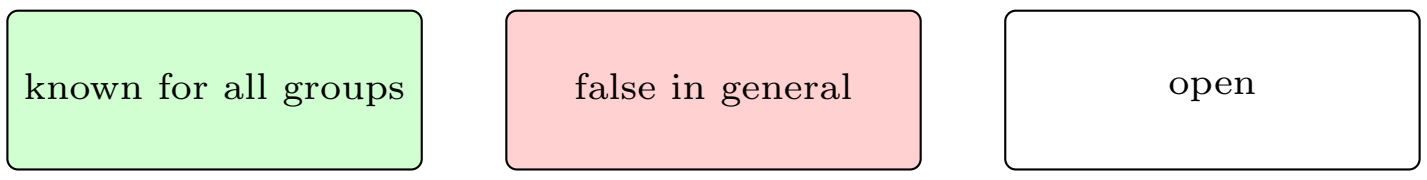
\begin{center}
  \begin{tikzpicture}
    \node[true, text width=2.6cm] at (0,0) {known for all groups};
    \node[false, text width=2.6cm] at (3.3,0) {false in general};
    \node[open, text width=2.6cm] at (6.6,0) {open};
  \end{tikzpicture}
\end{center}
In Figure~\ref{fig:flowchart_algebraic} the Idempotent Conjecture in characteristic zero
and the Zero-Divisor, Embedding, Atiyah, and Unit Conjectures concern torsion-free groups.
Of course an arrow says nothing about the class of groups for which the conjectures are
known; for instance, the Novikov Conjecture~\ref{con:Novikov_Conjecture} is known for many
more groups than the Full Farrell--Jones Conjecture.

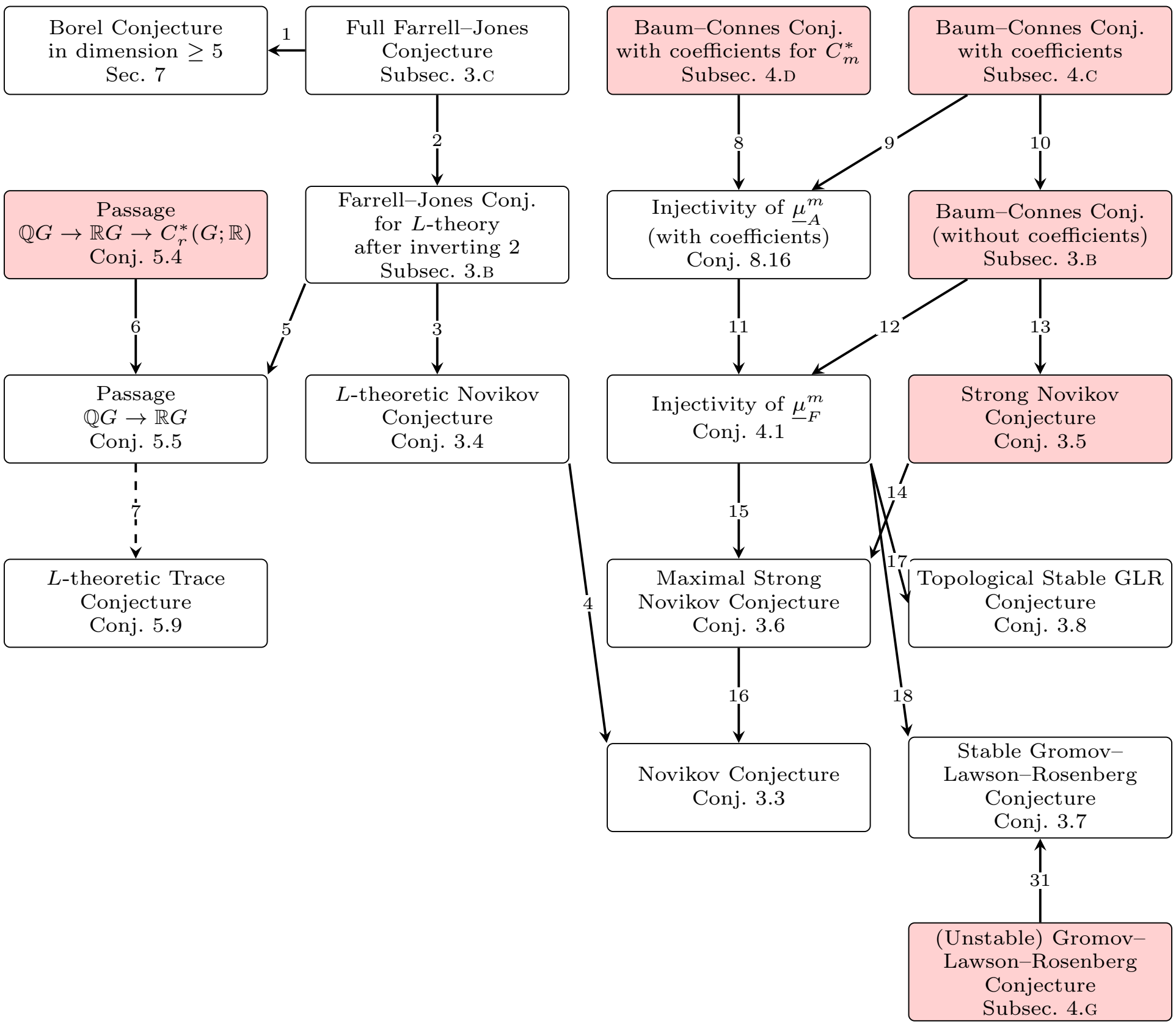
\begin{figure}[H]
  \centering
  \resizebox{\textwidth}{!}{%
  \begin{tikzpicture}
    \node[open]  (Borel)    at (-3.6,  0)   {Borel Conjecture\\ in dimension $\ge 5$\\ Sec.~\ref{sec:Are_there_and_how_to_find_counterexamples_to_the_Full_Farrell--Jones_Conjecture}};
    \node[false] (PassFull) at (-3.6, -2.2) {Passage\\ $\IQ G \to \IR G \to C^*_r(G;\IR)$\\ Conj.~\ref{con:Passage_for_L-theory_from_QG_to_RG_to_Cast_r(G;IR)}};
    \node[open]  (PassQR)   at (-3.6, -4.4) {Passage\\ $\IQ G \to \IR G$\\ Conj.~\ref{con:Passage_for_L-theory_from_QG_to_RG}};
    \node[open]  (Ltrace)   at (-3.6, -6.6) {$L$-theoretic Trace Conjecture\\ Conj.~\ref{conj:L_theory_trace}};
    \node[open]  (FJC)      at (0,  0)      {Full Farrell--Jones\\ Conjecture\\ Subsec.~\ref{subsec:The_Full_Farrell--Jones_Conjecture}};
    \node[open]  (FJL)      at (0, -2.2)    {Farrell--Jones Conj.\\ for $L$-theory\\ after inverting $2$\\ Subsec.~\ref{subsec:Some_versions_of_the_conjectures_due_to_Bost_Baum--Connes_and_Farrell--Jones_without_coefficients}};
    \node[open]  (LNov)     at (0, -4.4)    {$L$-theoretic Novikov Conjecture\\ Conj.~\ref{con:L-theoretic_Novikov_Conjecture}};
    \node[false] (BCmaxc)   at (3.6,  0)    {Baum--Connes Conj.\ with coefficients for $C^*_m$\\ Subsec.~\ref{subsec:Status_of_the_Baum-Connes_Conjecture_maximal}};
    \node[open]  (InjMaxC)  at (3.6, -2.2)  {Injectivity of $\underline{\mu}^m_A$\\ (with coefficients)\\ Conj.~\ref{con:Injectivity_of_the_assembly_map_for_the_maximal_group_C_upper_ast-algebra_with_coefficients}};
    \node[open]  (InjMax)   at (3.6, -4.4)  {Injectivity of $\underline{\mu}^m_F$\\ Conj.~\ref{con:Injectivity_of_the_assembly_map_for_the_maximal_group_C_upper_ast-algebra}};
    \node[open]  (MaxSN)    at (3.6, -6.6)  {Maximal Strong Novikov Conjecture\\ Conj.~\ref{con:Maximal_Strong_Novikov_Conjecture}};
    \node[open]  (Nov)      at (3.6, -8.8)  {Novikov Conjecture\\ Conj.~\ref{con:Novikov_Conjecture}};
    \node[false] (BCc)      at (7.2,  0)    {Baum--Connes Conj.\ with coefficients\\ Subsec.~\ref{subsec:Status_of_the_Baum-Connes_Conjecture}};
    \node[false] (BC)       at (7.2, -2.2)  {Baum--Connes Conj.\ (without coefficients)\\ Subsec.~\ref{subsec:Some_versions_of_the_conjectures_due_to_Bost_Baum--Connes_and_Farrell--Jones_without_coefficients}};
    \node[false] (SN)       at (7.2, -4.4)  {Strong Novikov Conjecture\\ Conj.~\ref{con:Strong_Novikov_Conjecture}};
    \node[open]  (topGLR)   at (7.2, -6.6)  {Topological Stable GLR Conjecture\\ Conj.~\ref{conj:top_GLR}};
    \node[open]  (GLR)      at (7.2, -8.8)  {Stable Gromov--Lawson--Rosenberg Conjecture\\ Conj.~\ref{conj:GLR}};
    \draw[impl] (FJC) -- (Borel) node[midway, above, font=\tiny] {1};
    \draw[impl] (FJC) -- (FJL) node[num] {2};
    \draw[impl] (FJL) -- (LNov) node[num] {3};
    \draw[impl] (LNov.south east) -- (Nov.north west) node[num] {4};
    \draw[impl] (FJL.south west) -- (PassQR.north east) node[num] {5};
    \draw[impl] (PassFull) -- (PassQR) node[num] {6};
    \draw[cond] (PassQR) -- (Ltrace) node[num] {7};
    \draw[impl] (BCmaxc) -- (InjMaxC) node[num] {8};
    \draw[impl] (BCc) -- (InjMaxC) node[num] {9};
    \draw[impl] (BCc) -- (BC) node[num] {10};
    \draw[impl] (InjMaxC) -- (InjMax) node[num] {11};
    \draw[impl] (BC) -- (InjMax) node[num] {12};
    \draw[impl] (BC) -- (SN) node[num] {13};
    \draw[impl] (SN.south west) -- (MaxSN.north east) node[num, pos=0.3] {14};
    \draw[impl] (InjMax) -- (MaxSN) node[num] {15};
    \draw[impl] (MaxSN) -- (Nov) node[num] {16};
    \draw[impl] (InjMax.south east) -- (topGLR.west) node[num, pos=0.7] {17};
    \draw[impl] (InjMax.south east) -- (GLR.north west) node[num, pos=0.85] {18};
    \node[false] (uGLR)     at (7.2, -11)   {(Unstable) Gromov--Lawson--Rosenberg Conjecture\\ Subsec.~\ref{subsec:status_of_stable-gromov-lawson}};
    \draw[impl] (uGLR) -- (GLR) node[num] {31};
  \end{tikzpicture}%
  }
  \caption{Conjectures about assembly maps and their geometric consequences.}
  \label{fig:flowchart_assembly}
\end{figure}

\begin{enumerate}[label=(\arabic*), leftmargin=*]
\item By the $L$-theoretic and $K$-theoretic Farrell--Jones Conjecture, see
  Section~\ref{sec:Are_there_and_how_to_find_counterexamples_to_the_Full_Farrell--Jones_Conjecture}.
\item See Subsection~\ref{subsec:The_Full_Farrell--Jones_Conjecture}.
\item See~\cite[Lemma~13.38 on page~391]{Lueck(2025book)} and
  Subsection~\ref{subsec:Novikov_follows_from_both_Baum--Connes_and_Farrell--Jones}.
\item See Kreck--L\"uck~\cite[Lemma~23.2 on page~192]{Kreck-Lueck(2005)} and
  Subsection~\ref{subsec:The_Novikov_Conjecture}.
\item For coefficients in $\IQ$ and $\IR$, see
  Lemma~\ref{lem:FJC_and_BC}~\ref{lem:FJC_and_BC:FJC_and_BC_imply_Passage}. If $G$ in
  addition satisfies the real Baum--Connes Conjecture, then it also satisfies
  Conjecture~\ref{con:Passage_for_L-theory_from_QG_to_RG_to_Cast_r(G;IR)}.
\item Conjecture~\ref{con:Passage_for_L-theory_from_QG_to_RG} is the weaker part of
  Conjecture~\ref{con:Passage_for_L-theory_from_QG_to_RG_to_Cast_r(G;IR)}.
\item If $G$ also satisfies the Farrell--Jones Conjecture for algebraic $L$-theory with
  coefficients in $\IZ$ after inverting $2$, see the discussion in
  Subsection~\ref{subsec:Does_the_strategy_for_finding_counterxamples_to_the_surjectivity_of_the_Baum--Connes_assembly_map_extends_to_FJ}.
\item ``Injectivity'' is one half of ``isomorphism''.
\item See Theorem~\ref{the:Consequence_for_Conjecture_on_Injectivity_of_BC_max}~%
\ref{the:Consequence_for_Conjecture_on_Injectivity_of_BC_max:BC_implies_Con}.
\item Take the trivial coefficients $\IR$ and $\IC$.
\item Take $A = \IR, \IC$ with the trivial $G$-action, see
  Subsection~\ref{subsec:Consequence_for_Conjecture_on_Injectivity_of_BC_max}.
\item See Subsection~\ref{subsec:Status_of_the_Baum-Connes_Conjecture_maximal}.
\item Since the relative assembly map from $EG$ to $\eub{G}$ is rationally injective, see
  Section~\ref{sec:Introduction}.
\item Since $\mu^r_F$ factors through $\mu^m_F$, see Section~\ref{sec:Introduction}.
\item See Section~\ref{sec:Introduction}.
\item See Kaminker--Miller~\cite{Kaminker-Miller(1985)} and
  Subsection~\ref{subsec:The_Novikov_Conjecture}.
\item For $F = \IR$: one direction of Conjecture~\ref{conj:top_GLR} is Stolz'
  result~\cite{Stolz(2002)}, the other one follows from Rosenberg's result and the
  injectivity of $\underline{\mu}^m_{\IR}$, see Subsection~\ref{sec:stable-gromov-lawson}.
\item For $F = \IR$: one direction of Conjecture~\ref{conj:GLR} is Rosenberg's result,
  the other one follows from Stolz' result~\cite{Stolz(2002)} and the injectivity of
  $\underline{\mu}^m_{\IR}$, see Subsections~\ref{sec:stable-gromov-lawson}
  and~\ref{subsec:status_of_stable-gromov-lawson}.
\item If $FG$ is stably finite, see
  Theorem~\ref{the:Full_Farrell-Jones_Conjecture_and_Idempotent_Conjecture}. The Full
  Farrell--Jones Conjecture also implies the Idempotent Conjecture in characteristic zero,
  see Remark~\ref{rem:Full_FJC_implies_Idempotent_in_char_zero}.
\item See Subsection~\ref{subsec:The_classical_Bass_Conjecture_for_integral_domains}.
\item See Subsection~\ref{subsec:The_classical_Bass_Conjecture_for_integral_domains}.
\item See Remark~\ref{rem_FJC_implies_classical_Bass}.
\item The second statement is a special case of the first.
\item See Berrick--Chatterji--Mislin~\cite[Theorem~2.1]{Berrick-Chatterji-Mislin(2004)}.
\item See Berrick--Chatterji--Mislin~\cite[Lemma~1.5~(a)]{Berrick-Chatterji-Mislin(2004)}.
\item See~\cite[Remark~2.84 on page~54]{Lueck(2025book)} and
  Remark~\ref{rem_FJC_implies_classical_Bass}.
\item For torsion-free groups, see the proof of
  Theorem~\ref{the:Kaplanskys_Idempotent_Conjecture_in_characteristic_zero}.
\item See~\cite[Lemma~10.39 on page~388]{Lueck(2002)} and
  Subsection~\ref{subsec:The_Zero-Divisor_Conjecture_the_Embedding_Conjecture_and_the_Atiyah_Conjecture}.
\item A skew field does not contain zero divisors.
\item Obviously for $\IQ \subseteq F \subseteq \IC$; the general case of a field of
  characteristic zero reduces to this one, see~\cite[Remark~2.84 on page~54]{Lueck(2025book)}.
\item The (unstable) Gromov--Lawson--Rosenberg Conjecture predicts for a connected
  closed spin manifold of dimension $\ge 5$ that it admits a metric of positive scalar
  curvature if its Rosenberg index vanishes. Apply it to $M \times B$, which has dimension
  $\ge 8$, the same fundamental group as $M$, and the same Rosenberg index as $M$, see
  Subsection~\ref{sec:stable-gromov-lawson}. The other direction of
  Conjecture~\ref{conj:GLR} is Rosenberg's theorem.
\item Subfields of $\IC$ are fields.
\item Together with Linnell's result~\cite[Lemma~4.1 and the remarks following
  it]{Linnell(1983b)}, see
  Subsection~\ref{subsec:The_classical_Bass_Conjecture_for_integral_domains}. There it is
  also explained that the Bass Conjecture~\ref{con:Bass_Conjecture_for_integral_domains}
  holds for $R = \IZ$ and all groups.
\end{enumerate}

The status indicated by the colours is explained in the text: The Baum--Connes Conjecture
with coefficients fails by Higson--Lafforgue--Skandalis~\cite{Higson-Lafforgue-Skandalis(2002)}
and Osajda~\cite{Osajda(2020)}, and the one without coefficients by
OpenAI~\cite{OpenAI(2026A-Torsion-Free-Counterexample-to-Reduced-Baum-Connes-Injectivity-September-23-2026),
OpenAI(2026An-Irrational-Trace-Counterexample-to-Reduced-Baum-Connes-September-23-2026)},
see Subsection~\ref{subsec:Status_of_the_Baum-Connes_Conjecture}. The surjectivity part of
the Baum--Connes Conjecture for the maximal group $C^*$-algebra fails for infinite groups
with property (T), see
Subsection~\ref{subsec:Status_of_the_Baum-Connes_Conjecture_maximal}. The Strong Novikov
Conjecture~\ref{con:Strong_Novikov_Conjecture} fails for the groups $G_{\inj}$, see
Section~\ref{sec:Introduction} and Subsection~\ref{subsec:Real_versus_complex_numbers}.
Conjecture~\ref{con:Passage_for_L-theory_from_QG_to_RG_to_Cast_r(G;IR)} fails by
Proposition~\ref{prop:counterex_to_passage_L_alg_Cstar}, and the Idempotent Conjecture in
characteristic $2$ by
Remark~\ref{rem:Status_of_Kaplanskys_Idempotent_Conjecture_in_char_2}. The
$L^1$-Bass Conjecture~\ref{con:L_upper_1_Bass_Conjecture}, the Bass Conjecture for fields of
characteristic zero~\ref{con:Bass_Conjecture_for_fields_of_characteristic_zero}, and the
Idempotent Conjecture~\ref{con:Idempotent_Conjecture} in characteristic zero hold for all
groups, see
Subsections~\ref{subsec:The_L_upper_1_Bass_Conjecture}
and~\ref{subsec:The_classical_Bass_Conjecture_for_fields_of_characteristic_zero} and
Theorem~\ref{the:Kaplanskys_Idempotent_Conjecture_in_characteristic_zero}. Hence also the
Weak Bass Conjecture holds for all groups, see
Subsection~\ref{subsec:The_classical_Bass_Conjecture_for_integral_domains}.
The Zero-Divisor Conjecture and hence the Embedding Conjecture fail over $\IF_2$, see
Subsection~\ref{subsec:The_Zero-Divisor_Conjecture_the_Embedding_Conjecture_and_the_Atiyah_Conjecture};
in characteristic zero they are open. Counterexamples to the (unstable)
Gromov--Lawson--Rosenberg Conjecture are given in~\cite{Schick(1998e),Dwyer-Schick-Stolz(2003)},
see Subsection~\ref{subsec:status_of_stable-gromov-lawson}. The Unit Conjecture has been
disproved over $\IF_2$ by Gardam~\cite{Gardam(2021unit)} and over $\IC$ by
Gardam~\cite{Gardam(2023complex)}, and Kaplansky's Direct Finiteness Conjecture
by~\cite[Theorem~1.1]{OpenAI(2026A-Torsion-Free-Group-Algebra-That-Is-Not-Directly-Finite-October-4-2026)},
see Subsections~\ref{subsec:The_Zero-Divisor_Conjecture_the_Embedding_Conjecture_and_the_Atiyah_Conjecture}
and~\ref{subsec:The_Idempotent_Conjecture_of_Kaplansky}. For the Unit Conjecture and the Direct Finiteness
Conjecture no implications are drawn.


\typeout{----------------------------- Addendum   -------------------------------}

\section{Addendum}\label{subsec:Addendum}
After the first version of this preprint was posted on the arXiv December 6, 2026, a
couple of papers came to our attention with new constructions and results concerning the
themes and conjectures discussed in this article.  Since we have not yet been able to
check the details of these articles, we have not incorporated these results into the main
body of this survey, which therefore reflects the state of knowledge before their
appearance.


\subsubsection*{Topological Stable  Gromov--Lawson--Rosenberg Conjecture}

The paper
  by Ma--Wang--Xie--Yu--Zhu~\cite{Ma-Wang-Xie-Yu-Zhu(2026scalar)}
  was posted on the arXiv and Nowak sent us a draft of a preprint~\cite{Nowak(2026)}.

The main result of
Ma--Wang--Xie--Yu--Zhu~\cite[Theorem~1.3]{Ma-Wang-Xie-Yu-Zhu(2026scalar)}
states that the Topological Stable Gromov--Lawson--Rosenberg
Conjecture~\ref{conj:top_GLR} is true. Concretely, the paper has to show that
positive scalar curvature implies the vanishing of the equivariant KO-homology
class defined by the Dirac operator. A priori, this class is only
topological. The strategy is to realize it as a family index with a family
which in the end is invertible. To achieve this, intricate
geometric/analytic constructions of positive scalar curvature metrics are
proposed.


\subsubsection*{Stolz' proof that
  Conjecture~\ref{con:Injectivity_of_the_assembly_map_for_the_maximal_group_C_upper_ast-algebra_with_coefficients}
  implies the Stable Gromov--Lawson--Rosenberg Conjecture}

We remarked that Stolz in \cite{Stolz(2002)} gives only a sketch of the
constructive half of the Topological Stable Gromov--Lawson--Rosenberg
Conjecture~\ref{conj:top_GLR}. We were informed by Michael Joachim that there
is an ongoing project of him with No{\'e} B{\'a}rcenas to give a detailed account of
this proof (in collaboration with Stephan Stolz).

Moreover, the appendix D of \cite{Ma-Wang-Xie-Yu-Zhu(2026scalar)} gives an
extended sketch of Stolz' proof.


\subsubsection*{The classical stable Gromov--Lawson--Rosenberg conjecture with
  $C^*_r$}

Piotr Nowak wrote an email in which he shared with us a preliminary draft of
an improvement
of~\cite{OpenAI(2026A-Torsion-Free-Counterexample-to-Reduced-Baum-Connes-Injectivity-September-23-2026)}.
  The abstract of~\cite{Nowak(2026)} reads: ``We construct a finitely presented group $Q$
and a closed connected spin six-manifold $M$ with fundamental group $Q$ whose
reduced Rosenberg index vanishes but whose maximal index is nonzero. As a
consequence, no Bott stabilization of $M$ admits positive scalar curvature,
disproving the stable reduced Gromov--Lawson--Rosenberg Conjecture.''
Indeed, in our view the true achievement here is to improve the counterexample
to have a finitely presented fundamental group (hence a fundamental group of a
closed manifold). The passage to a spin manifold whose maximal and reduced
Rosenberg index are the classes constructed as Baum--Connes injectivity
counterexamples is then rather straight-forward: it follows from realization results for KO-homology classes as images
under the Atiyah--Bott--Shapiro orientation map (of fundamental classes of spin
manifolds).

Note  that this does not disprove our version,
Conjecture~\ref{conj:GLR}, where we consider maximal group
$C^*$-algebras. Note that this was also the version originally considered by
Rosenberg in \cite{Rosenberg(1983)}.

The construction is done in two steps. First, it is checked that the construction
of~\cite{OpenAI(2026A-Torsion-Free-Counterexample-to-Reduced-Baum-Connes-Injectivity-September-23-2026)}
can be arranged so that it yields a group $\widehat{G}$ with a recursive presentation.
Our arguments apply to
$\widehat{G}$, so it satisfies in particular the Full Farrell--Jones Conjecture and
Conjecture~\ref{con:Injectivity_of_the_assembly_map_for_the_maximal_group_C_upper_ast-algebra}.
In a second step, a suitable version of the Higman embedding theorem is used to
embed $\widehat{G}$ into a finitely presented group $Q$ in such a way that the
KO-cohomology class dual to the KO-homology class in the kernel of $\alpha_r$
extends to $Q$.

We do not know whether the group $Q$ satisfies the Full Farrell--Jones Conjecture,
 Conjecture~\ref{con:Injectivity_of_the_assembly_map_for_the_maximal_group_C_upper_ast-algebra_with_coefficients},
 Conjecture~\ref{con:Injectivity_of_the_assembly_map_for_the_maximal_group_C_upper_ast-algebra}, 
 the Novikov Conjecture~\ref{con:Novikov_Conjecture}, or the
 Stable Gromov--Lawson--Rosenberg Conjecture~\ref{conj:GLR}.


\def\cprime{$'$} \def\polhk#1{\setbox0=\hbox{#1}{\ooalign{\hidewidth
  \lower1.5ex\hbox{`}\hidewidth\crcr\unhbox0}}}



\end{document}